\documentclass[11pt]{amsart}

\usepackage{amssymb,verbatim}
\usepackage{amsmath,amsfonts}
\usepackage[mathscr]{euscript} 
\usepackage{amsthm}
\usepackage{url}
\usepackage{graphicx} 
\usepackage{enumitem} 
\usepackage{hyperref}

\hypersetup{colorlinks} 
\usepackage{bbm} 
\usepackage{bm} 
\usepackage{mathrsfs} 
\usepackage{cancel} 

\usepackage[colorinlistoftodos]{todonotes}

\RequirePackage{cleveref}
\usepackage{hypcap}
\hypersetup{colorlinks=true, citecolor=darkblue, linkcolor=darkblue}
\definecolor{darkblue}{rgb}{0.0,0,0.7}
\newcommand{\darkblue}{\color{darkblue}}

\definecolor{darkred}{rgb}{0.68,0,0}
\newcommand{\darkred}{\color{darkred}}

\definecolor{darkgreen}{rgb}{0,.28,0}
\newcommand{\darkgreen}{\color{darkgreen}}

\definecolor{magenta}{rgb}{.36, 0, .36}

\newcommand{\defn}[1]{\emph{\darkblue #1}}
\newcommand{\defna}[1]{\emph{\darkred #1}}

\newcommand{\defng}[1]{\emph{\darkgreen #1}}

\setlist[enumerate]{
	label=\textnormal{({\roman*})},
	ref={\roman*}}

\makeatletter
\def\th@plain{%
	\thm@notefont{}
	\itshape 
}
\def\th@definition{%
	\thm@notefont{}
	\normalfont 
}
\makeatother

\newtheorem{thm}{Theorem}[section]
\newtheorem{lemma}[thm]{Lemma}
\newtheorem{claim}[thm]{Claim}
\newtheorem*{claim*}{Claim}
\newtheorem{cor}[thm]{Corollary}
\newtheorem{prop}[thm]{Proposition}

\newtheorem{conv}[thm]{Convention}

\newtheorem{op}[thm]{Open Problem}

\theoremstyle{definition}
\newtheorem{ex}[thm]{Example}
\newtheorem{rem}[thm]{Remark}

\numberwithin{figure}{section}
\numberwithin{equation}{section}

\def\zz{\mathbb Z}

\def\cc{\mathbb C}

\def\qqq{\mathbb Q}

\def\wt{\widetilde}
\def\<{\langle}
\def\>{\rangle}

\def\GL{ {\text {\rm GL} } }

\def\0{{\mathbf 0}}

\def\.{\hskip.06cm}
\def\ts{\hskip.03cm}

\def\diam{{\text {\rm diam}}}

\def\ba{\textbf{\textit{a}}}

\def\bb{\textbf{\textit{b}}}

\def\.{\hskip.06cm}
\def\ts{\hskip.03cm}
\def\nin{\noindent}

\newcommand{\textsu}[1]{\textup{\textsf{#1}}}

\newcommand{\ComCla}[1]{\textup{\textsu{#1}}}

\newcommand{\sharpP}{\ComCla{\#P}}
\newcommand{\SP}{\ComCla{\#P}}

\newcommand{\NP}{\ComCla{NP}}

\renewcommand{\P}{\ComCla{P}}

\def\SP{\sharpP}

\title[Square--triangle tilings, puzzles and saturation]
{Square--triangle tilings, Knutson--Tao puzzles\\
and a generalized saturation theorem}
\date{December 27, 2026}

 \author[\ts Igor Pak]{Igor Pak}
 \address[Igor Pak]{Department of Mathematics, UCLA,  Los Angeles, CA 90095.}
 \email{\texttt{pak@math.ucla.edu}}

\begin{document}
\hypersetup{pdfauthor={Igor Pak},pdftitle={Square-triangle tilings, Knutson-Tao puzzles and a generalized saturation theorem}}
\begin{abstract}
We decide in polynomial time whether a simple polygon can be tiled
by unit squares and unit equilateral triangles.  We construct a tiling
if one exists.  We allow rotations and measure the perimeter in unary.
Our proof relates tileability to the problem of extending boundary
labels in Knutson--Tao puzzles on simply connected regions.  We reduce
both problems to linear programming by generalizing the Knutson--Tao
saturation theorem to hives on triangulated disks.  As a byproduct,
we prove that counting square--triangle tilings is \ts $\sharpP$-complete,
even for tileable polygons.
\end{abstract}

\maketitle
\vskip-1.5cm

\section{Introduction}\label{s:intro}

\subsection{Square and triangle tiles}\label{ss:tiles}
Consider tilings of a polygon by unit squares and unit equilateral
triangles, as in Figure~\ref{fig:three}.  These tilings have a rich
theory (see e.g.~\cite{I+21}).  Surprisingly, until now it was unknown
whether one could decide tileability in polynomial time.  We give
a polynomial-time algorithm that also constructs a tiling whenever
one exists.

By a \defn{region} \ts we mean the closed disk bounded by a simple polygon in the plane.
A \defn{tiling} \ts is a finite collection of tiles with disjoint interiors
whose union is the region.  In a \defna{square--triangle tiling}, the
tiles are unit squares and unit equilateral triangles.  For now, we
assume that the boundary is an \defn{integral polygon}, i.e.,\ all
side lengths are integers.  We specify it by a list of unit steps
with turns through multiples of~$30^\circ$.

In~\cite[\S13.5(6)]{Pak-OPAC}, we conjectured
\ts $\NP$-completeness for tileability and \ts $\sharpP$-completeness
for counting tilings.  Our first main result refutes the tileability
conjecture (assuming $\P\neq \NP$).  We prove the counting conjecture below
(Theorem~\ref{thm:count}) and discuss the history of both problems
in Section~\ref{s:history}.

\smallskip
\begin{thm}\label{thm:st}
In polynomial time, one can decide whether a region admits a
square--triangle tiling and, if so, find one.
\end{thm}

\smallskip

\begingroup
\setlength{\intextsep}{7pt plus 1pt minus 1pt}
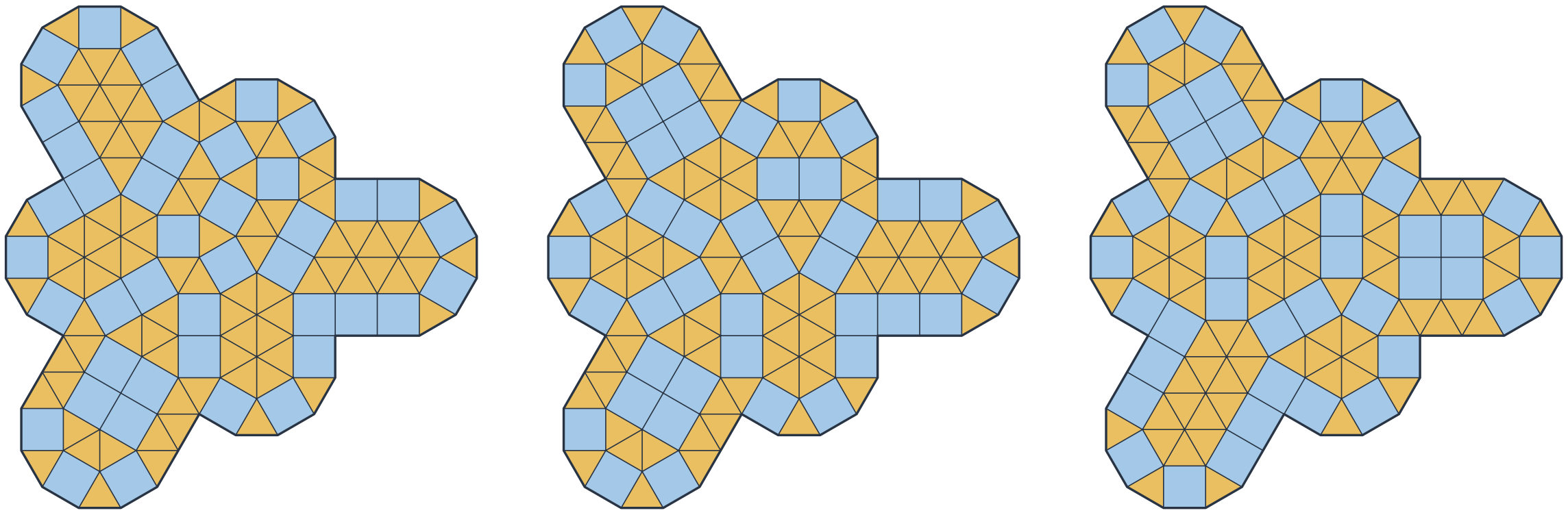
\begin{figure}[!ht]
\centering
\definecolor{regionBlue}{RGB}{164,200,231}
\definecolor{regionGold}{RGB}{234,191,97}
\definecolor{regionInk}{RGB}{40,52,68}
\begin{tikzpicture}[x=11.55pt,y=11.55pt,line join=round,line cap=round]
  \fill[regionGold] (7.83013,4.09808)--(8.83013,4.09808)--(9.83013,4.09808)--(10.69615,4.59808)--(11.19615,5.46410)--(11.19615,6.46410)--(10.69615,7.33013)--(9.83013,7.83013)--(8.83013,7.83013)--(7.83013,7.83013)--(7.83013,8.83013)--(7.33013,9.69615)--(6.46410,10.19615)--(5.46410,10.19615)--(4.59808,9.69615)--(4.09808,10.56218)--(3.59808,11.42820)--(2.73205,11.92820)--(1.73205,11.92820)--(0.86603,11.42820)--(0.36603,10.56218)--(0.36603,9.56218)--(0.86603,8.69615)--(1.36603,7.83013)--(0.50000,7.33013)--(0.00000,6.46410)--(0.00000,5.46410)--(0.50000,4.59808)--(1.36603,4.09808)--(0.86603,3.23205)--(0.36603,2.36603)--(0.36603,1.36603)--(0.86603,0.50000)--(1.73205,0.00000)--(2.73205,0.00000)--(3.59808,0.50000)--(4.09808,1.36603)--(4.59808,2.23205)--(5.46410,1.73205)--(6.46410,1.73205)--(7.33013,2.23205)--(7.83013,3.09808)--cycle;
  \fill[regionBlue]
    (0.36603,10.56218)--(1.23205,10.06218)--(1.73205,10.92820)--(0.86603,11.42820)--cycle
    (1.73205,10.92820)--(2.73205,10.92820)--(2.73205,11.92820)--(1.73205,11.92820)--cycle
    (0.36603,9.56218)--(0.86603,8.69615)--(1.73205,9.19615)--(1.23205,10.06218)--cycle
    (0.86603,8.69615)--(1.36603,7.83013)--(2.23205,8.33013)--(1.73205,9.19615)--cycle
    (2.73205,10.92820)--(3.23205,10.06218)--(4.09808,10.56218)--(3.59808,11.42820)--cycle
    (0.00000,5.46410)--(1.00000,5.46410)--(1.00000,6.46410)--(0.00000,6.46410)--cycle
    (0.50000,7.33013)--(1.00000,6.46410)--(1.86603,6.96410)--(1.36603,7.83013)--cycle
    (1.36603,7.83013)--(1.86603,6.96410)--(2.73205,7.46410)--(2.23205,8.33013)--cycle
    (3.23205,10.06218)--(3.73205,9.19615)--(4.59808,9.69615)--(4.09808,10.56218)--cycle
    (2.73205,7.46410)--(3.59808,6.96410)--(4.09808,7.83013)--(3.23205,8.33013)--cycle
    (3.23205,8.33013)--(4.09808,7.83013)--(4.59808,8.69615)--(3.73205,9.19615)--cycle
    (5.46410,9.19615)--(6.46410,9.19615)--(6.46410,10.19615)--(5.46410,10.19615)--cycle
    (0.50000,4.59808)--(1.36603,4.09808)--(1.86603,4.96410)--(1.00000,5.46410)--cycle
    (3.59808,5.96410)--(4.59808,5.96410)--(4.59808,6.96410)--(3.59808,6.96410)--cycle
    (4.59808,8.69615)--(5.09808,7.83013)--(5.96410,8.33013)--(5.46410,9.19615)--cycle
    (0.36603,1.36603)--(1.36603,1.36603)--(1.36603,2.36603)--(0.36603,2.36603)--cycle
    (1.86603,4.96410)--(2.36603,4.09808)--(3.23205,4.59808)--(2.73205,5.46410)--cycle
    (2.73205,5.46410)--(3.23205,4.59808)--(4.09808,5.09808)--(3.59808,5.96410)--cycle
    (4.59808,6.96410)--(5.46410,6.46410)--(5.96410,7.33013)--(5.09808,7.83013)--cycle
    (5.96410,7.33013)--(6.96410,7.33013)--(6.96410,8.33013)--(5.96410,8.33013)--cycle
    (6.46410,9.19615)--(6.96410,8.33013)--(7.83013,8.83013)--(7.33013,9.69615)--cycle
    (1.36603,2.36603)--(2.23205,1.86603)--(2.73205,2.73205)--(1.86603,3.23205)--cycle
    (1.86603,3.23205)--(2.73205,2.73205)--(3.23205,3.59808)--(2.36603,4.09808)--cycle
    (4.09808,4.09808)--(5.09808,4.09808)--(5.09808,5.09808)--(4.09808,5.09808)--cycle
    (4.59808,5.96410)--(5.09808,5.09808)--(5.96410,5.59808)--(5.46410,6.46410)--cycle
    (0.86603,0.50000)--(1.73205,0.00000)--(2.23205,0.86603)--(1.36603,1.36603)--cycle
    (2.23205,1.86603)--(3.09808,1.36603)--(3.59808,2.23205)--(2.73205,2.73205)--cycle
    (2.73205,2.73205)--(3.59808,2.23205)--(4.09808,3.09808)--(3.23205,3.59808)--cycle
    (4.09808,3.09808)--(5.09808,3.09808)--(5.09808,4.09808)--(4.09808,4.09808)--cycle
    (5.96410,5.59808)--(6.83013,5.09808)--(7.33013,5.96410)--(6.46410,6.46410)--cycle
    (6.46410,6.46410)--(7.33013,5.96410)--(7.83013,6.83013)--(6.96410,7.33013)--cycle
    (7.83013,6.83013)--(8.83013,6.83013)--(8.83013,7.83013)--(7.83013,7.83013)--cycle
    (2.23205,0.86603)--(2.73205,0.00000)--(3.59808,0.50000)--(3.09808,1.36603)--cycle
    (6.83013,4.09808)--(7.83013,4.09808)--(7.83013,5.09808)--(6.83013,5.09808)--cycle
    (8.83013,6.83013)--(9.83013,6.83013)--(9.83013,7.83013)--(8.83013,7.83013)--cycle
    (4.59808,2.23205)--(5.46410,1.73205)--(5.96410,2.59808)--(5.09808,3.09808)--cycle
    (6.83013,3.09808)--(7.83013,3.09808)--(7.83013,4.09808)--(6.83013,4.09808)--cycle
    (7.83013,4.09808)--(8.83013,4.09808)--(8.83013,5.09808)--(7.83013,5.09808)--cycle
    (5.96410,2.59808)--(6.46410,1.73205)--(7.33013,2.23205)--(6.83013,3.09808)--cycle
    (8.83013,4.09808)--(9.83013,4.09808)--(9.83013,5.09808)--(8.83013,5.09808)--cycle
    (9.83013,6.83013)--(10.33013,5.96410)--(11.19615,6.46410)--(10.69615,7.33013)--cycle
    (9.83013,5.09808)--(10.69615,4.59808)--(11.19615,5.46410)--(10.33013,5.96410)--cycle;
  \draw[regionInk,line width=.31pt]
    (0.36603,1.36603)--(1.36603,1.36603)
    (0.36603,2.36603)--(1.36603,2.36603)
    (0.36603,9.56218)--(1.23205,10.06218)
    (0.36603,10.56218)--(1.23205,10.06218)
    (1.23205,10.06218)--(1.73205,9.19615)
    (1.23205,10.06218)--(1.73205,10.92820)
    (1.23205,10.06218)--(2.23205,10.06218)
    (0.00000,5.46410)--(1.00000,5.46410)
    (0.00000,6.46410)--(1.00000,6.46410)
    (0.86603,0.50000)--(1.36603,1.36603)
    (0.86603,3.23205)--(1.36603,2.36603)
    (0.86603,3.23205)--(1.86603,3.23205)
    (0.86603,8.69615)--(1.73205,9.19615)
    (0.86603,11.42820)--(1.73205,10.92820)
    (1.73205,0.00000)--(2.23205,0.86603)
    (1.73205,9.19615)--(2.23205,8.33013)
    (1.73205,9.19615)--(2.23205,10.06218)
    (1.73205,9.19615)--(2.73205,9.19615)
    (1.73205,10.92820)--(1.73205,11.92820)
    (1.73205,10.92820)--(2.23205,10.06218)
    (1.73205,10.92820)--(2.73205,10.92820)
    (0.50000,4.59808)--(1.00000,5.46410)
    (0.50000,7.33013)--(1.00000,6.46410)
    (1.36603,1.36603)--(1.36603,2.36603)
    (1.36603,1.36603)--(2.23205,0.86603)
    (1.36603,1.36603)--(2.23205,1.86603)
    (1.36603,2.36603)--(2.23205,1.86603)
    (1.36603,2.36603)--(1.86603,3.23205)
    (1.36603,4.09808)--(1.86603,3.23205)
    (1.36603,4.09808)--(1.86603,4.96410)
    (1.36603,4.09808)--(2.36603,4.09808)
    (1.36603,7.83013)--(2.23205,8.33013)
    (1.36603,7.83013)--(1.86603,6.96410)
    (2.23205,0.86603)--(2.23205,1.86603)
    (2.23205,0.86603)--(3.09808,1.36603)
    (2.23205,0.86603)--(2.73205,0.00000)
    (2.23205,1.86603)--(3.09808,1.36603)
    (2.23205,1.86603)--(2.73205,2.73205)
    (2.23205,8.33013)--(2.73205,7.46410)
    (2.23205,8.33013)--(2.73205,9.19615)
    (2.23205,8.33013)--(3.23205,8.33013)
    (2.23205,10.06218)--(2.73205,9.19615)
    (2.23205,10.06218)--(2.73205,10.92820)
    (2.23205,10.06218)--(3.23205,10.06218)
    (3.09808,1.36603)--(3.59808,0.50000)
    (3.09808,1.36603)--(3.59808,2.23205)
    (3.09808,1.36603)--(4.09808,1.36603)
    (1.00000,5.46410)--(1.00000,6.46410)
    (1.00000,5.46410)--(1.86603,4.96410)
    (1.00000,5.46410)--(1.86603,5.96410)
    (1.00000,6.46410)--(1.86603,5.96410)
    (1.00000,6.46410)--(1.86603,6.96410)
    (1.86603,3.23205)--(2.73205,2.73205)
    (1.86603,3.23205)--(2.36603,4.09808)
    (1.86603,4.96410)--(1.86603,5.96410)
    (1.86603,4.96410)--(2.73205,5.46410)
    (1.86603,4.96410)--(2.36603,4.09808)
    (1.86603,5.96410)--(1.86603,6.96410)
    (1.86603,5.96410)--(2.73205,5.46410)
    (1.86603,5.96410)--(2.73205,6.46410)
    (1.86603,6.96410)--(2.73205,6.46410)
    (1.86603,6.96410)--(2.73205,7.46410)
    (2.73205,2.73205)--(3.59808,2.23205)
    (2.73205,2.73205)--(3.23205,3.59808)
    (2.73205,5.46410)--(2.73205,6.46410)
    (2.73205,5.46410)--(3.59808,5.96410)
    (2.73205,5.46410)--(3.23205,4.59808)
    (2.73205,6.46410)--(2.73205,7.46410)
    (2.73205,6.46410)--(3.59808,5.96410)
    (2.73205,6.46410)--(3.59808,6.96410)
    (2.73205,7.46410)--(3.59808,6.96410)
    (2.73205,7.46410)--(3.23205,8.33013)
    (2.73205,9.19615)--(3.23205,8.33013)
    (2.73205,9.19615)--(3.23205,10.06218)
    (2.73205,9.19615)--(3.73205,9.19615)
    (2.73205,10.92820)--(2.73205,11.92820)
    (2.73205,10.92820)--(3.59808,11.42820)
    (2.73205,10.92820)--(3.23205,10.06218)
    (3.59808,2.23205)--(4.09808,1.36603)
    (3.59808,2.23205)--(4.09808,3.09808)
    (3.59808,2.23205)--(4.59808,2.23205)
    (3.59808,5.96410)--(3.59808,6.96410)
    (3.59808,5.96410)--(4.09808,5.09808)
    (3.59808,5.96410)--(4.59808,5.96410)
    (3.59808,6.96410)--(4.09808,7.83013)
    (3.59808,6.96410)--(4.59808,6.96410)
    (2.36603,4.09808)--(3.23205,3.59808)
    (2.36603,4.09808)--(3.23205,4.59808)
    (3.23205,3.59808)--(3.23205,4.59808)
    (3.23205,3.59808)--(4.09808,3.09808)
    (3.23205,3.59808)--(4.09808,4.09808)
    (3.23205,4.59808)--(4.09808,4.09808)
    (3.23205,4.59808)--(4.09808,5.09808)
    (3.23205,8.33013)--(4.09808,7.83013)
    (3.23205,8.33013)--(3.73205,9.19615)
    (3.23205,10.06218)--(4.09808,10.56218)
    (3.23205,10.06218)--(3.73205,9.19615)
    (4.09808,3.09808)--(4.09808,4.09808)
    (4.09808,3.09808)--(4.59808,2.23205)
    (4.09808,3.09808)--(5.09808,3.09808)
    (4.09808,4.09808)--(4.09808,5.09808)
    (4.09808,4.09808)--(5.09808,4.09808)
    (4.09808,5.09808)--(4.59808,5.96410)
    (4.09808,5.09808)--(5.09808,5.09808)
    (4.09808,7.83013)--(4.59808,6.96410)
    (4.09808,7.83013)--(4.59808,8.69615)
    (4.09808,7.83013)--(5.09808,7.83013)
    (3.73205,9.19615)--(4.59808,8.69615)
    (3.73205,9.19615)--(4.59808,9.69615)
    (4.59808,2.23205)--(5.09808,3.09808)
    (4.59808,5.96410)--(4.59808,6.96410)
    (4.59808,5.96410)--(5.46410,6.46410)
    (4.59808,5.96410)--(5.09808,5.09808)
    (4.59808,6.96410)--(5.46410,6.46410)
    (4.59808,6.96410)--(5.09808,7.83013)
    (4.59808,8.69615)--(4.59808,9.69615)
    (4.59808,8.69615)--(5.46410,9.19615)
    (4.59808,8.69615)--(5.09808,7.83013)
    (4.59808,9.69615)--(5.46410,9.19615)
    (5.46410,1.73205)--(5.96410,2.59808)
    (5.46410,6.46410)--(5.96410,5.59808)
    (5.46410,6.46410)--(5.96410,7.33013)
    (5.46410,6.46410)--(6.46410,6.46410)
    (5.46410,9.19615)--(5.46410,10.19615)
    (5.46410,9.19615)--(5.96410,8.33013)
    (5.46410,9.19615)--(6.46410,9.19615)
    (5.09808,3.09808)--(5.09808,4.09808)
    (5.09808,3.09808)--(5.96410,2.59808)
    (5.09808,3.09808)--(5.96410,3.59808)
    (5.09808,4.09808)--(5.09808,5.09808)
    (5.09808,4.09808)--(5.96410,3.59808)
    (5.09808,4.09808)--(5.96410,4.59808)
    (5.09808,5.09808)--(5.96410,4.59808)
    (5.09808,5.09808)--(5.96410,5.59808)
    (5.09808,7.83013)--(5.96410,7.33013)
    (5.09808,7.83013)--(5.96410,8.33013)
    (5.96410,2.59808)--(5.96410,3.59808)
    (5.96410,2.59808)--(6.83013,3.09808)
    (5.96410,2.59808)--(6.46410,1.73205)
    (5.96410,3.59808)--(5.96410,4.59808)
    (5.96410,3.59808)--(6.83013,3.09808)
    (5.96410,3.59808)--(6.83013,4.09808)
    (5.96410,4.59808)--(5.96410,5.59808)
    (5.96410,4.59808)--(6.83013,4.09808)
    (5.96410,4.59808)--(6.83013,5.09808)
    (5.96410,5.59808)--(6.83013,5.09808)
    (5.96410,5.59808)--(6.46410,6.46410)
    (5.96410,7.33013)--(5.96410,8.33013)
    (5.96410,7.33013)--(6.46410,6.46410)
    (5.96410,7.33013)--(6.96410,7.33013)
    (5.96410,8.33013)--(6.46410,9.19615)
    (5.96410,8.33013)--(6.96410,8.33013)
    (6.83013,3.09808)--(6.83013,4.09808)
    (6.83013,3.09808)--(7.33013,2.23205)
    (6.83013,3.09808)--(7.83013,3.09808)
    (6.83013,4.09808)--(6.83013,5.09808)
    (6.83013,4.09808)--(7.83013,4.09808)
    (6.83013,5.09808)--(7.33013,5.96410)
    (6.83013,5.09808)--(7.83013,5.09808)
    (6.46410,6.46410)--(7.33013,5.96410)
    (6.46410,6.46410)--(6.96410,7.33013)
    (6.46410,9.19615)--(6.46410,10.19615)
    (6.46410,9.19615)--(7.33013,9.69615)
    (6.46410,9.19615)--(6.96410,8.33013)
    (7.33013,5.96410)--(7.83013,5.09808)
    (7.33013,5.96410)--(7.83013,6.83013)
    (7.33013,5.96410)--(8.33013,5.96410)
    (6.96410,7.33013)--(6.96410,8.33013)
    (6.96410,7.33013)--(7.83013,6.83013)
    (6.96410,7.33013)--(7.83013,7.83013)
    (6.96410,8.33013)--(7.83013,7.83013)
    (6.96410,8.33013)--(7.83013,8.83013)
    (7.83013,4.09808)--(7.83013,5.09808)
    (7.83013,5.09808)--(8.33013,5.96410)
    (7.83013,5.09808)--(8.83013,5.09808)
    (7.83013,6.83013)--(7.83013,7.83013)
    (7.83013,6.83013)--(8.33013,5.96410)
    (7.83013,6.83013)--(8.83013,6.83013)
    (8.33013,5.96410)--(8.83013,5.09808)
    (8.33013,5.96410)--(8.83013,6.83013)
    (8.33013,5.96410)--(9.33013,5.96410)
    (8.83013,4.09808)--(8.83013,5.09808)
    (8.83013,5.09808)--(9.33013,5.96410)
    (8.83013,5.09808)--(9.83013,5.09808)
    (8.83013,6.83013)--(8.83013,7.83013)
    (8.83013,6.83013)--(9.33013,5.96410)
    (8.83013,6.83013)--(9.83013,6.83013)
    (9.33013,5.96410)--(9.83013,5.09808)
    (9.33013,5.96410)--(9.83013,6.83013)
    (9.33013,5.96410)--(10.33013,5.96410)
    (9.83013,4.09808)--(9.83013,5.09808)
    (9.83013,5.09808)--(10.69615,4.59808)
    (9.83013,5.09808)--(10.33013,5.96410)
    (9.83013,6.83013)--(9.83013,7.83013)
    (9.83013,6.83013)--(10.69615,7.33013)
    (9.83013,6.83013)--(10.33013,5.96410)
    (10.33013,5.96410)--(11.19615,5.46410)
    (10.33013,5.96410)--(11.19615,6.46410);
  \draw[regionInk,line width=.64pt] (7.83013,4.09808)--(8.83013,4.09808)--(9.83013,4.09808)--(10.69615,4.59808)--(11.19615,5.46410)--(11.19615,6.46410)--(10.69615,7.33013)--(9.83013,7.83013)--(8.83013,7.83013)--(7.83013,7.83013)--(7.83013,8.83013)--(7.33013,9.69615)--(6.46410,10.19615)--(5.46410,10.19615)--(4.59808,9.69615)--(4.09808,10.56218)--(3.59808,11.42820)--(2.73205,11.92820)--(1.73205,11.92820)--(0.86603,11.42820)--(0.36603,10.56218)--(0.36603,9.56218)--(0.86603,8.69615)--(1.36603,7.83013)--(0.50000,7.33013)--(0.00000,6.46410)--(0.00000,5.46410)--(0.50000,4.59808)--(1.36603,4.09808)--(0.86603,3.23205)--(0.36603,2.36603)--(0.36603,1.36603)--(0.86603,0.50000)--(1.73205,0.00000)--(2.73205,0.00000)--(3.59808,0.50000)--(4.09808,1.36603)--(4.59808,2.23205)--(5.46410,1.73205)--(6.46410,1.73205)--(7.33013,2.23205)--(7.83013,3.09808)--cycle;
\end{tikzpicture}%
\hspace{19pt}%
\begin{tikzpicture}[x=11.55pt,y=11.55pt,line join=round,line cap=round]
  \fill[regionGold] (7.83013,4.09808)--(8.83013,4.09808)--(9.83013,4.09808)--(10.69615,4.59808)--(11.19615,5.46410)--(11.19615,6.46410)--(10.69615,7.33013)--(9.83013,7.83013)--(8.83013,7.83013)--(7.83013,7.83013)--(7.83013,8.83013)--(7.33013,9.69615)--(6.46410,10.19615)--(5.46410,10.19615)--(4.59808,9.69615)--(4.09808,10.56218)--(3.59808,11.42820)--(2.73205,11.92820)--(1.73205,11.92820)--(0.86603,11.42820)--(0.36603,10.56218)--(0.36603,9.56218)--(0.86603,8.69615)--(1.36603,7.83013)--(0.50000,7.33013)--(0.00000,6.46410)--(0.00000,5.46410)--(0.50000,4.59808)--(1.36603,4.09808)--(0.86603,3.23205)--(0.36603,2.36603)--(0.36603,1.36603)--(0.86603,0.50000)--(1.73205,0.00000)--(2.73205,0.00000)--(3.59808,0.50000)--(4.09808,1.36603)--(4.59808,2.23205)--(5.46410,1.73205)--(6.46410,1.73205)--(7.33013,2.23205)--(7.83013,3.09808)--cycle;
  \fill[regionBlue]
    (0.36603,9.56218)--(1.36603,9.56218)--(1.36603,10.56218)--(0.36603,10.56218)--cycle
    (0.86603,11.42820)--(1.36603,10.56218)--(2.23205,11.06218)--(1.73205,11.92820)--cycle
    (2.23205,11.06218)--(3.09808,10.56218)--(3.59808,11.42820)--(2.73205,11.92820)--cycle
    (1.36603,9.56218)--(1.86603,8.69615)--(2.73205,9.19615)--(2.23205,10.06218)--cycle
    (2.23205,10.06218)--(2.73205,9.19615)--(3.59808,9.69615)--(3.09808,10.56218)--cycle
    (0.00000,5.46410)--(1.00000,5.46410)--(1.00000,6.46410)--(0.00000,6.46410)--cycle
    (0.50000,7.33013)--(1.00000,6.46410)--(1.86603,6.96410)--(1.36603,7.83013)--cycle
    (1.86603,8.69615)--(2.36603,7.83013)--(3.23205,8.33013)--(2.73205,9.19615)--cycle
    (2.73205,9.19615)--(3.23205,8.33013)--(4.09808,8.83013)--(3.59808,9.69615)--cycle
    (1.86603,6.96410)--(2.73205,6.46410)--(3.23205,7.33013)--(2.36603,7.83013)--cycle
    (4.09808,8.83013)--(4.96410,8.33013)--(5.46410,9.19615)--(4.59808,9.69615)--cycle
    (5.46410,9.19615)--(6.46410,9.19615)--(6.46410,10.19615)--(5.46410,10.19615)--cycle
    (0.50000,4.59808)--(1.36603,4.09808)--(1.86603,4.96410)--(1.00000,5.46410)--cycle
    (2.73205,6.46410)--(3.59808,5.96410)--(4.09808,6.83013)--(3.23205,7.33013)--cycle
    (4.96410,7.33013)--(5.96410,7.33013)--(5.96410,8.33013)--(4.96410,8.33013)--cycle
    (0.36603,1.36603)--(1.36603,1.36603)--(1.36603,2.36603)--(0.36603,2.36603)--cycle
    (1.86603,4.96410)--(2.36603,4.09808)--(3.23205,4.59808)--(2.73205,5.46410)--cycle
    (2.73205,5.46410)--(3.23205,4.59808)--(4.09808,5.09808)--(3.59808,5.96410)--cycle
    (4.09808,6.83013)--(4.59808,5.96410)--(5.46410,6.46410)--(4.96410,7.33013)--cycle
    (5.96410,7.33013)--(6.96410,7.33013)--(6.96410,8.33013)--(5.96410,8.33013)--cycle
    (6.46410,9.19615)--(6.96410,8.33013)--(7.83013,8.83013)--(7.33013,9.69615)--cycle
    (1.36603,2.36603)--(2.23205,1.86603)--(2.73205,2.73205)--(1.86603,3.23205)--cycle
    (1.86603,3.23205)--(2.73205,2.73205)--(3.23205,3.59808)--(2.36603,4.09808)--cycle
    (4.09808,4.09808)--(5.09808,4.09808)--(5.09808,5.09808)--(4.09808,5.09808)--cycle
    (4.59808,5.96410)--(5.09808,5.09808)--(5.96410,5.59808)--(5.46410,6.46410)--cycle
    (0.86603,0.50000)--(1.73205,0.00000)--(2.23205,0.86603)--(1.36603,1.36603)--cycle
    (2.23205,1.86603)--(3.09808,1.36603)--(3.59808,2.23205)--(2.73205,2.73205)--cycle
    (2.73205,2.73205)--(3.59808,2.23205)--(4.09808,3.09808)--(3.23205,3.59808)--cycle
    (4.09808,3.09808)--(5.09808,3.09808)--(5.09808,4.09808)--(4.09808,4.09808)--cycle
    (5.96410,5.59808)--(6.83013,5.09808)--(7.33013,5.96410)--(6.46410,6.46410)--cycle
    (6.46410,6.46410)--(7.33013,5.96410)--(7.83013,6.83013)--(6.96410,7.33013)--cycle
    (7.83013,6.83013)--(8.83013,6.83013)--(8.83013,7.83013)--(7.83013,7.83013)--cycle
    (2.23205,0.86603)--(2.73205,0.00000)--(3.59808,0.50000)--(3.09808,1.36603)--cycle
    (6.83013,4.09808)--(7.83013,4.09808)--(7.83013,5.09808)--(6.83013,5.09808)--cycle
    (8.83013,6.83013)--(9.83013,6.83013)--(9.83013,7.83013)--(8.83013,7.83013)--cycle
    (4.59808,2.23205)--(5.46410,1.73205)--(5.96410,2.59808)--(5.09808,3.09808)--cycle
    (6.83013,3.09808)--(7.83013,3.09808)--(7.83013,4.09808)--(6.83013,4.09808)--cycle
    (7.83013,4.09808)--(8.83013,4.09808)--(8.83013,5.09808)--(7.83013,5.09808)--cycle
    (5.96410,2.59808)--(6.46410,1.73205)--(7.33013,2.23205)--(6.83013,3.09808)--cycle
    (8.83013,4.09808)--(9.83013,4.09808)--(9.83013,5.09808)--(8.83013,5.09808)--cycle
    (9.83013,6.83013)--(10.33013,5.96410)--(11.19615,6.46410)--(10.69615,7.33013)--cycle
    (9.83013,5.09808)--(10.69615,4.59808)--(11.19615,5.46410)--(10.33013,5.96410)--cycle;
  \draw[regionInk,line width=.31pt]
    (0.36603,1.36603)--(1.36603,1.36603)
    (0.36603,2.36603)--(1.36603,2.36603)
    (0.36603,9.56218)--(1.36603,9.56218)
    (0.36603,10.56218)--(1.36603,10.56218)
    (0.00000,5.46410)--(1.00000,5.46410)
    (0.00000,6.46410)--(1.00000,6.46410)
    (0.86603,0.50000)--(1.36603,1.36603)
    (0.86603,3.23205)--(1.36603,2.36603)
    (0.86603,3.23205)--(1.86603,3.23205)
    (0.86603,8.69615)--(1.36603,9.56218)
    (0.86603,8.69615)--(1.86603,8.69615)
    (0.86603,11.42820)--(1.36603,10.56218)
    (1.73205,0.00000)--(2.23205,0.86603)
    (1.73205,11.92820)--(2.23205,11.06218)
    (0.50000,4.59808)--(1.00000,5.46410)
    (0.50000,7.33013)--(1.00000,6.46410)
    (1.36603,1.36603)--(1.36603,2.36603)
    (1.36603,1.36603)--(2.23205,0.86603)
    (1.36603,1.36603)--(2.23205,1.86603)
    (1.36603,2.36603)--(2.23205,1.86603)
    (1.36603,2.36603)--(1.86603,3.23205)
    (1.36603,4.09808)--(1.86603,3.23205)
    (1.36603,4.09808)--(1.86603,4.96410)
    (1.36603,4.09808)--(2.36603,4.09808)
    (1.36603,7.83013)--(1.86603,6.96410)
    (1.36603,7.83013)--(1.86603,8.69615)
    (1.36603,7.83013)--(2.36603,7.83013)
    (1.36603,9.56218)--(1.36603,10.56218)
    (1.36603,9.56218)--(2.23205,10.06218)
    (1.36603,9.56218)--(1.86603,8.69615)
    (1.36603,10.56218)--(2.23205,10.06218)
    (1.36603,10.56218)--(2.23205,11.06218)
    (2.23205,0.86603)--(2.23205,1.86603)
    (2.23205,0.86603)--(3.09808,1.36603)
    (2.23205,0.86603)--(2.73205,0.00000)
    (2.23205,1.86603)--(3.09808,1.36603)
    (2.23205,1.86603)--(2.73205,2.73205)
    (2.23205,10.06218)--(2.23205,11.06218)
    (2.23205,10.06218)--(3.09808,10.56218)
    (2.23205,10.06218)--(2.73205,9.19615)
    (2.23205,11.06218)--(3.09808,10.56218)
    (2.23205,11.06218)--(2.73205,11.92820)
    (3.09808,1.36603)--(3.59808,0.50000)
    (3.09808,1.36603)--(3.59808,2.23205)
    (3.09808,1.36603)--(4.09808,1.36603)
    (3.09808,10.56218)--(3.59808,9.69615)
    (3.09808,10.56218)--(3.59808,11.42820)
    (3.09808,10.56218)--(4.09808,10.56218)
    (1.00000,5.46410)--(1.00000,6.46410)
    (1.00000,5.46410)--(1.86603,4.96410)
    (1.00000,5.46410)--(1.86603,5.96410)
    (1.00000,6.46410)--(1.86603,5.96410)
    (1.00000,6.46410)--(1.86603,6.96410)
    (1.86603,3.23205)--(2.73205,2.73205)
    (1.86603,3.23205)--(2.36603,4.09808)
    (1.86603,4.96410)--(1.86603,5.96410)
    (1.86603,4.96410)--(2.73205,5.46410)
    (1.86603,4.96410)--(2.36603,4.09808)
    (1.86603,5.96410)--(1.86603,6.96410)
    (1.86603,5.96410)--(2.73205,5.46410)
    (1.86603,5.96410)--(2.73205,6.46410)
    (1.86603,6.96410)--(2.73205,6.46410)
    (1.86603,6.96410)--(2.36603,7.83013)
    (1.86603,8.69615)--(2.73205,9.19615)
    (1.86603,8.69615)--(2.36603,7.83013)
    (2.73205,2.73205)--(3.59808,2.23205)
    (2.73205,2.73205)--(3.23205,3.59808)
    (2.73205,5.46410)--(2.73205,6.46410)
    (2.73205,5.46410)--(3.59808,5.96410)
    (2.73205,5.46410)--(3.23205,4.59808)
    (2.73205,6.46410)--(3.59808,5.96410)
    (2.73205,6.46410)--(3.23205,7.33013)
    (2.73205,9.19615)--(3.59808,9.69615)
    (2.73205,9.19615)--(3.23205,8.33013)
    (3.59808,2.23205)--(4.09808,1.36603)
    (3.59808,2.23205)--(4.09808,3.09808)
    (3.59808,2.23205)--(4.59808,2.23205)
    (3.59808,5.96410)--(4.09808,5.09808)
    (3.59808,5.96410)--(4.09808,6.83013)
    (3.59808,5.96410)--(4.59808,5.96410)
    (3.59808,9.69615)--(4.09808,8.83013)
    (3.59808,9.69615)--(4.09808,10.56218)
    (3.59808,9.69615)--(4.59808,9.69615)
    (2.36603,4.09808)--(3.23205,3.59808)
    (2.36603,4.09808)--(3.23205,4.59808)
    (2.36603,7.83013)--(3.23205,7.33013)
    (2.36603,7.83013)--(3.23205,8.33013)
    (3.23205,3.59808)--(3.23205,4.59808)
    (3.23205,3.59808)--(4.09808,3.09808)
    (3.23205,3.59808)--(4.09808,4.09808)
    (3.23205,4.59808)--(4.09808,4.09808)
    (3.23205,4.59808)--(4.09808,5.09808)
    (3.23205,7.33013)--(3.23205,8.33013)
    (3.23205,7.33013)--(4.09808,6.83013)
    (3.23205,7.33013)--(4.09808,7.83013)
    (3.23205,8.33013)--(4.09808,7.83013)
    (3.23205,8.33013)--(4.09808,8.83013)
    (4.09808,3.09808)--(4.09808,4.09808)
    (4.09808,3.09808)--(4.59808,2.23205)
    (4.09808,3.09808)--(5.09808,3.09808)
    (4.09808,4.09808)--(4.09808,5.09808)
    (4.09808,4.09808)--(5.09808,4.09808)
    (4.09808,5.09808)--(4.59808,5.96410)
    (4.09808,5.09808)--(5.09808,5.09808)
    (4.09808,6.83013)--(4.09808,7.83013)
    (4.09808,6.83013)--(4.96410,7.33013)
    (4.09808,6.83013)--(4.59808,5.96410)
    (4.09808,7.83013)--(4.09808,8.83013)
    (4.09808,7.83013)--(4.96410,7.33013)
    (4.09808,7.83013)--(4.96410,8.33013)
    (4.09808,8.83013)--(4.96410,8.33013)
    (4.09808,8.83013)--(4.59808,9.69615)
    (4.96410,7.33013)--(4.96410,8.33013)
    (4.96410,7.33013)--(5.46410,6.46410)
    (4.96410,7.33013)--(5.96410,7.33013)
    (4.96410,8.33013)--(5.46410,9.19615)
    (4.96410,8.33013)--(5.96410,8.33013)
    (4.59808,2.23205)--(5.09808,3.09808)
    (4.59808,5.96410)--(5.46410,6.46410)
    (4.59808,5.96410)--(5.09808,5.09808)
    (4.59808,9.69615)--(5.46410,9.19615)
    (5.46410,1.73205)--(5.96410,2.59808)
    (5.46410,6.46410)--(5.96410,5.59808)
    (5.46410,6.46410)--(5.96410,7.33013)
    (5.46410,6.46410)--(6.46410,6.46410)
    (5.46410,9.19615)--(5.46410,10.19615)
    (5.46410,9.19615)--(5.96410,8.33013)
    (5.46410,9.19615)--(6.46410,9.19615)
    (5.09808,3.09808)--(5.09808,4.09808)
    (5.09808,3.09808)--(5.96410,2.59808)
    (5.09808,3.09808)--(5.96410,3.59808)
    (5.09808,4.09808)--(5.09808,5.09808)
    (5.09808,4.09808)--(5.96410,3.59808)
    (5.09808,4.09808)--(5.96410,4.59808)
    (5.09808,5.09808)--(5.96410,4.59808)
    (5.09808,5.09808)--(5.96410,5.59808)
    (5.96410,2.59808)--(5.96410,3.59808)
    (5.96410,2.59808)--(6.83013,3.09808)
    (5.96410,2.59808)--(6.46410,1.73205)
    (5.96410,3.59808)--(5.96410,4.59808)
    (5.96410,3.59808)--(6.83013,3.09808)
    (5.96410,3.59808)--(6.83013,4.09808)
    (5.96410,4.59808)--(5.96410,5.59808)
    (5.96410,4.59808)--(6.83013,4.09808)
    (5.96410,4.59808)--(6.83013,5.09808)
    (5.96410,5.59808)--(6.83013,5.09808)
    (5.96410,5.59808)--(6.46410,6.46410)
    (5.96410,7.33013)--(5.96410,8.33013)
    (5.96410,7.33013)--(6.46410,6.46410)
    (5.96410,7.33013)--(6.96410,7.33013)
    (5.96410,8.33013)--(6.46410,9.19615)
    (5.96410,8.33013)--(6.96410,8.33013)
    (6.83013,3.09808)--(6.83013,4.09808)
    (6.83013,3.09808)--(7.33013,2.23205)
    (6.83013,3.09808)--(7.83013,3.09808)
    (6.83013,4.09808)--(6.83013,5.09808)
    (6.83013,4.09808)--(7.83013,4.09808)
    (6.83013,5.09808)--(7.33013,5.96410)
    (6.83013,5.09808)--(7.83013,5.09808)
    (6.46410,6.46410)--(7.33013,5.96410)
    (6.46410,6.46410)--(6.96410,7.33013)
    (6.46410,9.19615)--(6.46410,10.19615)
    (6.46410,9.19615)--(7.33013,9.69615)
    (6.46410,9.19615)--(6.96410,8.33013)
    (7.33013,5.96410)--(7.83013,5.09808)
    (7.33013,5.96410)--(7.83013,6.83013)
    (7.33013,5.96410)--(8.33013,5.96410)
    (6.96410,7.33013)--(6.96410,8.33013)
    (6.96410,7.33013)--(7.83013,6.83013)
    (6.96410,7.33013)--(7.83013,7.83013)
    (6.96410,8.33013)--(7.83013,7.83013)
    (6.96410,8.33013)--(7.83013,8.83013)
    (7.83013,4.09808)--(7.83013,5.09808)
    (7.83013,5.09808)--(8.33013,5.96410)
    (7.83013,5.09808)--(8.83013,5.09808)
    (7.83013,6.83013)--(7.83013,7.83013)
    (7.83013,6.83013)--(8.33013,5.96410)
    (7.83013,6.83013)--(8.83013,6.83013)
    (8.33013,5.96410)--(8.83013,5.09808)
    (8.33013,5.96410)--(8.83013,6.83013)
    (8.33013,5.96410)--(9.33013,5.96410)
    (8.83013,4.09808)--(8.83013,5.09808)
    (8.83013,5.09808)--(9.33013,5.96410)
    (8.83013,5.09808)--(9.83013,5.09808)
    (8.83013,6.83013)--(8.83013,7.83013)
    (8.83013,6.83013)--(9.33013,5.96410)
    (8.83013,6.83013)--(9.83013,6.83013)
    (9.33013,5.96410)--(9.83013,5.09808)
    (9.33013,5.96410)--(9.83013,6.83013)
    (9.33013,5.96410)--(10.33013,5.96410)
    (9.83013,4.09808)--(9.83013,5.09808)
    (9.83013,5.09808)--(10.69615,4.59808)
    (9.83013,5.09808)--(10.33013,5.96410)
    (9.83013,6.83013)--(9.83013,7.83013)
    (9.83013,6.83013)--(10.69615,7.33013)
    (9.83013,6.83013)--(10.33013,5.96410)
    (10.33013,5.96410)--(11.19615,5.46410)
    (10.33013,5.96410)--(11.19615,6.46410);
  \draw[regionInk,line width=.64pt] (7.83013,4.09808)--(8.83013,4.09808)--(9.83013,4.09808)--(10.69615,4.59808)--(11.19615,5.46410)--(11.19615,6.46410)--(10.69615,7.33013)--(9.83013,7.83013)--(8.83013,7.83013)--(7.83013,7.83013)--(7.83013,8.83013)--(7.33013,9.69615)--(6.46410,10.19615)--(5.46410,10.19615)--(4.59808,9.69615)--(4.09808,10.56218)--(3.59808,11.42820)--(2.73205,11.92820)--(1.73205,11.92820)--(0.86603,11.42820)--(0.36603,10.56218)--(0.36603,9.56218)--(0.86603,8.69615)--(1.36603,7.83013)--(0.50000,7.33013)--(0.00000,6.46410)--(0.00000,5.46410)--(0.50000,4.59808)--(1.36603,4.09808)--(0.86603,3.23205)--(0.36603,2.36603)--(0.36603,1.36603)--(0.86603,0.50000)--(1.73205,0.00000)--(2.73205,0.00000)--(3.59808,0.50000)--(4.09808,1.36603)--(4.59808,2.23205)--(5.46410,1.73205)--(6.46410,1.73205)--(7.33013,2.23205)--(7.83013,3.09808)--cycle;
\end{tikzpicture}%
\hspace{19pt}%
\begin{tikzpicture}[x=11.55pt,y=11.55pt,line join=round,line cap=round]
  \fill[regionGold] (7.83013,4.09808)--(8.83013,4.09808)--(9.83013,4.09808)--(10.69615,4.59808)--(11.19615,5.46410)--(11.19615,6.46410)--(10.69615,7.33013)--(9.83013,7.83013)--(8.83013,7.83013)--(7.83013,7.83013)--(7.83013,8.83013)--(7.33013,9.69615)--(6.46410,10.19615)--(5.46410,10.19615)--(4.59808,9.69615)--(4.09808,10.56218)--(3.59808,11.42820)--(2.73205,11.92820)--(1.73205,11.92820)--(0.86603,11.42820)--(0.36603,10.56218)--(0.36603,9.56218)--(0.86603,8.69615)--(1.36603,7.83013)--(0.50000,7.33013)--(0.00000,6.46410)--(0.00000,5.46410)--(0.50000,4.59808)--(1.36603,4.09808)--(0.86603,3.23205)--(0.36603,2.36603)--(0.36603,1.36603)--(0.86603,0.50000)--(1.73205,0.00000)--(2.73205,0.00000)--(3.59808,0.50000)--(4.09808,1.36603)--(4.59808,2.23205)--(5.46410,1.73205)--(6.46410,1.73205)--(7.33013,2.23205)--(7.83013,3.09808)--cycle;
  \fill[regionBlue]
    (0.36603,9.56218)--(1.36603,9.56218)--(1.36603,10.56218)--(0.36603,10.56218)--cycle
    (0.86603,11.42820)--(1.36603,10.56218)--(2.23205,11.06218)--(1.73205,11.92820)--cycle
    (2.23205,11.06218)--(3.09808,10.56218)--(3.59808,11.42820)--(2.73205,11.92820)--cycle
    (1.36603,9.56218)--(1.86603,8.69615)--(2.73205,9.19615)--(2.23205,10.06218)--cycle
    (2.23205,10.06218)--(2.73205,9.19615)--(3.59808,9.69615)--(3.09808,10.56218)--cycle
    (0.00000,5.46410)--(1.00000,5.46410)--(1.00000,6.46410)--(0.00000,6.46410)--cycle
    (0.50000,7.33013)--(1.00000,6.46410)--(1.86603,6.96410)--(1.36603,7.83013)--cycle
    (1.86603,8.69615)--(2.36603,7.83013)--(3.23205,8.33013)--(2.73205,9.19615)--cycle
    (2.73205,9.19615)--(3.23205,8.33013)--(4.09808,8.83013)--(3.59808,9.69615)--cycle
    (1.86603,6.96410)--(2.73205,6.46410)--(3.23205,7.33013)--(2.36603,7.83013)--cycle
    (4.09808,8.83013)--(4.96410,8.33013)--(5.46410,9.19615)--(4.59808,9.69615)--cycle
    (5.46410,9.19615)--(6.46410,9.19615)--(6.46410,10.19615)--(5.46410,10.19615)--cycle
    (0.50000,4.59808)--(1.36603,4.09808)--(1.86603,4.96410)--(1.00000,5.46410)--cycle
    (2.73205,5.46410)--(3.73205,5.46410)--(3.73205,6.46410)--(2.73205,6.46410)--cycle
    (3.23205,7.33013)--(3.73205,6.46410)--(4.59808,6.96410)--(4.09808,7.83013)--cycle
    (4.09808,7.83013)--(4.59808,6.96410)--(5.46410,7.46410)--(4.96410,8.33013)--cycle
    (0.36603,2.36603)--(1.23205,1.86603)--(1.73205,2.73205)--(0.86603,3.23205)--cycle
    (0.86603,3.23205)--(1.73205,2.73205)--(2.23205,3.59808)--(1.36603,4.09808)--cycle
    (1.36603,4.09808)--(2.23205,3.59808)--(2.73205,4.46410)--(1.86603,4.96410)--cycle
    (2.73205,4.46410)--(3.73205,4.46410)--(3.73205,5.46410)--(2.73205,5.46410)--cycle
    (5.46410,6.46410)--(6.46410,6.46410)--(6.46410,7.46410)--(5.46410,7.46410)--cycle
    (6.46410,9.19615)--(6.96410,8.33013)--(7.83013,8.83013)--(7.33013,9.69615)--cycle
    (0.36603,1.36603)--(0.86603,0.50000)--(1.73205,1.00000)--(1.23205,1.86603)--cycle
    (5.46410,5.46410)--(6.46410,5.46410)--(6.46410,6.46410)--(5.46410,6.46410)--cycle
    (6.46410,7.46410)--(7.33013,6.96410)--(7.83013,7.83013)--(6.96410,8.33013)--cycle
    (1.73205,0.00000)--(2.73205,0.00000)--(2.73205,1.00000)--(1.73205,1.00000)--cycle
    (3.73205,4.46410)--(4.23205,3.59808)--(5.09808,4.09808)--(4.59808,4.96410)--cycle
    (4.59808,4.96410)--(5.09808,4.09808)--(5.96410,4.59808)--(5.46410,5.46410)--cycle
    (7.33013,5.96410)--(8.33013,5.96410)--(8.33013,6.96410)--(7.33013,6.96410)--cycle
    (2.73205,1.00000)--(3.59808,0.50000)--(4.09808,1.36603)--(3.23205,1.86603)--cycle
    (3.23205,1.86603)--(4.09808,1.36603)--(4.59808,2.23205)--(3.73205,2.73205)--cycle
    (3.73205,2.73205)--(4.59808,2.23205)--(5.09808,3.09808)--(4.23205,3.59808)--cycle
    (5.96410,4.59808)--(6.83013,4.09808)--(7.33013,4.96410)--(6.46410,5.46410)--cycle
    (7.33013,4.96410)--(8.33013,4.96410)--(8.33013,5.96410)--(7.33013,5.96410)--cycle
    (8.33013,5.96410)--(9.33013,5.96410)--(9.33013,6.96410)--(8.33013,6.96410)--cycle
    (4.59808,2.23205)--(5.46410,1.73205)--(5.96410,2.59808)--(5.09808,3.09808)--cycle
    (6.83013,3.09808)--(7.83013,3.09808)--(7.83013,4.09808)--(6.83013,4.09808)--cycle
    (8.33013,4.96410)--(9.33013,4.96410)--(9.33013,5.96410)--(8.33013,5.96410)--cycle
    (9.33013,6.96410)--(10.19615,6.46410)--(10.69615,7.33013)--(9.83013,7.83013)--cycle
    (5.96410,2.59808)--(6.46410,1.73205)--(7.33013,2.23205)--(6.83013,3.09808)--cycle
    (10.19615,5.46410)--(11.19615,5.46410)--(11.19615,6.46410)--(10.19615,6.46410)--cycle
    (9.33013,4.96410)--(9.83013,4.09808)--(10.69615,4.59808)--(10.19615,5.46410)--cycle;
  \draw[regionInk,line width=.31pt]
    (0.36603,1.36603)--(1.23205,1.86603)
    (0.36603,2.36603)--(1.23205,1.86603)
    (0.36603,9.56218)--(1.36603,9.56218)
    (0.36603,10.56218)--(1.36603,10.56218)
    (1.23205,1.86603)--(1.73205,1.00000)
    (1.23205,1.86603)--(1.73205,2.73205)
    (1.23205,1.86603)--(2.23205,1.86603)
    (0.00000,5.46410)--(1.00000,5.46410)
    (0.00000,6.46410)--(1.00000,6.46410)
    (0.86603,0.50000)--(1.73205,1.00000)
    (0.86603,3.23205)--(1.73205,2.73205)
    (0.86603,8.69615)--(1.36603,9.56218)
    (0.86603,8.69615)--(1.86603,8.69615)
    (0.86603,11.42820)--(1.36603,10.56218)
    (1.73205,0.00000)--(1.73205,1.00000)
    (1.73205,1.00000)--(2.23205,1.86603)
    (1.73205,1.00000)--(2.73205,1.00000)
    (1.73205,2.73205)--(2.23205,1.86603)
    (1.73205,2.73205)--(2.23205,3.59808)
    (1.73205,2.73205)--(2.73205,2.73205)
    (1.73205,11.92820)--(2.23205,11.06218)
    (0.50000,4.59808)--(1.00000,5.46410)
    (0.50000,7.33013)--(1.00000,6.46410)
    (1.36603,4.09808)--(2.23205,3.59808)
    (1.36603,4.09808)--(1.86603,4.96410)
    (1.36603,7.83013)--(1.86603,6.96410)
    (1.36603,7.83013)--(1.86603,8.69615)
    (1.36603,7.83013)--(2.36603,7.83013)
    (1.36603,9.56218)--(1.36603,10.56218)
    (1.36603,9.56218)--(2.23205,10.06218)
    (1.36603,9.56218)--(1.86603,8.69615)
    (1.36603,10.56218)--(2.23205,10.06218)
    (1.36603,10.56218)--(2.23205,11.06218)
    (2.23205,1.86603)--(2.73205,1.00000)
    (2.23205,1.86603)--(2.73205,2.73205)
    (2.23205,1.86603)--(3.23205,1.86603)
    (2.23205,3.59808)--(2.73205,2.73205)
    (2.23205,3.59808)--(2.73205,4.46410)
    (2.23205,3.59808)--(3.23205,3.59808)
    (2.23205,10.06218)--(2.23205,11.06218)
    (2.23205,10.06218)--(3.09808,10.56218)
    (2.23205,10.06218)--(2.73205,9.19615)
    (2.23205,11.06218)--(3.09808,10.56218)
    (2.23205,11.06218)--(2.73205,11.92820)
    (3.09808,10.56218)--(3.59808,9.69615)
    (3.09808,10.56218)--(3.59808,11.42820)
    (3.09808,10.56218)--(4.09808,10.56218)
    (1.00000,5.46410)--(1.00000,6.46410)
    (1.00000,5.46410)--(1.86603,4.96410)
    (1.00000,5.46410)--(1.86603,5.96410)
    (1.00000,6.46410)--(1.86603,5.96410)
    (1.00000,6.46410)--(1.86603,6.96410)
    (1.86603,4.96410)--(1.86603,5.96410)
    (1.86603,4.96410)--(2.73205,4.46410)
    (1.86603,4.96410)--(2.73205,5.46410)
    (1.86603,5.96410)--(1.86603,6.96410)
    (1.86603,5.96410)--(2.73205,5.46410)
    (1.86603,5.96410)--(2.73205,6.46410)
    (1.86603,6.96410)--(2.73205,6.46410)
    (1.86603,6.96410)--(2.36603,7.83013)
    (1.86603,8.69615)--(2.73205,9.19615)
    (1.86603,8.69615)--(2.36603,7.83013)
    (2.73205,0.00000)--(2.73205,1.00000)
    (2.73205,1.00000)--(3.59808,0.50000)
    (2.73205,1.00000)--(3.23205,1.86603)
    (2.73205,2.73205)--(3.23205,1.86603)
    (2.73205,2.73205)--(3.23205,3.59808)
    (2.73205,2.73205)--(3.73205,2.73205)
    (2.73205,4.46410)--(2.73205,5.46410)
    (2.73205,4.46410)--(3.23205,3.59808)
    (2.73205,4.46410)--(3.73205,4.46410)
    (2.73205,5.46410)--(2.73205,6.46410)
    (2.73205,5.46410)--(3.73205,5.46410)
    (2.73205,6.46410)--(3.23205,7.33013)
    (2.73205,6.46410)--(3.73205,6.46410)
    (2.73205,9.19615)--(3.59808,9.69615)
    (2.73205,9.19615)--(3.23205,8.33013)
    (3.59808,9.69615)--(4.09808,8.83013)
    (3.59808,9.69615)--(4.09808,10.56218)
    (3.59808,9.69615)--(4.59808,9.69615)
    (2.36603,7.83013)--(3.23205,7.33013)
    (2.36603,7.83013)--(3.23205,8.33013)
    (3.23205,1.86603)--(4.09808,1.36603)
    (3.23205,1.86603)--(3.73205,2.73205)
    (3.23205,3.59808)--(3.73205,2.73205)
    (3.23205,3.59808)--(3.73205,4.46410)
    (3.23205,3.59808)--(4.23205,3.59808)
    (3.23205,7.33013)--(3.23205,8.33013)
    (3.23205,7.33013)--(4.09808,7.83013)
    (3.23205,7.33013)--(3.73205,6.46410)
    (3.23205,8.33013)--(4.09808,7.83013)
    (3.23205,8.33013)--(4.09808,8.83013)
    (4.09808,7.83013)--(4.09808,8.83013)
    (4.09808,7.83013)--(4.96410,8.33013)
    (4.09808,7.83013)--(4.59808,6.96410)
    (4.09808,8.83013)--(4.96410,8.33013)
    (4.09808,8.83013)--(4.59808,9.69615)
    (4.96410,8.33013)--(5.46410,7.46410)
    (4.96410,8.33013)--(5.46410,9.19615)
    (4.96410,8.33013)--(5.96410,8.33013)
    (3.73205,2.73205)--(4.59808,2.23205)
    (3.73205,2.73205)--(4.23205,3.59808)
    (3.73205,4.46410)--(3.73205,5.46410)
    (3.73205,4.46410)--(4.59808,4.96410)
    (3.73205,4.46410)--(4.23205,3.59808)
    (3.73205,5.46410)--(3.73205,6.46410)
    (3.73205,5.46410)--(4.59808,4.96410)
    (3.73205,5.46410)--(4.59808,5.96410)
    (3.73205,6.46410)--(4.59808,5.96410)
    (3.73205,6.46410)--(4.59808,6.96410)
    (4.59808,2.23205)--(5.09808,3.09808)
    (4.59808,4.96410)--(4.59808,5.96410)
    (4.59808,4.96410)--(5.46410,5.46410)
    (4.59808,4.96410)--(5.09808,4.09808)
    (4.59808,5.96410)--(4.59808,6.96410)
    (4.59808,5.96410)--(5.46410,5.46410)
    (4.59808,5.96410)--(5.46410,6.46410)
    (4.59808,6.96410)--(5.46410,6.46410)
    (4.59808,6.96410)--(5.46410,7.46410)
    (4.59808,9.69615)--(5.46410,9.19615)
    (5.46410,1.73205)--(5.96410,2.59808)
    (5.46410,5.46410)--(5.46410,6.46410)
    (5.46410,5.46410)--(5.96410,4.59808)
    (5.46410,5.46410)--(6.46410,5.46410)
    (5.46410,6.46410)--(5.46410,7.46410)
    (5.46410,6.46410)--(6.46410,6.46410)
    (5.46410,7.46410)--(5.96410,8.33013)
    (5.46410,7.46410)--(6.46410,7.46410)
    (5.46410,9.19615)--(5.46410,10.19615)
    (5.46410,9.19615)--(5.96410,8.33013)
    (5.46410,9.19615)--(6.46410,9.19615)
    (4.23205,3.59808)--(5.09808,3.09808)
    (4.23205,3.59808)--(5.09808,4.09808)
    (5.09808,3.09808)--(5.09808,4.09808)
    (5.09808,3.09808)--(5.96410,2.59808)
    (5.09808,3.09808)--(5.96410,3.59808)
    (5.09808,4.09808)--(5.96410,3.59808)
    (5.09808,4.09808)--(5.96410,4.59808)
    (5.96410,2.59808)--(5.96410,3.59808)
    (5.96410,2.59808)--(6.83013,3.09808)
    (5.96410,2.59808)--(6.46410,1.73205)
    (5.96410,3.59808)--(5.96410,4.59808)
    (5.96410,3.59808)--(6.83013,3.09808)
    (5.96410,3.59808)--(6.83013,4.09808)
    (5.96410,4.59808)--(6.83013,4.09808)
    (5.96410,4.59808)--(6.46410,5.46410)
    (5.96410,8.33013)--(6.46410,7.46410)
    (5.96410,8.33013)--(6.46410,9.19615)
    (5.96410,8.33013)--(6.96410,8.33013)
    (6.83013,3.09808)--(6.83013,4.09808)
    (6.83013,3.09808)--(7.33013,2.23205)
    (6.83013,3.09808)--(7.83013,3.09808)
    (6.83013,4.09808)--(7.33013,4.96410)
    (6.83013,4.09808)--(7.83013,4.09808)
    (6.46410,5.46410)--(6.46410,6.46410)
    (6.46410,5.46410)--(7.33013,4.96410)
    (6.46410,5.46410)--(7.33013,5.96410)
    (6.46410,6.46410)--(6.46410,7.46410)
    (6.46410,6.46410)--(7.33013,5.96410)
    (6.46410,6.46410)--(7.33013,6.96410)
    (6.46410,7.46410)--(7.33013,6.96410)
    (6.46410,7.46410)--(6.96410,8.33013)
    (6.46410,9.19615)--(6.46410,10.19615)
    (6.46410,9.19615)--(7.33013,9.69615)
    (6.46410,9.19615)--(6.96410,8.33013)
    (7.33013,4.96410)--(7.33013,5.96410)
    (7.33013,4.96410)--(7.83013,4.09808)
    (7.33013,4.96410)--(8.33013,4.96410)
    (7.33013,5.96410)--(7.33013,6.96410)
    (7.33013,5.96410)--(8.33013,5.96410)
    (7.33013,6.96410)--(7.83013,7.83013)
    (7.33013,6.96410)--(8.33013,6.96410)
    (6.96410,8.33013)--(7.83013,7.83013)
    (6.96410,8.33013)--(7.83013,8.83013)
    (7.83013,4.09808)--(8.33013,4.96410)
    (7.83013,7.83013)--(8.33013,6.96410)
    (8.33013,4.96410)--(8.33013,5.96410)
    (8.33013,4.96410)--(8.83013,4.09808)
    (8.33013,4.96410)--(9.33013,4.96410)
    (8.33013,5.96410)--(8.33013,6.96410)
    (8.33013,5.96410)--(9.33013,5.96410)
    (8.33013,6.96410)--(8.83013,7.83013)
    (8.33013,6.96410)--(9.33013,6.96410)
    (8.83013,4.09808)--(9.33013,4.96410)
    (8.83013,7.83013)--(9.33013,6.96410)
    (9.33013,4.96410)--(9.33013,5.96410)
    (9.33013,4.96410)--(10.19615,5.46410)
    (9.33013,4.96410)--(9.83013,4.09808)
    (9.33013,5.96410)--(9.33013,6.96410)
    (9.33013,5.96410)--(10.19615,5.46410)
    (9.33013,5.96410)--(10.19615,6.46410)
    (9.33013,6.96410)--(10.19615,6.46410)
    (9.33013,6.96410)--(9.83013,7.83013)
    (10.19615,5.46410)--(10.19615,6.46410)
    (10.19615,5.46410)--(10.69615,4.59808)
    (10.19615,5.46410)--(11.19615,5.46410)
    (10.19615,6.46410)--(10.69615,7.33013)
    (10.19615,6.46410)--(11.19615,6.46410);
  \draw[regionInk,line width=.64pt] (7.83013,4.09808)--(8.83013,4.09808)--(9.83013,4.09808)--(10.69615,4.59808)--(11.19615,5.46410)--(11.19615,6.46410)--(10.69615,7.33013)--(9.83013,7.83013)--(8.83013,7.83013)--(7.83013,7.83013)--(7.83013,8.83013)--(7.33013,9.69615)--(6.46410,10.19615)--(5.46410,10.19615)--(4.59808,9.69615)--(4.09808,10.56218)--(3.59808,11.42820)--(2.73205,11.92820)--(1.73205,11.92820)--(0.86603,11.42820)--(0.36603,10.56218)--(0.36603,9.56218)--(0.86603,8.69615)--(1.36603,7.83013)--(0.50000,7.33013)--(0.00000,6.46410)--(0.00000,5.46410)--(0.50000,4.59808)--(1.36603,4.09808)--(0.86603,3.23205)--(0.36603,2.36603)--(0.36603,1.36603)--(0.86603,0.50000)--(1.73205,0.00000)--(2.73205,0.00000)--(3.59808,0.50000)--(4.09808,1.36603)--(4.59808,2.23205)--(5.46410,1.73205)--(6.46410,1.73205)--(7.33013,2.23205)--(7.83013,3.09808)--cycle;
\end{tikzpicture}%
\caption{Three tilings of the same region by $42$ squares and $90$ equilateral triangles.}
\label{fig:three}
\end{figure}
\endgroup

\smallskip

\subsection{Puzzles}\label{ss:puzzle}
A \defn{region} \ts in the triangular grid is a union of elementary triangles.
A \defn{puzzle} assigns a label to each unit edge of the region so that
each elementary triangle is a rotated copy of one of the five pieces below.
\begin{equation}\label{eq:pieces}
\vcenter{\hbox{%
\begin{tikzpicture}[x=1.28cm,y=1.28cm,line cap=round,line width=.85pt,
    every node/.style={font=\small,inner sep=1.5pt},
    edge0/.style={darkblue},edge1/.style={darkred},edge2/.style={black}]
  \foreach \pieceX/\pieceBase/\pieceRight/\pieceLeft/\pieceFill in
    {0/0/0/0/darkblue!16,1.8/1/1/1/darkred!15,
     3.6/0/1/2/black!3,5.4/1/2/0/black!3,7.2/2/0/1/black!3}
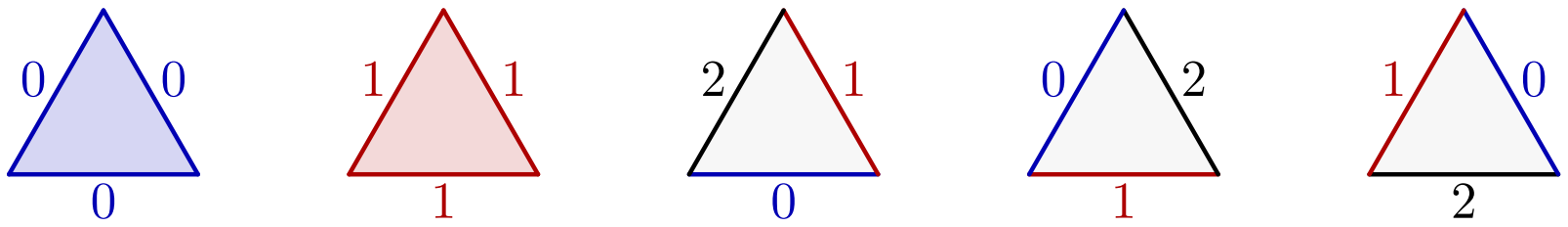
{
    \begin{scope}[shift={(\pieceX,0)}]
      \fill[\pieceFill] (0,0)--(1,0)--(60:1)--cycle;
      \draw[edge\pieceBase] (0,0)--node[below] {$\pieceBase$} (1,0);
      \draw[edge\pieceRight] (1,0)--node[anchor=210] {$\pieceRight$} (60:1);
      \draw[edge\pieceLeft] (60:1)--node[anchor=330] {$\pieceLeft$} (0,0);
    \end{scope}
  }
\end{tikzpicture}}}
\end{equation}
These are the ordinary \defna{Knutson--Tao puzzles}~\cite{KTW04,KT03},
with the short diagonal of each \defng{rhombus} \ts labeled~$2$.  On each mixed
triangle, the labels~$0,1,2$ occur in counterclockwise order.
Our second main result concerns the extension of boundary labels.

\smallskip
\begin{thm}\label{thm:kt}
Given a simply connected region in the triangular grid and a label in
\ts $\{0,1,2\}$ \ts on each unit boundary edge, one can decide in
polynomial time whether the labeling extends to a puzzle.
\end{thm}
\smallskip

Purbhoo \cite[\S2.4]{Pur} and Zinn-Justin \cite[App.~A]{ZJ}
described a bijection relating the two models.
For the triangular puzzles of~\S\ref{ss:puzzle}, erase the diagonals
labeled~$2$ and rotate the vectors of the $1$-edges clockwise
by~$30^\circ$, leaving the vectors of the $0$-edges unchanged.
The rhombi become squares and the triangles remain equilateral.
The three boundary words determine a polygon whose square--triangle
tilings correspond bijectively to the puzzles.

\begin{figure}[htb]
\centering
\begin{tikzpicture}[scale=0.534,baseline=(current bounding box.center),line join=round]
\fill[black!3] (0.0000,0.0000)--(1.0000,0.0000)--(0.5000,0.8660)--cycle;
\fill[black!3] (1.0000,0.0000)--(1.5000,0.8660)--(0.5000,0.8660)--cycle;
\fill[darkblue!16] (1.0000,0.0000)--(2.0000,0.0000)--(1.5000,0.8660)--cycle;
\fill[darkblue!16] (2.0000,0.0000)--(2.5000,0.8660)--(1.5000,0.8660)--cycle;
\fill[black!3] (2.0000,0.0000)--(3.0000,0.0000)--(2.5000,0.8660)--cycle;
\fill[black!3] (3.0000,0.0000)--(3.5000,0.8660)--(2.5000,0.8660)--cycle;
\fill[darkblue!16] (3.0000,0.0000)--(4.0000,0.0000)--(3.5000,0.8660)--cycle;
\fill[black!3] (4.0000,0.0000)--(4.5000,0.8660)--(3.5000,0.8660)--cycle;
\fill[darkred!15] (4.0000,0.0000)--(5.0000,0.0000)--(4.5000,0.8660)--cycle;
\fill[black!3] (5.0000,0.0000)--(5.5000,0.8660)--(4.5000,0.8660)--cycle;
\fill[black!3] (5.0000,0.0000)--(6.0000,0.0000)--(5.5000,0.8660)--cycle;
\fill[darkred!15] (0.5000,0.8660)--(1.5000,0.8660)--(1.0000,1.7321)--cycle;
\fill[black!3] (1.5000,0.8660)--(2.0000,1.7321)--(1.0000,1.7321)--cycle;
\fill[black!3] (1.5000,0.8660)--(2.5000,0.8660)--(2.0000,1.7321)--cycle;
\fill[darkred!15] (2.5000,0.8660)--(3.0000,1.7321)--(2.0000,1.7321)--cycle;
\fill[darkred!15] (2.5000,0.8660)--(3.5000,0.8660)--(3.0000,1.7321)--cycle;
\fill[darkred!15] (3.5000,0.8660)--(4.0000,1.7321)--(3.0000,1.7321)--cycle;
\fill[black!3] (3.5000,0.8660)--(4.5000,0.8660)--(4.0000,1.7321)--cycle;
\fill[darkblue!16] (4.5000,0.8660)--(5.0000,1.7321)--(4.0000,1.7321)--cycle;
\fill[darkblue!16] (4.5000,0.8660)--(5.5000,0.8660)--(5.0000,1.7321)--cycle;
\fill[darkblue!16] (1.0000,1.7321)--(2.0000,1.7321)--(1.5000,2.5981)--cycle;
\fill[black!3] (2.0000,1.7321)--(2.5000,2.5981)--(1.5000,2.5981)--cycle;
\fill[darkred!15] (2.0000,1.7321)--(3.0000,1.7321)--(2.5000,2.5981)--cycle;
\fill[darkred!15] (3.0000,1.7321)--(3.5000,2.5981)--(2.5000,2.5981)--cycle;
\fill[darkred!15] (3.0000,1.7321)--(4.0000,1.7321)--(3.5000,2.5981)--cycle;
\fill[black!3] (4.0000,1.7321)--(4.5000,2.5981)--(3.5000,2.5981)--cycle;
\fill[black!3] (4.0000,1.7321)--(5.0000,1.7321)--(4.5000,2.5981)--cycle;
\fill[black!3] (1.5000,2.5981)--(2.5000,2.5981)--(2.0000,3.4641)--cycle;
\fill[darkblue!16] (2.5000,2.5981)--(3.0000,3.4641)--(2.0000,3.4641)--cycle;
\fill[black!3] (2.5000,2.5981)--(3.5000,2.5981)--(3.0000,3.4641)--cycle;
\fill[black!3] (3.5000,2.5981)--(4.0000,3.4641)--(3.0000,3.4641)--cycle;
\fill[darkblue!16] (3.5000,2.5981)--(4.5000,2.5981)--(4.0000,3.4641)--cycle;
\fill[darkblue!16] (2.0000,3.4641)--(3.0000,3.4641)--(2.5000,4.3301)--cycle;
\fill[black!3] (3.0000,3.4641)--(3.5000,4.3301)--(2.5000,4.3301)--cycle;
\fill[darkred!15] (3.0000,3.4641)--(4.0000,3.4641)--(3.5000,4.3301)--cycle;
\fill[black!3] (2.5000,4.3301)--(3.5000,4.3301)--(3.0000,5.1962)--cycle;
\draw[darkred,line width=0.77pt] (0.0000,0.0000)--(1.0000,0.0000);
\node[darkred,inner sep=0pt] at (0.5000,-0.2600) {\scriptsize$1$};
\draw[darkblue,line width=0.77pt] (0.0000,0.0000)--(0.5000,0.8660);
\node[darkblue,inner sep=0pt] at (0.0248,0.5630) {\scriptsize$0$};
\draw[darkred,line width=0.77pt] (5.5000,0.8660)--(6.0000,0.0000);
\node[darkred,inner sep=0pt] at (5.9752,0.5630) {\scriptsize$1$};
\draw[darkblue,line width=0.77pt] (1.0000,0.0000)--(2.0000,0.0000);
\node[darkblue,inner sep=0pt] at (1.5000,-0.2600) {\scriptsize$0$};
\draw[darkred,line width=0.77pt] (0.5000,0.8660)--(1.0000,1.7321);
\node[darkred,inner sep=0pt] at (0.5248,1.4290) {\scriptsize$1$};
\draw[darkblue,line width=0.77pt] (5.0000,1.7321)--(5.5000,0.8660);
\node[darkblue,inner sep=0pt] at (5.4752,1.4290) {\scriptsize$0$};
\draw[darkred,line width=0.77pt] (2.0000,0.0000)--(3.0000,0.0000);
\node[darkred,inner sep=0pt] at (2.5000,-0.2600) {\scriptsize$1$};
\draw[darkblue,line width=0.77pt] (1.0000,1.7321)--(1.5000,2.5981);
\node[darkblue,inner sep=0pt] at (1.0248,2.2951) {\scriptsize$0$};
\draw[darkred,line width=0.77pt] (4.5000,2.5981)--(5.0000,1.7321);
\node[darkred,inner sep=0pt] at (4.9752,2.2951) {\scriptsize$1$};
\draw[darkblue,line width=0.77pt] (3.0000,0.0000)--(4.0000,0.0000);
\node[darkblue,inner sep=0pt] at (3.5000,-0.2600) {\scriptsize$0$};
\draw[darkred,line width=0.77pt] (1.5000,2.5981)--(2.0000,3.4641);
\node[darkred,inner sep=0pt] at (1.5248,3.1611) {\scriptsize$1$};
\draw[darkblue,line width=0.77pt] (4.0000,3.4641)--(4.5000,2.5981);
\node[darkblue,inner sep=0pt] at (4.4752,3.1611) {\scriptsize$0$};
\draw[darkred,line width=0.77pt] (4.0000,0.0000)--(5.0000,0.0000);
\node[darkred,inner sep=0pt] at (4.5000,-0.2600) {\scriptsize$1$};
\draw[darkblue,line width=0.77pt] (2.0000,3.4641)--(2.5000,4.3301);
\node[darkblue,inner sep=0pt] at (2.0248,4.0271) {\scriptsize$0$};
\draw[darkred,line width=0.77pt] (3.5000,4.3301)--(4.0000,3.4641);
\node[darkred,inner sep=0pt] at (3.9752,4.0271) {\scriptsize$1$};
\draw[darkblue,line width=0.77pt] (5.0000,0.0000)--(6.0000,0.0000);
\node[darkblue,inner sep=0pt] at (5.5000,-0.2600) {\scriptsize$0$};
\draw[darkred,line width=0.77pt] (2.5000,4.3301)--(3.0000,5.1962);
\node[darkred,inner sep=0pt] at (2.5248,4.8931) {\scriptsize$1$};
\draw[darkblue,line width=0.77pt] (3.0000,5.1962)--(3.5000,4.3301);
\node[darkblue,inner sep=0pt] at (3.4752,4.8931) {\scriptsize$0$};
\draw[darkblue,line width=0.46pt] (1.0000,0.0000)--(1.5000,0.8660);
\draw[darkred,line width=0.46pt] (0.5000,0.8660)--(1.5000,0.8660);
\draw[darkblue,line width=0.46pt] (1.5000,0.8660)--(2.0000,0.0000);
\draw[darkred,line width=0.46pt] (1.0000,1.7321)--(1.5000,0.8660);
\draw[darkblue,line width=0.46pt] (2.0000,0.0000)--(2.5000,0.8660);
\draw[darkblue,line width=0.46pt] (1.5000,0.8660)--(2.5000,0.8660);
\draw[darkblue,line width=0.46pt] (3.0000,0.0000)--(3.5000,0.8660);
\draw[darkred,line width=0.46pt] (2.5000,0.8660)--(3.5000,0.8660);
\draw[darkblue,line width=0.46pt] (3.5000,0.8660)--(4.0000,0.0000);
\draw[darkred,line width=0.46pt] (4.0000,0.0000)--(4.5000,0.8660);
\draw[darkred,line width=0.46pt] (4.5000,0.8660)--(5.0000,0.0000);
\draw[darkblue,line width=0.46pt] (4.5000,0.8660)--(5.5000,0.8660);
\draw[darkblue,line width=0.46pt] (4.5000,0.8660)--(5.0000,1.7321);
\draw[darkblue,line width=0.46pt] (1.0000,1.7321)--(2.0000,1.7321);
\draw[darkred,line width=0.46pt] (2.0000,1.7321)--(2.5000,0.8660);
\draw[darkblue,line width=0.46pt] (1.5000,2.5981)--(2.0000,1.7321);
\draw[darkred,line width=0.46pt] (2.5000,0.8660)--(3.0000,1.7321);
\draw[darkred,line width=0.46pt] (2.0000,1.7321)--(3.0000,1.7321);
\draw[darkred,line width=0.46pt] (3.0000,1.7321)--(3.5000,0.8660);
\draw[darkred,line width=0.46pt] (3.5000,0.8660)--(4.0000,1.7321);
\draw[darkred,line width=0.46pt] (3.0000,1.7321)--(4.0000,1.7321);
\draw[darkblue,line width=0.46pt] (4.0000,1.7321)--(4.5000,0.8660);
\draw[darkblue,line width=0.46pt] (4.0000,1.7321)--(5.0000,1.7321);
\draw[darkred,line width=0.46pt] (2.0000,1.7321)--(2.5000,2.5981);
\draw[darkred,line width=0.46pt] (2.5000,2.5981)--(3.0000,1.7321);
\draw[darkblue,line width=0.46pt] (2.0000,3.4641)--(2.5000,2.5981);
\draw[darkred,line width=0.46pt] (3.0000,1.7321)--(3.5000,2.5981);
\draw[darkred,line width=0.46pt] (2.5000,2.5981)--(3.5000,2.5981);
\draw[darkred,line width=0.46pt] (3.5000,2.5981)--(4.0000,1.7321);
\draw[darkblue,line width=0.46pt] (3.5000,2.5981)--(4.5000,2.5981);
\draw[darkblue,line width=0.46pt] (3.5000,2.5981)--(4.0000,3.4641);
\draw[darkblue,line width=0.46pt] (2.5000,2.5981)--(3.0000,3.4641);
\draw[darkblue,line width=0.46pt] (2.0000,3.4641)--(3.0000,3.4641);
\draw[darkred,line width=0.46pt] (3.0000,3.4641)--(4.0000,3.4641);
\draw[darkblue,line width=0.46pt] (2.5000,4.3301)--(3.0000,3.4641);
\draw[darkred,line width=0.46pt] (3.0000,3.4641)--(3.5000,4.3301);
\end{tikzpicture}\quad\begin{tikzpicture}[scale=0.534,baseline=(current bounding box.center),line join=round]
\fill[black!3] (0.0000,0.0000)--(0.8660,-0.5000)--(0.5000,0.8660)--cycle;
\fill[black!3] (0.8660,-0.5000)--(1.3660,0.3660)--(0.5000,0.8660)--cycle;
\fill[darkblue!16] (0.8660,-0.5000)--(1.8660,-0.5000)--(1.3660,0.3660)--cycle;
\fill[darkblue!16] (1.8660,-0.5000)--(2.3660,0.3660)--(1.3660,0.3660)--cycle;
\fill[black!3] (1.8660,-0.5000)--(2.7321,-1.0000)--(2.3660,0.3660)--cycle;
\fill[black!3] (2.7321,-1.0000)--(3.2321,-0.1340)--(2.3660,0.3660)--cycle;
\fill[darkblue!16] (2.7321,-1.0000)--(3.7321,-1.0000)--(3.2321,-0.1340)--cycle;
\fill[black!3] (3.7321,-1.0000)--(4.5981,-0.5000)--(3.2321,-0.1340)--cycle;
\fill[darkred!15] (3.7321,-1.0000)--(4.5981,-1.5000)--(4.5981,-0.5000)--cycle;
\fill[black!3] (4.5981,-1.5000)--(5.5981,-0.5000)--(4.5981,-0.5000)--cycle;
\fill[black!3] (4.5981,-1.5000)--(5.5981,-1.5000)--(5.5981,-0.5000)--cycle;
\fill[darkred!15] (0.5000,0.8660)--(1.3660,0.3660)--(1.3660,1.3660)--cycle;
\fill[black!3] (1.3660,0.3660)--(2.3660,1.3660)--(1.3660,1.3660)--cycle;
\fill[black!3] (1.3660,0.3660)--(2.3660,0.3660)--(2.3660,1.3660)--cycle;
\fill[darkred!15] (2.3660,0.3660)--(3.2321,0.8660)--(2.3660,1.3660)--cycle;
\fill[darkred!15] (2.3660,0.3660)--(3.2321,-0.1340)--(3.2321,0.8660)--cycle;
\fill[darkred!15] (3.2321,-0.1340)--(4.0981,0.3660)--(3.2321,0.8660)--cycle;
\fill[black!3] (3.2321,-0.1340)--(4.5981,-0.5000)--(4.0981,0.3660)--cycle;
\fill[darkblue!16] (4.5981,-0.5000)--(5.0981,0.3660)--(4.0981,0.3660)--cycle;
\fill[darkblue!16] (4.5981,-0.5000)--(5.5981,-0.5000)--(5.0981,0.3660)--cycle;
\fill[darkblue!16] (1.3660,1.3660)--(2.3660,1.3660)--(1.8660,2.2321)--cycle;
\fill[black!3] (2.3660,1.3660)--(3.2321,1.8660)--(1.8660,2.2321)--cycle;
\fill[darkred!15] (2.3660,1.3660)--(3.2321,0.8660)--(3.2321,1.8660)--cycle;
\fill[darkred!15] (3.2321,0.8660)--(4.0981,1.3660)--(3.2321,1.8660)--cycle;
\fill[darkred!15] (3.2321,0.8660)--(4.0981,0.3660)--(4.0981,1.3660)--cycle;
\fill[black!3] (4.0981,0.3660)--(5.0981,1.3660)--(4.0981,1.3660)--cycle;
\fill[black!3] (4.0981,0.3660)--(5.0981,0.3660)--(5.0981,1.3660)--cycle;
\fill[black!3] (1.8660,2.2321)--(3.2321,1.8660)--(2.7321,2.7321)--cycle;
\fill[darkblue!16] (3.2321,1.8660)--(3.7321,2.7321)--(2.7321,2.7321)--cycle;
\fill[black!3] (3.2321,1.8660)--(4.0981,1.3660)--(3.7321,2.7321)--cycle;
\fill[black!3] (4.0981,1.3660)--(4.5981,2.2321)--(3.7321,2.7321)--cycle;
\fill[darkblue!16] (4.0981,1.3660)--(5.0981,1.3660)--(4.5981,2.2321)--cycle;
\fill[darkblue!16] (2.7321,2.7321)--(3.7321,2.7321)--(3.2321,3.5981)--cycle;
\fill[black!3] (3.7321,2.7321)--(4.5981,3.2321)--(3.2321,3.5981)--cycle;
\fill[darkred!15] (3.7321,2.7321)--(4.5981,2.2321)--(4.5981,3.2321)--cycle;
\fill[black!3] (3.2321,3.5981)--(4.5981,3.2321)--(4.0981,4.0981)--cycle;
\draw[black!83,line width=0.77pt] (0.0000,0.0000)--(0.8660,-0.5000);
\draw[black!83,line width=0.77pt] (0.0000,0.0000)--(0.5000,0.8660);
\draw[black!83,line width=0.77pt] (5.5981,-0.5000)--(5.5981,-1.5000);
\draw[black!83,line width=0.77pt] (0.8660,-0.5000)--(1.8660,-0.5000);
\draw[black!83,line width=0.77pt] (0.5000,0.8660)--(1.3660,1.3660);
\draw[black!83,line width=0.77pt] (5.0981,0.3660)--(5.5981,-0.5000);
\draw[black!83,line width=0.77pt] (1.8660,-0.5000)--(2.7321,-1.0000);
\draw[black!83,line width=0.77pt] (1.3660,1.3660)--(1.8660,2.2321);
\draw[black!83,line width=0.77pt] (5.0981,1.3660)--(5.0981,0.3660);
\draw[black!83,line width=0.77pt] (2.7321,-1.0000)--(3.7321,-1.0000);
\draw[black!83,line width=0.77pt] (1.8660,2.2321)--(2.7321,2.7321);
\draw[black!83,line width=0.77pt] (4.5981,2.2321)--(5.0981,1.3660);
\draw[black!83,line width=0.77pt] (3.7321,-1.0000)--(4.5981,-1.5000);
\draw[black!83,line width=0.77pt] (2.7321,2.7321)--(3.2321,3.5981);
\draw[black!83,line width=0.77pt] (4.5981,3.2321)--(4.5981,2.2321);
\draw[black!83,line width=0.77pt] (4.5981,-1.5000)--(5.5981,-1.5000);
\draw[black!83,line width=0.77pt] (3.2321,3.5981)--(4.0981,4.0981);
\draw[black!83,line width=0.77pt] (4.0981,4.0981)--(4.5981,3.2321);
\draw[black!83,line width=0.46pt] (0.8660,-0.5000)--(1.3660,0.3660);
\draw[black!83,line width=0.46pt] (0.5000,0.8660)--(1.3660,0.3660);
\draw[black!83,line width=0.46pt] (1.3660,0.3660)--(1.8660,-0.5000);
\draw[black!83,line width=0.46pt] (1.3660,1.3660)--(1.3660,0.3660);
\draw[black!83,line width=0.46pt] (1.8660,-0.5000)--(2.3660,0.3660);
\draw[black!83,line width=0.46pt] (1.3660,0.3660)--(2.3660,0.3660);
\draw[black!83,line width=0.46pt] (2.7321,-1.0000)--(3.2321,-0.1340);
\draw[black!83,line width=0.46pt] (2.3660,0.3660)--(3.2321,-0.1340);
\draw[black!83,line width=0.46pt] (3.2321,-0.1340)--(3.7321,-1.0000);
\draw[black!83,line width=0.46pt] (3.7321,-1.0000)--(4.5981,-0.5000);
\draw[black!83,line width=0.46pt] (4.5981,-0.5000)--(4.5981,-1.5000);
\draw[black!83,line width=0.46pt] (4.5981,-0.5000)--(5.5981,-0.5000);
\draw[black!83,line width=0.46pt] (4.5981,-0.5000)--(5.0981,0.3660);
\draw[black!83,line width=0.46pt] (1.3660,1.3660)--(2.3660,1.3660);
\draw[black!83,line width=0.46pt] (2.3660,1.3660)--(2.3660,0.3660);
\draw[black!83,line width=0.46pt] (1.8660,2.2321)--(2.3660,1.3660);
\draw[black!83,line width=0.46pt] (2.3660,0.3660)--(3.2321,0.8660);
\draw[black!83,line width=0.46pt] (2.3660,1.3660)--(3.2321,0.8660);
\draw[black!83,line width=0.46pt] (3.2321,0.8660)--(3.2321,-0.1340);
\draw[black!83,line width=0.46pt] (3.2321,-0.1340)--(4.0981,0.3660);
\draw[black!83,line width=0.46pt] (3.2321,0.8660)--(4.0981,0.3660);
\draw[black!83,line width=0.46pt] (4.0981,0.3660)--(4.5981,-0.5000);
\draw[black!83,line width=0.46pt] (4.0981,0.3660)--(5.0981,0.3660);
\draw[black!83,line width=0.46pt] (2.3660,1.3660)--(3.2321,1.8660);
\draw[black!83,line width=0.46pt] (3.2321,1.8660)--(3.2321,0.8660);
\draw[black!83,line width=0.46pt] (2.7321,2.7321)--(3.2321,1.8660);
\draw[black!83,line width=0.46pt] (3.2321,0.8660)--(4.0981,1.3660);
\draw[black!83,line width=0.46pt] (3.2321,1.8660)--(4.0981,1.3660);
\draw[black!83,line width=0.46pt] (4.0981,1.3660)--(4.0981,0.3660);
\draw[black!83,line width=0.46pt] (4.0981,1.3660)--(5.0981,1.3660);
\draw[black!83,line width=0.46pt] (4.0981,1.3660)--(4.5981,2.2321);
\draw[black!83,line width=0.46pt] (3.2321,1.8660)--(3.7321,2.7321);
\draw[black!83,line width=0.46pt] (2.7321,2.7321)--(3.7321,2.7321);
\draw[black!83,line width=0.46pt] (3.7321,2.7321)--(4.5981,2.2321);
\draw[black!83,line width=0.46pt] (3.2321,3.5981)--(3.7321,2.7321);
\draw[black!83,line width=0.46pt] (3.7321,2.7321)--(4.5981,3.2321);
\end{tikzpicture}\hfill
\begin{tikzpicture}[scale=0.534,baseline=(current bounding box.center),line join=round]
\fill[black!3] (0.0000,0.0000)--(1.0000,0.0000)--(0.5000,0.8660)--cycle;
\fill[black!3] (1.0000,0.0000)--(1.5000,0.8660)--(0.5000,0.8660)--cycle;
\fill[darkblue!16] (1.0000,0.0000)--(2.0000,0.0000)--(1.5000,0.8660)--cycle;
\fill[black!3] (2.0000,0.0000)--(2.5000,0.8660)--(1.5000,0.8660)--cycle;
\fill[darkred!15] (2.0000,0.0000)--(3.0000,0.0000)--(2.5000,0.8660)--cycle;
\fill[black!3] (3.0000,0.0000)--(3.5000,0.8660)--(2.5000,0.8660)--cycle;
\fill[black!3] (3.0000,0.0000)--(4.0000,0.0000)--(3.5000,0.8660)--cycle;
\fill[darkred!15] (4.0000,0.0000)--(4.5000,0.8660)--(3.5000,0.8660)--cycle;
\fill[darkred!15] (4.0000,0.0000)--(5.0000,0.0000)--(4.5000,0.8660)--cycle;
\fill[black!3] (5.0000,0.0000)--(5.5000,0.8660)--(4.5000,0.8660)--cycle;
\fill[black!3] (5.0000,0.0000)--(6.0000,0.0000)--(5.5000,0.8660)--cycle;
\fill[darkred!15] (0.5000,0.8660)--(1.5000,0.8660)--(1.0000,1.7321)--cycle;
\fill[darkred!15] (1.5000,0.8660)--(2.0000,1.7321)--(1.0000,1.7321)--cycle;
\fill[black!3] (1.5000,0.8660)--(2.5000,0.8660)--(2.0000,1.7321)--cycle;
\fill[darkblue!16] (2.5000,0.8660)--(3.0000,1.7321)--(2.0000,1.7321)--cycle;
\fill[darkblue!16] (2.5000,0.8660)--(3.5000,0.8660)--(3.0000,1.7321)--cycle;
\fill[darkblue!16] (3.5000,0.8660)--(4.0000,1.7321)--(3.0000,1.7321)--cycle;
\fill[black!3] (3.5000,0.8660)--(4.5000,0.8660)--(4.0000,1.7321)--cycle;
\fill[black!3] (4.5000,0.8660)--(5.0000,1.7321)--(4.0000,1.7321)--cycle;
\fill[darkblue!16] (4.5000,0.8660)--(5.5000,0.8660)--(5.0000,1.7321)--cycle;
\fill[black!3] (1.0000,1.7321)--(2.0000,1.7321)--(1.5000,2.5981)--cycle;
\fill[black!3] (2.0000,1.7321)--(2.5000,2.5981)--(1.5000,2.5981)--cycle;
\fill[darkblue!16] (2.0000,1.7321)--(3.0000,1.7321)--(2.5000,2.5981)--cycle;
\fill[darkblue!16] (3.0000,1.7321)--(3.5000,2.5981)--(2.5000,2.5981)--cycle;
\fill[darkblue!16] (3.0000,1.7321)--(4.0000,1.7321)--(3.5000,2.5981)--cycle;
\fill[black!3] (4.0000,1.7321)--(4.5000,2.5981)--(3.5000,2.5981)--cycle;
\fill[darkred!15] (4.0000,1.7321)--(5.0000,1.7321)--(4.5000,2.5981)--cycle;
\fill[darkred!15] (1.5000,2.5981)--(2.5000,2.5981)--(2.0000,3.4641)--cycle;
\fill[black!3] (2.5000,2.5981)--(3.0000,3.4641)--(2.0000,3.4641)--cycle;
\fill[black!3] (2.5000,2.5981)--(3.5000,2.5981)--(3.0000,3.4641)--cycle;
\fill[darkred!15] (3.5000,2.5981)--(4.0000,3.4641)--(3.0000,3.4641)--cycle;
\fill[black!3] (3.5000,2.5981)--(4.5000,2.5981)--(4.0000,3.4641)--cycle;
\fill[darkblue!16] (2.0000,3.4641)--(3.0000,3.4641)--(2.5000,4.3301)--cycle;
\fill[black!3] (3.0000,3.4641)--(3.5000,4.3301)--(2.5000,4.3301)--cycle;
\fill[darkred!15] (3.0000,3.4641)--(4.0000,3.4641)--(3.5000,4.3301)--cycle;
\fill[black!3] (2.5000,4.3301)--(3.5000,4.3301)--(3.0000,5.1962)--cycle;
\draw[darkred,line width=0.77pt] (0.0000,0.0000)--(1.0000,0.0000);
\node[darkred,inner sep=0pt] at (0.5000,-0.2600) {\scriptsize$1$};
\draw[darkblue,line width=0.77pt] (0.0000,0.0000)--(0.5000,0.8660);
\node[darkblue,inner sep=0pt] at (0.0248,0.5630) {\scriptsize$0$};
\draw[darkred,line width=0.77pt] (5.5000,0.8660)--(6.0000,0.0000);
\node[darkred,inner sep=0pt] at (5.9752,0.5630) {\scriptsize$1$};
\draw[darkblue,line width=0.77pt] (1.0000,0.0000)--(2.0000,0.0000);
\node[darkblue,inner sep=0pt] at (1.5000,-0.2600) {\scriptsize$0$};
\draw[darkred,line width=0.77pt] (0.5000,0.8660)--(1.0000,1.7321);
\node[darkred,inner sep=0pt] at (0.5248,1.4290) {\scriptsize$1$};
\draw[darkblue,line width=0.77pt] (5.0000,1.7321)--(5.5000,0.8660);
\node[darkblue,inner sep=0pt] at (5.4752,1.4290) {\scriptsize$0$};
\draw[darkred,line width=0.77pt] (2.0000,0.0000)--(3.0000,0.0000);
\node[darkred,inner sep=0pt] at (2.5000,-0.2600) {\scriptsize$1$};
\draw[darkblue,line width=0.77pt] (1.0000,1.7321)--(1.5000,2.5981);
\node[darkblue,inner sep=0pt] at (1.0248,2.2951) {\scriptsize$0$};
\draw[darkred,line width=0.77pt] (4.5000,2.5981)--(5.0000,1.7321);
\node[darkred,inner sep=0pt] at (4.9752,2.2951) {\scriptsize$1$};
\draw[darkblue,line width=0.77pt] (3.0000,0.0000)--(4.0000,0.0000);
\node[darkblue,inner sep=0pt] at (3.5000,-0.2600) {\scriptsize$0$};
\draw[darkred,line width=0.77pt] (1.5000,2.5981)--(2.0000,3.4641);
\node[darkred,inner sep=0pt] at (1.5248,3.1611) {\scriptsize$1$};
\draw[darkblue,line width=0.77pt] (4.0000,3.4641)--(4.5000,2.5981);
\node[darkblue,inner sep=0pt] at (4.4752,3.1611) {\scriptsize$0$};
\draw[darkred,line width=0.77pt] (4.0000,0.0000)--(5.0000,0.0000);
\node[darkred,inner sep=0pt] at (4.5000,-0.2600) {\scriptsize$1$};
\draw[darkblue,line width=0.77pt] (2.0000,3.4641)--(2.5000,4.3301);
\node[darkblue,inner sep=0pt] at (2.0248,4.0271) {\scriptsize$0$};
\draw[darkred,line width=0.77pt] (3.5000,4.3301)--(4.0000,3.4641);
\node[darkred,inner sep=0pt] at (3.9752,4.0271) {\scriptsize$1$};
\draw[darkblue,line width=0.77pt] (5.0000,0.0000)--(6.0000,0.0000);
\node[darkblue,inner sep=0pt] at (5.5000,-0.2600) {\scriptsize$0$};
\draw[darkred,line width=0.77pt] (2.5000,4.3301)--(3.0000,5.1962);
\node[darkred,inner sep=0pt] at (2.5248,4.8931) {\scriptsize$1$};
\draw[darkblue,line width=0.77pt] (3.0000,5.1962)--(3.5000,4.3301);
\node[darkblue,inner sep=0pt] at (3.4752,4.8931) {\scriptsize$0$};
\draw[darkblue,line width=0.46pt] (1.0000,0.0000)--(1.5000,0.8660);
\draw[darkred,line width=0.46pt] (0.5000,0.8660)--(1.5000,0.8660);
\draw[darkblue,line width=0.46pt] (1.5000,0.8660)--(2.0000,0.0000);
\draw[darkred,line width=0.46pt] (1.0000,1.7321)--(1.5000,0.8660);
\draw[darkred,line width=0.46pt] (2.0000,0.0000)--(2.5000,0.8660);
\draw[darkred,line width=0.46pt] (2.5000,0.8660)--(3.0000,0.0000);
\draw[darkblue,line width=0.46pt] (2.5000,0.8660)--(3.5000,0.8660);
\draw[darkred,line width=0.46pt] (3.5000,0.8660)--(4.0000,0.0000);
\draw[darkred,line width=0.46pt] (4.0000,0.0000)--(4.5000,0.8660);
\draw[darkred,line width=0.46pt] (3.5000,0.8660)--(4.5000,0.8660);
\draw[darkred,line width=0.46pt] (4.5000,0.8660)--(5.0000,0.0000);
\draw[darkblue,line width=0.46pt] (4.5000,0.8660)--(5.5000,0.8660);
\draw[darkblue,line width=0.46pt] (4.5000,0.8660)--(5.0000,1.7321);
\draw[darkred,line width=0.46pt] (1.5000,0.8660)--(2.0000,1.7321);
\draw[darkred,line width=0.46pt] (1.0000,1.7321)--(2.0000,1.7321);
\draw[darkblue,line width=0.46pt] (2.0000,1.7321)--(2.5000,0.8660);
\draw[darkblue,line width=0.46pt] (2.5000,0.8660)--(3.0000,1.7321);
\draw[darkblue,line width=0.46pt] (2.0000,1.7321)--(3.0000,1.7321);
\draw[darkblue,line width=0.46pt] (3.0000,1.7321)--(3.5000,0.8660);
\draw[darkblue,line width=0.46pt] (3.5000,0.8660)--(4.0000,1.7321);
\draw[darkblue,line width=0.46pt] (3.0000,1.7321)--(4.0000,1.7321);
\draw[darkred,line width=0.46pt] (4.0000,1.7321)--(5.0000,1.7321);
\draw[darkred,line width=0.46pt] (4.0000,1.7321)--(4.5000,2.5981);
\draw[darkblue,line width=0.46pt] (2.0000,1.7321)--(2.5000,2.5981);
\draw[darkred,line width=0.46pt] (1.5000,2.5981)--(2.5000,2.5981);
\draw[darkblue,line width=0.46pt] (2.5000,2.5981)--(3.0000,1.7321);
\draw[darkred,line width=0.46pt] (2.0000,3.4641)--(2.5000,2.5981);
\draw[darkblue,line width=0.46pt] (3.0000,1.7321)--(3.5000,2.5981);
\draw[darkblue,line width=0.46pt] (2.5000,2.5981)--(3.5000,2.5981);
\draw[darkblue,line width=0.46pt] (3.5000,2.5981)--(4.0000,1.7321);
\draw[darkred,line width=0.46pt] (3.5000,2.5981)--(4.0000,3.4641);
\draw[darkblue,line width=0.46pt] (2.0000,3.4641)--(3.0000,3.4641);
\draw[darkred,line width=0.46pt] (3.0000,3.4641)--(3.5000,2.5981);
\draw[darkred,line width=0.46pt] (3.0000,3.4641)--(4.0000,3.4641);
\draw[darkblue,line width=0.46pt] (2.5000,4.3301)--(3.0000,3.4641);
\draw[darkred,line width=0.46pt] (3.0000,3.4641)--(3.5000,4.3301);
\end{tikzpicture}\quad\begin{tikzpicture}[scale=0.534,baseline=(current bounding box.center),line join=round]
\fill[black!3] (0.0000,0.0000)--(0.8660,-0.5000)--(0.5000,0.8660)--cycle;
\fill[black!3] (0.8660,-0.5000)--(1.3660,0.3660)--(0.5000,0.8660)--cycle;
\fill[darkblue!16] (0.8660,-0.5000)--(1.8660,-0.5000)--(1.3660,0.3660)--cycle;
\fill[black!3] (1.8660,-0.5000)--(2.7321,0.0000)--(1.3660,0.3660)--cycle;
\fill[darkred!15] (1.8660,-0.5000)--(2.7321,-1.0000)--(2.7321,0.0000)--cycle;
\fill[black!3] (2.7321,-1.0000)--(3.7321,0.0000)--(2.7321,0.0000)--cycle;
\fill[black!3] (2.7321,-1.0000)--(3.7321,-1.0000)--(3.7321,0.0000)--cycle;
\fill[darkred!15] (3.7321,-1.0000)--(4.5981,-0.5000)--(3.7321,0.0000)--cycle;
\fill[darkred!15] (3.7321,-1.0000)--(4.5981,-1.5000)--(4.5981,-0.5000)--cycle;
\fill[black!3] (4.5981,-1.5000)--(5.5981,-0.5000)--(4.5981,-0.5000)--cycle;
\fill[black!3] (4.5981,-1.5000)--(5.5981,-1.5000)--(5.5981,-0.5000)--cycle;
\fill[darkred!15] (0.5000,0.8660)--(1.3660,0.3660)--(1.3660,1.3660)--cycle;
\fill[darkred!15] (1.3660,0.3660)--(2.2321,0.8660)--(1.3660,1.3660)--cycle;
\fill[black!3] (1.3660,0.3660)--(2.7321,0.0000)--(2.2321,0.8660)--cycle;
\fill[darkblue!16] (2.7321,0.0000)--(3.2321,0.8660)--(2.2321,0.8660)--cycle;
\fill[darkblue!16] (2.7321,0.0000)--(3.7321,0.0000)--(3.2321,0.8660)--cycle;
\fill[darkblue!16] (3.7321,0.0000)--(4.2321,0.8660)--(3.2321,0.8660)--cycle;
\fill[black!3] (3.7321,0.0000)--(4.5981,-0.5000)--(4.2321,0.8660)--cycle;
\fill[black!3] (4.5981,-0.5000)--(5.0981,0.3660)--(4.2321,0.8660)--cycle;
\fill[darkblue!16] (4.5981,-0.5000)--(5.5981,-0.5000)--(5.0981,0.3660)--cycle;
\fill[black!3] (1.3660,1.3660)--(2.2321,0.8660)--(1.8660,2.2321)--cycle;
\fill[black!3] (2.2321,0.8660)--(2.7321,1.7321)--(1.8660,2.2321)--cycle;
\fill[darkblue!16] (2.2321,0.8660)--(3.2321,0.8660)--(2.7321,1.7321)--cycle;
\fill[darkblue!16] (3.2321,0.8660)--(3.7321,1.7321)--(2.7321,1.7321)--cycle;
\fill[darkblue!16] (3.2321,0.8660)--(4.2321,0.8660)--(3.7321,1.7321)--cycle;
\fill[black!3] (4.2321,0.8660)--(5.0981,1.3660)--(3.7321,1.7321)--cycle;
\fill[darkred!15] (4.2321,0.8660)--(5.0981,0.3660)--(5.0981,1.3660)--cycle;
\fill[darkred!15] (1.8660,2.2321)--(2.7321,1.7321)--(2.7321,2.7321)--cycle;
\fill[black!3] (2.7321,1.7321)--(3.7321,2.7321)--(2.7321,2.7321)--cycle;
\fill[black!3] (2.7321,1.7321)--(3.7321,1.7321)--(3.7321,2.7321)--cycle;
\fill[darkred!15] (3.7321,1.7321)--(4.5981,2.2321)--(3.7321,2.7321)--cycle;
\fill[black!3] (3.7321,1.7321)--(5.0981,1.3660)--(4.5981,2.2321)--cycle;
\fill[darkblue!16] (2.7321,2.7321)--(3.7321,2.7321)--(3.2321,3.5981)--cycle;
\fill[black!3] (3.7321,2.7321)--(4.5981,3.2321)--(3.2321,3.5981)--cycle;
\fill[darkred!15] (3.7321,2.7321)--(4.5981,2.2321)--(4.5981,3.2321)--cycle;
\fill[black!3] (3.2321,3.5981)--(4.5981,3.2321)--(4.0981,4.0981)--cycle;
\draw[black!83,line width=0.77pt] (0.0000,0.0000)--(0.8660,-0.5000);
\draw[black!83,line width=0.77pt] (0.0000,0.0000)--(0.5000,0.8660);
\draw[black!83,line width=0.77pt] (5.5981,-0.5000)--(5.5981,-1.5000);
\draw[black!83,line width=0.77pt] (0.8660,-0.5000)--(1.8660,-0.5000);
\draw[black!83,line width=0.77pt] (0.5000,0.8660)--(1.3660,1.3660);
\draw[black!83,line width=0.77pt] (5.0981,0.3660)--(5.5981,-0.5000);
\draw[black!83,line width=0.77pt] (1.8660,-0.5000)--(2.7321,-1.0000);
\draw[black!83,line width=0.77pt] (1.3660,1.3660)--(1.8660,2.2321);
\draw[black!83,line width=0.77pt] (5.0981,1.3660)--(5.0981,0.3660);
\draw[black!83,line width=0.77pt] (2.7321,-1.0000)--(3.7321,-1.0000);
\draw[black!83,line width=0.77pt] (1.8660,2.2321)--(2.7321,2.7321);
\draw[black!83,line width=0.77pt] (4.5981,2.2321)--(5.0981,1.3660);
\draw[black!83,line width=0.77pt] (3.7321,-1.0000)--(4.5981,-1.5000);
\draw[black!83,line width=0.77pt] (2.7321,2.7321)--(3.2321,3.5981);
\draw[black!83,line width=0.77pt] (4.5981,3.2321)--(4.5981,2.2321);
\draw[black!83,line width=0.77pt] (4.5981,-1.5000)--(5.5981,-1.5000);
\draw[black!83,line width=0.77pt] (3.2321,3.5981)--(4.0981,4.0981);
\draw[black!83,line width=0.77pt] (4.0981,4.0981)--(4.5981,3.2321);
\draw[black!83,line width=0.46pt] (0.8660,-0.5000)--(1.3660,0.3660);
\draw[black!83,line width=0.46pt] (0.5000,0.8660)--(1.3660,0.3660);
\draw[black!83,line width=0.46pt] (1.3660,0.3660)--(1.8660,-0.5000);
\draw[black!83,line width=0.46pt] (1.3660,1.3660)--(1.3660,0.3660);
\draw[black!83,line width=0.46pt] (1.8660,-0.5000)--(2.7321,0.0000);
\draw[black!83,line width=0.46pt] (2.7321,0.0000)--(2.7321,-1.0000);
\draw[black!83,line width=0.46pt] (2.7321,0.0000)--(3.7321,0.0000);
\draw[black!83,line width=0.46pt] (3.7321,0.0000)--(3.7321,-1.0000);
\draw[black!83,line width=0.46pt] (3.7321,-1.0000)--(4.5981,-0.5000);
\draw[black!83,line width=0.46pt] (3.7321,0.0000)--(4.5981,-0.5000);
\draw[black!83,line width=0.46pt] (4.5981,-0.5000)--(4.5981,-1.5000);
\draw[black!83,line width=0.46pt] (4.5981,-0.5000)--(5.5981,-0.5000);
\draw[black!83,line width=0.46pt] (4.5981,-0.5000)--(5.0981,0.3660);
\draw[black!83,line width=0.46pt] (1.3660,0.3660)--(2.2321,0.8660);
\draw[black!83,line width=0.46pt] (1.3660,1.3660)--(2.2321,0.8660);
\draw[black!83,line width=0.46pt] (2.2321,0.8660)--(2.7321,0.0000);
\draw[black!83,line width=0.46pt] (2.7321,0.0000)--(3.2321,0.8660);
\draw[black!83,line width=0.46pt] (2.2321,0.8660)--(3.2321,0.8660);
\draw[black!83,line width=0.46pt] (3.2321,0.8660)--(3.7321,0.0000);
\draw[black!83,line width=0.46pt] (3.7321,0.0000)--(4.2321,0.8660);
\draw[black!83,line width=0.46pt] (3.2321,0.8660)--(4.2321,0.8660);
\draw[black!83,line width=0.46pt] (4.2321,0.8660)--(5.0981,0.3660);
\draw[black!83,line width=0.46pt] (4.2321,0.8660)--(5.0981,1.3660);
\draw[black!83,line width=0.46pt] (2.2321,0.8660)--(2.7321,1.7321);
\draw[black!83,line width=0.46pt] (1.8660,2.2321)--(2.7321,1.7321);
\draw[black!83,line width=0.46pt] (2.7321,1.7321)--(3.2321,0.8660);
\draw[black!83,line width=0.46pt] (2.7321,2.7321)--(2.7321,1.7321);
\draw[black!83,line width=0.46pt] (3.2321,0.8660)--(3.7321,1.7321);
\draw[black!83,line width=0.46pt] (2.7321,1.7321)--(3.7321,1.7321);
\draw[black!83,line width=0.46pt] (3.7321,1.7321)--(4.2321,0.8660);
\draw[black!83,line width=0.46pt] (3.7321,1.7321)--(4.5981,2.2321);
\draw[black!83,line width=0.46pt] (2.7321,2.7321)--(3.7321,2.7321);
\draw[black!83,line width=0.46pt] (3.7321,2.7321)--(3.7321,1.7321);
\draw[black!83,line width=0.46pt] (3.7321,2.7321)--(4.5981,2.2321);
\draw[black!83,line width=0.46pt] (3.2321,3.5981)--(3.7321,2.7321);
\draw[black!83,line width=0.46pt] (3.7321,2.7321)--(4.5981,3.2321);
\end{tikzpicture}
\caption{Two puzzles with the same boundary and the corresponding
square--triangle tilings.  Blue and red edges in the puzzles carry
labels~$0$ and~$1$, respectively.}\label{fig:two}
\end{figure}
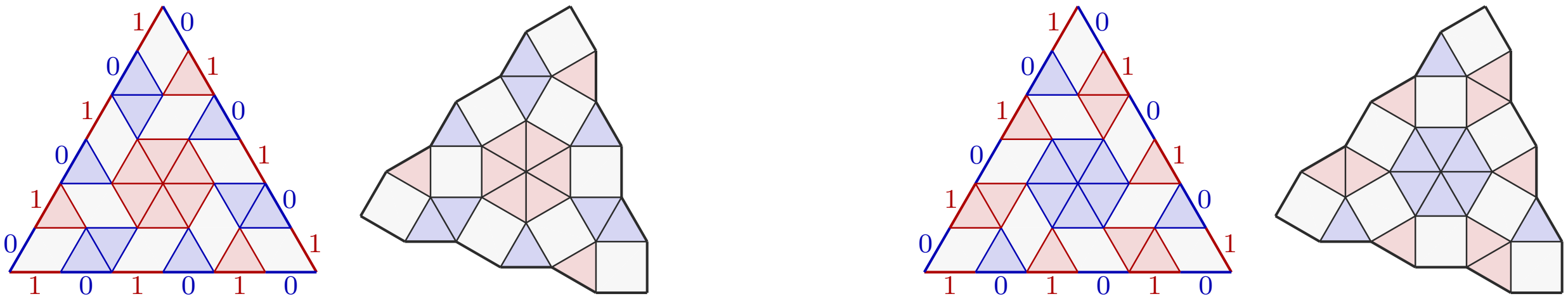

Figure~\ref{fig:two} shows two puzzles with the same boundary and
the corresponding square--triangle tilings.
For an equilateral triangle whose boundary labels are~$0$ and~$1$,
with the same number of ones on each side, the number of puzzles
is a \defna{Littlewood--Richardson $($LR$)$ coefficient} \ts
\cite{KTW04}.  Positivity of this coefficient can be
decided in polynomial time~\cite{DM06,MNS12}.  Theorem~\ref{thm:kt}
allows arbitrary simple boundaries with any number of reflex corners.

{\small
\begin{rem}\label{rem:timing}
We made no effort to optimize the running times of the algorithms in
Theorems~\ref{thm:st} and~\ref{thm:kt}.  For regions with~$N$ unit
boundary edges, we obtain an $O(N^{21})$ bound (see
Remark~\ref{rem:bit}).  This bound may seem large in comparison with
the nearly linear-time algorithm for domino tilings \cite{PST16}
and the efficient algorithm for deciding positivity of LR
coefficients \cite{BI13}.  The high degree comes from
our use of linear programming oracles.  It would be interesting to adapt
the network flow argument of B\"urgisser and Ikenmeyer \cite{BI13}
to this more general setting.
\end{rem}
}


\subsection{Counting}\label{ss:count}
The same bijection allows us to prove the following counting result.

\smallskip
\begin{thm}\label{thm:count}
Counting square--triangle tilings and counting puzzle extensions are
both \ts $\sharpP$-complete under polynomial-time Turing
reductions, even for instances admitting at least one
tiling or puzzle, respectively.  For puzzles, it suffices to consider
equilateral triangles with boundary labels in~$\{0,1\}$.
\end{thm}
\smallskip

This follows from recent work of Panova \cite{Pan26}
and Liu--Meng \cite{LM26} on the $\SP$-completeness of computing
Littlewood--Richardson coefficients for partitions given in unary.
In Section~\ref{s:count}, we verify
that the deformed boundary is simple even when there is no puzzle.

\smallskip

\subsection{A generalized saturation theorem}\label{ss:sat}
A row of squares in a tiling or of rhombi in a puzzle will
correspond to an edge of a triangulated disk.  The length of an
interior row will equal the slack in a linear inequality.  We give conditions
under which a real solution of these inequalities guarantees
an integer solution.

Let~$D$ be a finite triangulated disk with six triangles at each
interior vertex.  A \defn{development} is a continuous map to the plane
that maps each face isometrically onto a unit triangle of the triangular
grid and preserves orientation.  Different faces may cover the same triangle.
Place one triangle and unfold across successive edges.  In a disk,
any closed walk in the dual graph reduces to backtracking and circuits
around interior vertices.  Since six triangles meet at each such vertex,
unfolding around it returns the triangle to its original position.
Thus the development is independent of the path.
All incidences below are taken in~$D$.

A \defn{hive} on~$D$ assigns real heights~$h(u)$ to the vertices.
For each interior edge~$uv$, with opposite vertices~$w,z$ in the
two incident triangles, we require the \defn{rhombus inequality}
\begin{equation}\label{eq:rh}
 h(u)+h(v)\ \ge\ h(w)+h(z).
\end{equation}
Equivalently, the piecewise linear interpolation is concave across
each interior edge.  We denote the prescribed boundary heights by~$\bb$.

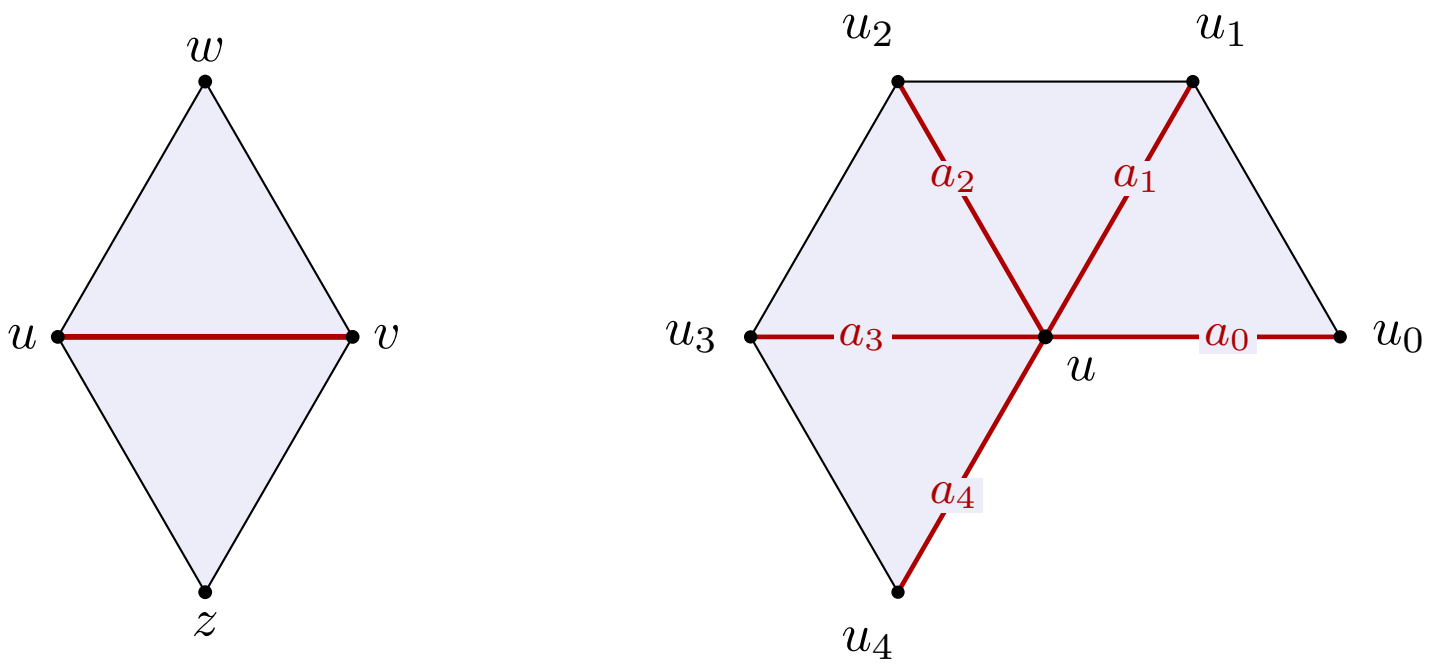
\begin{figure}[htb]
\centering
\begin{tikzpicture}[x=1.95cm,y=1.95cm,line join=round,font=\small]
\begin{scope}[shift={(-1.1,0)}]
 \draw[fill=darkblue!7] (0,0)--(.5,.866025)--(1,0)--(.5,-.866025)--cycle;
 \draw[darkred,line width=1.1pt] (0,0)--(1,0);
 \fill (0,0) circle(1.3pt) node[left] {$u$}
       (1,0) circle(1.3pt) node[right] {$v$}
       (.5,.866025) circle(1.3pt) node[above] {$w$}
       (.5,-.866025) circle(1.3pt) node[below] {$z$};
\end{scope}
\begin{scope}[shift={(2.25,0)}]
 \draw[fill=darkblue!7] (0,0)--(0:1)--(60:1)--(120:1)--(180:1)--(240:1)--cycle;
 \foreach \figLoopfigLoopRay in {0,1,2,3,4}{
  \draw[darkred,line width=.88pt] (0,0)--({60*\figLoopfigLoopRay}:1);
  \fill ({60*\figLoopfigLoopRay}:1) circle(1.25pt);
  \node at ({60*\figLoopfigLoopRay}:1.20) {$u_{\figLoopfigLoopRay}$};
  \node[fill=darkblue!7,inner sep=.85pt,text=darkred]
      at ({60*\figLoopfigLoopRay}:.62) {\footnotesize$a_{\figLoopfigLoopRay}$};}
 \fill (0,0) circle(1.4pt) node[below right] {$u$};
\end{scope}
\end{tikzpicture}
\caption{At left, the interior edge $uv$ in~\eqref{eq:rh}.
At right, a boundary fan with four triangles.  Each $a_i$ is a
lower bound for $h(u)-h(u_i)$.}\label{fig:sat}
\end{figure}

There is one more condition.  At a boundary vertex~$u$, list the
neighbors \ts $u_0,\ldots,u_r$ \ts in order from one boundary edge to the other.
The incident triangles form the \defn{fan} at~$u$.  For each fan, choose real numbers
\ts $a_0,\ldots,a_r$, \ts subject to
\begin{equation}\label{eq:admiss}
 a_{i-1}+a_{i+1}\ \ge\ a_i\qquad (0<i<r).
\end{equation}
We denote the collection of these lists by~$\ba$ and impose the bounds
\begin{equation}\label{eq:given}
 h(u)-h(u_i)\ \ge\ a_i\qquad (0\le i\le r).
\end{equation}
See Figure~\ref{fig:sat}.  We make no convexity assumption on the
boundary, and the number of triangles in a fan is unrestricted.

\smallskip
\begin{thm}\label{thm:saturation}
Let~$D$ be as above, and let~$\ba$ satisfy~\eqref{eq:admiss}.
If there is a real hive with integral boundary heights~$\bb$ and
integral bounds~$\ba$ as in~\eqref{eq:given}, then there is an integer
hive with the same data. \.
More generally, fix any order of the interior vertices.  On the set
of feasible real data~$(\bb,\ba)$ satisfying~\eqref{eq:admiss}, the
lexicographically largest hive is a continuous piecewise linear
function of the data with integer coefficients.
\end{thm}
\smallskip

For integral \ts $\bb$ and $\ba$, let \ts $H_D(\bb,\ba)$ \ts denote
the set of integer hives with these data.

\smallskip
\begin{cor}\label{cor:dilate}
For every integer \ts $k\ge 1$, \ts we have
\[
 H_D(k\bb,k\ba)\ne\varnothing \quad\Longleftrightarrow\quad
 H_D(\bb,\ba)\ne\varnothing.
\]
\end{cor}
\begin{proof}
Multiply an integer hive by~$k$ for the reverse implication.
For the forward implication, divide by~$k$ and apply
Theorem~\ref{thm:saturation}.
\end{proof}

Conversely, the corollary implies the first assertion of the theorem.
A nonempty rational
polyhedron contains a rational point.  Clearing its denominators
gives an integer hive for some multiple of the data.  Note that the
disk itself is unchanged by dilation.

\smallskip

\subsection{Proof outline}\label{ss:outline}
In a square--triangle tiling, label the edges~$0$ or~$1$ according
as their directions make even or odd multiples of~$30^\circ$ with
a chosen boundary edge.  In a puzzle, remove the forced triangles
at the boundary and erase the interior diagonals labeled~$2$.
In either case, shrink the $1$-edges to zero.  Each row of squares
or rhombi collapses to one edge.  The surviving triangles form
triangulated disks.

Two triangles can have the same projection.  How do we determine
which copies are neighbors?  The projection is known on the boundary.
We extend it to the whole polygon by
linear programming.  We then show that all extensions satisfying
the linear constraints give the same pairing of triangle sides.
Thus we recover the disks before we know any of the strip lengths.

A second linear program determines whether the strips of squares
or rhombi can be restored.  Interior strip lengths are the slacks
in~\eqref{eq:rh}.  At the boundary, shortest paths in the polygon
give the bounds~\eqref{eq:given}.  We show that these bounds
satisfy~\eqref{eq:admiss}.  Theorem~\ref{thm:saturation} now
guarantees integer strip lengths whenever the inequalities have
a real solution.

\smallskip

\subsection{Structure of the paper}\label{ss:intro-structure}
We start with the history of the two tiling problems and of the
Littlewood--Richardson rule in Section~\ref{s:history}.
In Section~\ref{s:model}, we give a common description of tilings
and puzzles.  We recover the projection in Section~\ref{s:recover}
and construct the triangulated disks and the corresponding hives
in Section~\ref{s:heights}.  In Section~\ref{s:geodesic}, we derive
the boundary inequalities.

We prove the generalized saturation theorem
(Theorem~\ref{thm:saturation}) in Section~\ref{s:saturation}.
This section can be read independently of the preceding constructions.
In Section~\ref{s:algorithm}, we complete the proofs of
Theorems~\ref{thm:st} and~\ref{thm:kt} for unit boundary steps.
We extend Theorem~\ref{thm:st} to partial edge contacts in
Section~\ref{s:partial}.  We prove Theorem~\ref{thm:count} in
Section~\ref{s:count} and conclude with final remarks and open
problems in Section~\ref{s:final}.

\medskip
\section{Historical background}\label{s:history}

We review earlier algorithms for tiling finite regions and work on
square--triangle tilings in physics.  We then discuss several combinatorial
interpretations of Littlewood--Richardson coefficients, the saturation
theorem and the complexity of counting.

\smallskip

\subsection{Prescribed regions}\label{ss:histtiles}
Consider the horizontal
\ts $k\times 1$ \ts and vertical \ts $1\times \ell$ \ts bars in the
square lattice.  Beauquier, Nivat, R\'emila and Robson \cite{BNRR95}
proved \ts $\NP$-completeness of tileability for general regions when
\ts $k,\ell\ge 2$ \ts and \ts $k+\ell>4$.  For simply connected
regions, Kenyon and Kenyon \cite{KK92} gave a linear-time algorithm.
R\'emila \cite{Rem05} gave a quadratic-time algorithm for two fixed
rectangles, with translations allowed.

In the opposite direction, Pak and J.~Yang \cite{PY13a} constructed
a fixed set of rectangles for which tileability of simply connected
regions is \ts $\NP$-complete and counting tilings is \ts $\sharpP$-complete.
For the decision problem, the original bound of one million rectangles
was reduced to~$117$ in J.~Yang's thesis \cite{Yan13} and to~$111$
by C.~Yang and Zhang~\cite{YZ24}.  C.~Yang and Shen \cite{YS26}
resolved the three-rectangle conjecture of~\cite{PY13a}.
In our problem, rotations give two possible
triangular lattices, and a square has one pair of edges in each.

A different approach goes back to Thurston's work on tiling
groups~\cite{Thu90}.  In the domino and lozenge problems, a tiling
gives a height function.  Its values along the boundary are known,
and one can decide whether they extend to the interior.  See
also \cite{PST16} for fast algorithms and \cite{She02} for
multidimensional heights in ribbon tilings.  For tilings by
parallelograms, Kannan and Soroker \cite{KS92} and
Kenyon \cite{Ken93} gave criteria and algorithms for tileability
of simple polygons.

\smallskip

\subsection{The square--triangle model in physics}\label{ss:histphys}
Oxborrow and Henley \cite{OH93} studied random square--triangle
tilings as a model for quasicrystals with twelvefold symmetry.
At an interior vertex where the two kinds of tiles meet, there
must be three triangles and two squares.  To rearrange the tiles
while keeping the boundary fixed, Oxborrow and Henley used a
sequence of moves along a path, called a \emph{zipper}.

The local change of variables we need appears in
de Gier and Nienhuis~\cite[\S IV, Fig.~3]{dGN97}.  Start with a
three-state model on the triangular lattice, erase the edges in one state,
and rotate the other two classes of edges through opposite angles
of~$15^\circ$.  Up to an overall rotation, this gives the map in Proposition~\ref{prop:lr} below.

There is also a convenient four-dimensional description.  The twelve
directions are powers of \ts $\zeta=\exp(\pi i/6)$.  A vertex reached
by unit steps from the origin is in \ts $\zz[\zeta]$, \ts an additive
group of rank four.  Richard \cite{Ric99} describes the extra two
coordinates by the substitution \ts $\zeta\mapsto\zeta^7$.  This
fixes the even powers and negates the odd powers.  Thus a point written
as \ts $p+S q$ \ts with~$S$ the
rotation through~$-30^\circ$ and~$p,q$ in the triangular lattice
generated by~$1,\zeta^2$ has second projection
\ts $p-S q$.  We use the half-sum of these two projections
here.  Caracciolo, Paoletti and \mbox{Sportiello} \cite{CPS15} use a product
of two triangular lattices in their study of sandpiles.

Imp\'eror-Clerc et al.\ \cite{I+21} describe square--triangle phases
in soft matter by the proportions of tiles of each shape and
orientation.  For boundary constraints when rhombi are also
allowed, see~\cite{I+24}.

\smallskip

\subsection{Finite patches}\label{ss:histfinite}
\enlargethispage{3pt}
Peng, Pottmann and Wonka \cite[\S3.3]{PPW18} ask explicitly for
tilings of a prescribed region by squares and equilateral triangles.
They describe a boundary by its cyclic list of angles, construct
candidate edges from paths between boundary points, and use a binary
integer program to select edges and allowed vertex configurations.
Excluding each solution in turn lets them enumerate all tilings.
In \cite[\S6]{PPW18}, they ask for a tileability criterion.\footnote{In
view of Remark~\ref{rem:timing}, the algorithm in this paper is probably too
slow to have practical applications.}
Figure~\ref{fig:overlap} illustrates one difficulty in using the
four-dimensional description for this purpose.  Two distinct
triangles can have the same three projected vertices.

Fernique and Sizova \cite{FS24} study lifts and local changes in
finite simply connected patches.  They ask how to sample tilings
and whether flips can connect any two tilings if we allow
auxiliary rhombi.  In~\cite{SV92}, Shor and
Van Wyk studied the problem of filling a self-overlapping
plane curve by an immersed disk.  In Section~\ref{s:recover}, the tile
directions give linear constraints on the filling.  We show that
all fillings obtained this way agree up to a change of coordinates
on the disk.

\smallskip

\subsection{Models for Littlewood--Richardson coefficients}\label{ss:histlr}
A \defn{partition} is a weakly decreasing sequence of nonnegative
integers, with trailing zeros allowed.  Its size is the sum of its
parts.  The diagram of~$\lambda$ has \ts $\lambda_i$ \ts left-justified
cells in row~$i$, numbered from the top.  The
\defn{Littlewood--Richardson coefficient} \ts $c^\nu_{\lambda,\mu}$
\ts is the coefficient of the Schur function~$s_\nu$ in the product
\ts $s_\lambda s_\mu$.

By the \defn{Littlewood--Richardson rule}~\cite{LR34}, this coefficient
counts tableaux of skew shape \ts $\nu/\lambda$ \ts with
\ts $\mu_i$ \ts entries equal to~$i$.  The entries increase weakly
along rows and strictly down columns.  Read each row from right to
left, starting with the top row.  In every initial segment of the
resulting word, each~$i$ occurs at least as often as~$i+1$.
See Fulton \cite[\S5.2]{Ful97} and the appendix
to Stanley's book~\cite[\S A1.3]{Sta99}.

Let us describe the bijection between these tableaux and the hives
of Knutson and Tao~\cite{KT99}, following~\cite{PV05}.
Append zeros to the three
partitions to give them the same length~$r$.  Adjoin to~$\lambda$
the cells with entries at most~$i$.  Let~$h_{ij}$ be the number
of cells in the first~$j$ rows of this diagram, where
\ts $0\le i\le j\le r$.  These numbers form an integer hive on
a triangle of side~$r$.  The successive differences along the
three sides \ts $(h_{0j})$, \ts $(h_{ir})$ \ts and \ts $(h_{jj})$
\ts are \ts $\lambda$, \ts $\mu$ \ts and \ts $\nu$, \ts respectively.
Conversely, the differences \ts $h_{ij}-h_{i-1,j}$ \ts give the
number of entries equal to~$i$ in the first~$j$ rows and thus determine
the tableau.

\begin{figure}[htb]
\centering
\begin{tikzpicture}[x=.56cm,y=.56cm,line join=round,font=\small]
\foreach \lrshift/\lrmid/\lrlast/\lrhigh in {0/1/2/5,10/2/1/4}{
 \begin{scope}[shift={(\lrshift,0)}]
 \fill[black!9] (0,0)--(2,0)--(2,-1)--(1,-1)--(1,-2)--(0,-2)--cycle;
 \foreach \lrrow/\lrval in {0/1,1/\lrmid,2/\lrlast}{
 \draw[darkblue,fill=darkblue!9] (2-\lrrow,-\lrrow) rectangle ++(1,-1)
 node[midway,black] {$\lrval$};}
 \draw[->,line width=.65pt] (3.55,-1.5)--(4.65,-1.5);
 \begin{scope}[shift={(6.7,-.2)}]
 \draw[black!60] (0,0)--(-1.5,-2.598)--(1.5,-2.598)--cycle
 (-.5,-.866)--(.5,-.866)--(-.5,-2.598)
 (-1,-1.732)--(1,-1.732)--(.5,-2.598)
 (-.5,-.866)--(.5,-2.598) (-1,-1.732)--(-.5,-2.598);
 \foreach \lrxx/\lryy/\lrnum in {0/0/0,-.5/1/2,.5/1/3,-1/2/3,1/2/5,-1.5/3/3,-.5/3/5,.5/3/6,1.5/3/6}
 \node[fill=white,inner sep=1pt] at (\lrxx,-.866*\lryy) {$\lrnum$};
 \node[circle,inner sep=1.5pt,fill=darkred!12,text=darkred] at (0,-1.732) {$\lrhigh$};
 \end{scope}
 \end{scope}
}
\end{tikzpicture}
\caption{The two Littlewood--Richardson tableaux of shape
$(3,2,1)/(2,1)$ and content $(2,1)$, and the corresponding hives.}
\label{fig:lrmodels}
\end{figure}
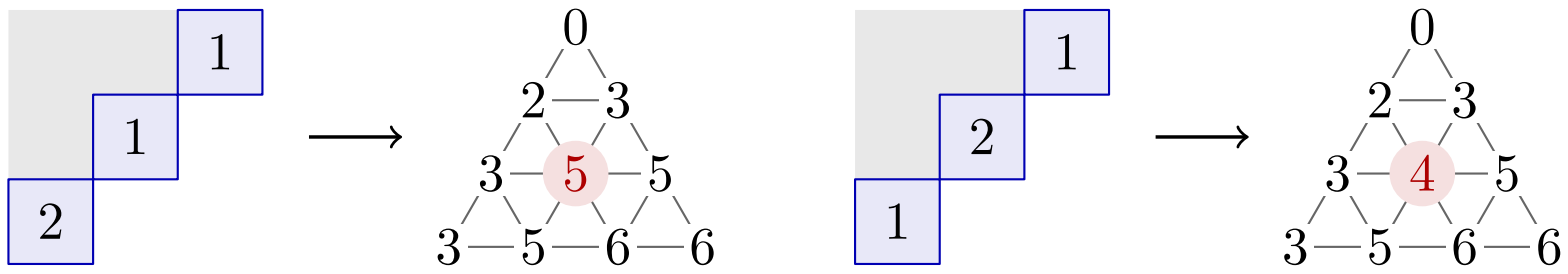

For example, take \ts $\lambda=\mu=(2,1)$ \ts and \ts $\nu=(3,2,1)$.
The three cells of \ts $\nu/\lambda$ \ts lie in distinct rows and
columns.  The two possible words are \ts $112$ \ts and \ts $121$.
The only interior height is \ts $h_{12}=3+2=5$ \ts in the first case
and \ts $h_{12}=3+1=4$ \ts in the second (see Figure~\ref{fig:lrmodels}).

For fixed boundary data, the slacks in~\eqref{eq:rh} form the triangle
of Berenstein and Zelevinsky~\cite{BZ92,PV05}.  In the dual
\emph{honeycomb} of Knutson and Tao~\cite[App.~2]{KT99}, these
slacks are the lengths of the corresponding edges, in lattice units.

\smallskip

\subsection{Puzzles and honeycombs}\label{ss:histpuzzles}
The puzzle rule of Knutson, Tao and Woodward \cite{KTW04} counts
the same coefficient by puzzles on an equilateral triangle.
The three partitions now specify three boundary words, as described
in~\S\ref{ss:rule}.  Thus the two puzzles in Figure~\ref{fig:two}
and the two hives in Figure~\ref{fig:lrmodels} both give
\ts $c^{321}_{21,21}=2$.

To pass from a puzzle to a honeycomb, Knutson, Tao and Woodward
\cite[Fig.~17]{KTW04} extend the strips of rhombi at the boundary
and shrink the edges labeled~$1$ to points.  Regions of $1$-triangles
become vertices, and the strips of rhombi become edges.  We use the
same construction in~\S\ref{ss:projection}.  For an arbitrary region,
the projected triangles can overlap (see Figure~\ref{fig:overlap}).
For illustrations of puzzles, tableaux, mosaics and honeycombs,
see Zinn-Justin's interactive puzzle viewer~\cite{ZinApp}.

In \cite{KT03}, Knutson and Tao extended this rule to equivariant
cohomology by introducing additional puzzle pieces.  Other puzzle
rules are known for \ts $K$-theory, partial flag
varieties and several classes of Schubert coefficients,
although the number of pieces is no longer bounded.
For an overview of these puzzle rules, see Knutson's ICM
survey~\cite[\S2]{Knu23}.

We use only the pieces in~\eqref{eq:pieces}.  Purbhoo \cite[\S2.4]{Pur}
described the correspondence between puzzles and mosaics, attributing
the lift to Knutson and Tao.  Zinn-Justin \cite[App.~A]{ZJ} used
a related deformation to pass between puzzles and tilings.
We apply their correspondence in Section~\ref{s:count}.

\smallskip

\subsection{Saturation}\label{ss:hist-saturation}
Write \ts $k\lambda$ \ts for the partition with parts \ts $k\lambda_i$.
The saturation theorem of Knutson
and Tao \cite{KT99} states that for every integer \ts $k\ge 1$,
\begin{equation}\label{eq:classic}
 c^\nu_{\lambda,\mu}>0
 \quad\Longleftrightarrow\quad
 c^{k\nu}_{k\lambda,k\mu}>0\..
\end{equation}
In the hive model of~\S\ref{ss:histlr}, multiplying all heights
by~$k$ proves the forward implication.  Conversely, dividing a hive by~$k$ gives integral
boundary heights, but the interior heights may be fractional.
This is the integrality problem of Theorem~\ref{thm:saturation}
on a triangle without the extra bounds (see Remark~\ref{rem:classical}).

Danilov and Koshevoy \cite{DK03} studied the relation between discrete
concave functions and spectra of Hermitian matrices.  Discrete
concavity also underlies their work on tableau bijections and the
octahedron recurrence~\cite{DK08}.  Danilov, Karzanov and
Koshevoy \cite{DKK05} studied a relaxation of the hive inequalities
on convex triangular grids, extending Gelfand--Tsetlin patterns.

Our proof builds on Buch's deformation of hives \cite{Buc00}
and Karzanov's work on convex triangular grids~\cite{Kar04,Kar05}.
Karzanov calls the collection of edge increments of a hive a
\emph{concave cocirculation}.  His construction of cycles
in \cite[\S3]{Kar04} starts with nonintegral increments.
Our forest lemma applies to real data.  Even on a triangle,
a hive polytope with integral boundary heights can have fractional
vertices (see~\cite[Example~2]{Buc00}).

\smallskip

We recover the Knutson--Tao integrality theorem for convex grids
in the form given in~\cite[Thm.~1.1]{Kar04}.  Karzanov's stronger
theorem preserves the integral boundary increments even when
other boundary increments are fractional~\cite{Kar04,Kar05}.

\smallskip
\begin{cor}\label{cor:convex}
On a convex polygon in the triangular grid, any integral boundary
heights admitting a real hive admit an integer hive.
\end{cor}

\begin{proof}
We show how to choose the auxiliary bounds in Theorem~\ref{thm:saturation}.
Fix a real hive.  At a boundary vertex~$u$, write
\ts $x_i=h(u)-h(u_i)$ \ts and take \ts $a_0=x_0$, \ts $a_r=x_r$.
By convexity, \ts $r\le 3$.  For \ts $r=1$ \ts there is nothing to
choose.  For \ts $r=2$ \ts take \ts $a_1=-M$ \ts for a sufficiently
large integer~$M$.  For \ts $r=3$ \ts the two boundary edges are
collinear, so concavity gives \ts $a_0+a_3\ge 0$.  Take
\[
               a_1=a_0-M,\qquad a_2=-M.
\]
The two slacks in~\eqref{eq:admiss} are \ts $0$ \ts and
\ts $a_0+a_3$.  Again, a sufficiently large~$M$ ensures~\eqref{eq:given}.
\end{proof}

\smallskip

\subsection{Other saturation results}\label{ss:other-sat}
For a survey of saturation results and counterexamples, see \cite{PR27}.
In particular,
Min \cite{Min24} used honeycombs on a M\"obius strip to prove
saturation for Newell--Littlewood coefficients.  Our construction
requires a topological disk.

In \cite{ARY13}, Anderson, Richmond and Yong proved saturation for
equivariant Schubert coefficients of Grassmannians.
Kirillov's conjecture \cite[Conj.~6.28]{Kir04}
on saturation of classical Schubert coefficients was disproved
in \cite{PR27} and \cite{PS26}.  We showed there that both the
forward and backward implications of \eqref{eq:classic} fail for
Schubert coefficients.

\smallskip

\subsection{Positivity versus counting}\label{ss:histcomplex}
De Loera and McAllister \cite[Thm.~1.1]{DM06} and, independently,
Mulmuley, Narayanan and Sohoni \cite{MNS12} used saturation and
linear programming to decide positivity of LR coefficients in polynomial time.
For a combinatorial algorithm based on network flows, see B\"urgisser and
Ikenmeyer~\cite{BI13}.  Narayanan \cite{Nar06} proved that computing
LR coefficients for partitions given in binary is \ts $\sharpP$-complete.

The unary case was settled independently in AI-assisted papers by
Panova \cite{Pan26} and Liu--Meng \cite{LM26}.  Both proofs pass
through the enumeration of nonnegative integer matrices with given
margins.  Panova uses congruences for repeated margins to recover
counts of assignments.  Liu and Meng obtain a dichotomy for a family
of restrictions on the matrix entries.  Their reduction to LR~coefficients
uses a rectangular partition and a skew diagram with at most one cell
in each column.  We illustrate it in Figure~\ref{fig:matrices}.

\medskip
\section{The two models}\label{s:model}

We describe both tiling problems in the same coordinates.  First,
we reduce both problems to the case of full edge contacts and remove forced puzzle pieces.
We then define the projection used to recover the tilings.

\smallskip

\subsection{Unit edges}\label{ss:unit}
We measure input size by the number of unit boundary steps.  In the first
problem, orient the polygon so that a chosen boundary step points to the right.
Every tile edge then makes an angle divisible by~$30^\circ$ with
the horizontal.  Indeed, the directions within each tile differ by
multiples of~$30^\circ$, and adjacent tiles share a direction.
The graph of such contacts is connected, as one sees by joining two
interior points by a path that avoids all tile vertices.  Thus one can
reject a boundary with any other directions.  For a puzzle, the
directions are multiples of~$60^\circ$.

\smallskip
\begin{lemma}\label{lem:unit}
Suppose a simple polygon with integral side lengths is tiled by polygons
all of whose sides have length one.  Two tiles meeting along a segment
share an entire edge.  The boundary edges of the tiles give the unit
subdivision of the boundary of the polygon.
\end{lemma}

\begin{proof}
Orient all the boundaries counterclockwise.  Fix an oriented line and
count each edge it contains with a sign according to its direction.
On this line, the sum of the signed indicator functions of the tile
edges equals that of the unit boundary edges, up to endpoints.
Distinct translates of the indicator of a unit interval are linearly
independent in finite sums.  Indeed, look just to the right of the
leftmost starting point.  Thus the signed counts agree on each unit
interval separately.  At most one tile can have a given oriented edge,
since two such tiles would overlap on the same side of the edge.
\end{proof}

\smallskip

\subsection{Removing boundary edges labeled~2}\label{ss:peel}
By~\eqref{eq:pieces}, a boundary edge labeled~$2$ determines the
two remaining labels on its incident triangle.  Check all such
triangles for agreement with the given labels and with one another.
Delete them, recording the newly exposed labels.  The remaining
boundary has labels in~$\{0,1\}$, and the number of fillings is unchanged.

Consider the edge-connected components of what remains.  All deleted triangles touch
the exterior along edges, so the exterior remains connected through
edges.  The same holds for the complement of any one component.
The boundary of a component cannot pinch at a vertex.  Otherwise, join two separated
sectors of the component by a simple arc in its interior and close it
through the vertex.  This separates the two intervening exterior
sectors, a contradiction.  Thus the components are again disks.  This
argument also permits us to separate initial contacts at vertices.

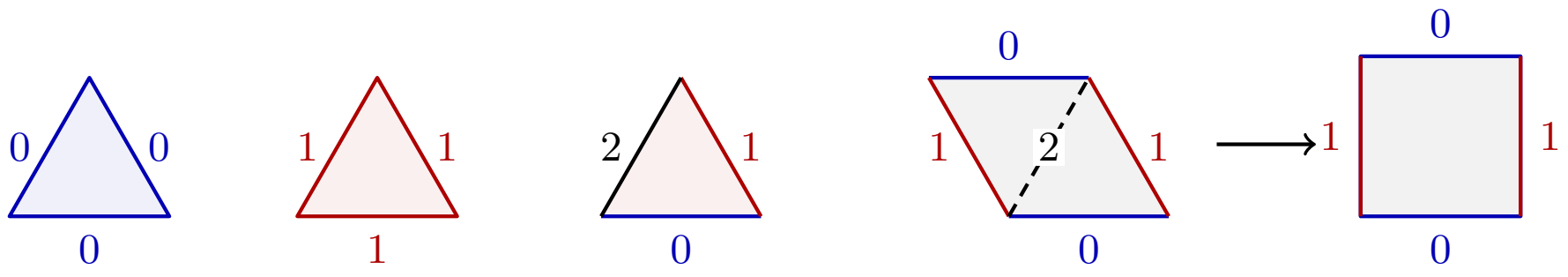
\begin{figure}[htb]
\centering
\begin{tikzpicture}[x=1.2cm,y=1.2cm,line width=.8pt,line join=round,font=\footnotesize]
\foreach \figLoopxx/\figLooptone/\figLoopbit in {0/darkblue/0,1.8/darkred/1}{
  \begin{scope}[shift={(\figLoopxx,0)}]
   \draw[\figLooptone,fill=\figLooptone!6] (0,0)--(1,0) node[midway,below] {$\figLoopbit$}
     --(.5,.866) node[midway,right] {$\figLoopbit$}--cycle node[midway,left] {$\figLoopbit$};
  \end{scope}}
\begin{scope}[shift={(3.7,0)}]
 \fill[darkred!6] (0,0)--(1,0)--(.5,.866)--cycle;
 \draw[darkblue] (0,0)--(1,0) node[midway,below] {$0$};
 \draw[darkred] (1,0)--(.5,.866) node[midway,right] {$1$};
 \draw[black] (.5,.866)--(0,0) node[midway,left] {$2$};
\end{scope}
\begin{scope}[shift={(6.25,0)}]
 \fill[black!5] (0,0)--(1,0)--(.5,.866)--(-.5,.866)--cycle;
 \draw[darkblue] (0,0)--(1,0) node[midway,below] {$0$}
       (-.5,.866)--(.5,.866) node[midway,above] {$0$};
 \draw[darkred] (1,0)--(.5,.866) node[midway,right] {$1$}
       (0,0)--(-.5,.866) node[midway,left] {$1$};
 \draw[densely dashed] (0,0)--(.5,.866) node[midway,fill=white,inner sep=1pt] {$2$};
 \draw[black,->] (1.3,.45)--(1.92,.45);
 \draw[darkblue,fill=black!5] (2.2,0) rectangle (3.2,1);
 \draw[darkred] (2.2,0)--(2.2,1) node[midway,left] {$1$}
          (3.2,0)--(3.2,1) node[midway,right] {$1$};
 \node[darkblue,below] at (2.7,0) {$0$};
 \node[darkblue,above] at (2.7,1) {$0$};
\end{scope}
\end{tikzpicture}
\caption{The three triangles up to rotation.  A boundary edge labeled~$2$
forces the third type of triangle.  At an interior $2$-edge, two such triangles
form the rhombus shown at right.  Rotating the $1$-edges opens it
to a square.}\label{fig:rules}
\end{figure}

Pair the two mixed triangles incident to each remaining edge labeled~$2$.
The resulting tiles are monochromatic triangles and unit rhombi,
as in Figure~\ref{fig:rules}.  Each rhombus has a unique subdivision
restoring its diagonal labeled~$2$.  We work with these larger pieces
from now on.

\smallskip

\subsection{Two lattice coordinates}\label{ss:coordinates}
Let~$L$ be the triangular lattice with basis \ts $(1,0)$ \ts and
\ts $(1/2,\sqrt3/2)$.  Write \ts $R_\alpha$ \ts for counterclockwise
rotation through angle~$\alpha$.  In both models, let
\[
  T\ts=\ts R_{120^\circ}, \qquad
  S\ts=\ts
  \begin{cases}
   R_{-30^\circ} &\text{for square--triangle tilings},\\
   I &\text{for puzzles}.
  \end{cases}
  \qquad ST\ts=\ts R_\delta\..
\]
Thus \ts $\delta=90^\circ$ \ts or \ts $120^\circ$, respectively.

For square--triangle tilings, the twelve possible unit vectors split
into the six in~$L$ and the six in~$SL$.  Label them~$0$ and~$1$,
respectively.  For puzzles, use the given edge labels.
In both models, every remaining triangle is monochromatic.
Call it a
\defn{$0$-triangle} or a \defn{$1$-triangle} according to its label.
We call the squares or the rhombi \defn{mixed tiles}.  In either model, a mixed tile to the
left of an oriented $0$-edge with vector~$e$ has consecutive edge vectors
\begin{equation}\label{eq:mixed}
 e,\quad STe,\quad -e,\quad -STe,
\end{equation}
with labels \ts $0,1,0,1$.  For puzzles, this follows by reading
\ts $012$ \ts around the triangle with third vector \ts $-e-Te$.

Choose a boundary vertex as the origin.  On a directed tile edge with
vector~$d$, define
\begin{equation}\label{eq:pq}
 (\Delta p,\Delta q)\ =\
 \begin{cases}
  (d,0) &\text{on a $0$-edge},\\
  (0,S^{-1}d) &\text{on a $1$-edge}.
 \end{cases}
\end{equation}
Both increments sum to zero around every tile.  By simple connectivity,
they integrate to two functions with values in~$L$ at all vertices.
Set both functions equal to zero at the origin and extend them affinely over
every tile.  We have
\[
 x\ts=\ts p(x)+S q(x).
\]
The functions on the boundary are known from the start.  Check that
both boundary walks close.  If the boundary is monochromatic, fill
the polygon by the corresponding unit triangles.  In what follows,
we can assume both labels occur.

\smallskip

\subsection{The projection}\label{ss:projection}
Under~$p$, a $0$-triangle is translated, a $1$-triangle contracts to
a point, and a mixed tile contracts to a unit edge.  Starting at a
$0$-edge, continue across opposite sides of successive mixed tiles in
both directions.  The resulting \defn{strip} ends at $0$-triangles
or at boundary edges.  Indeed, by~\eqref{eq:mixed}, each step from
right to left across an edge~$e$ adds~$Te$ to~$q$.  A strip therefore
cannot close.  A direct contact
is a strip of length zero.  Consequently
\begin{equation}\label{eq:strip}
 q_{\rm left}-q_{\rm right}\ =\ m_e\,Te,
\end{equation}
where \ts $m_e$ \ts is the number of mixed tiles in the strip.
Here the $q$-value at an end is constant on the triangle or boundary
edge at that end.

\begin{figure}[htb]
\centering
\begin{tikzpicture}[scale=.84,baseline=0pt,line join=round]
\draw[fill=darkred!15,line width=.46pt] (0.0000,0.0000)--(0.0000,1.0000)--(-0.8660,0.5000)--cycle;
\draw[fill=darkred!15,line width=.46pt] (0.0000,1.0000)--(-0.8660,1.5000)--(-0.8660,0.5000)--cycle;
\draw[fill=darkred!15,line width=.46pt] (0.0000,1.0000)--(0.0000,2.0000)--(-0.8660,1.5000)--cycle;
\draw[fill=darkred!15,line width=.46pt] (0.0000,2.0000)--(-0.8660,2.5000)--(-0.8660,1.5000)--cycle;
\draw[fill=darkred!15,line width=.46pt] (0.0000,2.0000)--(0.0000,3.0000)--(-0.8660,2.5000)--cycle;
\draw[fill=darkred!15,line width=.46pt] (0.0000,3.0000)--(-0.8660,3.5000)--(-0.8660,2.5000)--cycle;
\draw[fill=darkred!15,line width=.46pt] (0.0000,3.0000)--(0.0000,4.0000)--(-0.8660,3.5000)--cycle;
\draw[fill=darkred!15,line width=.46pt] (0.0000,4.0000)--(-0.8660,4.5000)--(-0.8660,3.5000)--cycle;
\draw[fill=black!3,line width=.46pt] (0.0000,0.0000)--(1.0000,0.0000)--(1.0000,1.0000)--(0.0000,1.0000)--cycle;
\draw[fill=darkblue!16,line width=.46pt] (0.0000,1.0000)--(1.0000,1.0000)--(0.5000,1.8660)--cycle;
\draw[fill=black!3,line width=.46pt] (0.0000,3.0000)--(1.0000,3.0000)--(1.0000,4.0000)--(0.0000,4.0000)--cycle;
\draw[fill=darkblue!16,line width=.46pt] (0.0000,4.0000)--(1.0000,4.0000)--(0.5000,4.8660)--cycle;
\node at (0.067,-.43) {\small$s=1$};
\end{tikzpicture}\qquad\qquad
\begin{tikzpicture}[scale=.84,baseline=0pt,line join=round]
\draw[fill=darkred!15,line width=.46pt] (0.0000,0.0000)--(0.0000,0.5000)--(-0.4330,0.2500)--cycle;
\draw[fill=darkred!15,line width=.46pt] (0.0000,0.5000)--(-0.4330,0.7500)--(-0.4330,0.2500)--cycle;
\draw[fill=darkred!15,line width=.46pt] (0.0000,0.5000)--(0.0000,1.0000)--(-0.4330,0.7500)--cycle;
\draw[fill=darkred!15,line width=.46pt] (0.0000,1.0000)--(-0.4330,1.2500)--(-0.4330,0.7500)--cycle;
\draw[fill=darkred!15,line width=.46pt] (0.0000,1.0000)--(0.0000,1.5000)--(-0.4330,1.2500)--cycle;
\draw[fill=darkred!15,line width=.46pt] (0.0000,1.5000)--(-0.4330,1.7500)--(-0.4330,1.2500)--cycle;
\draw[fill=darkred!15,line width=.46pt] (0.0000,1.5000)--(0.0000,2.0000)--(-0.4330,1.7500)--cycle;
\draw[fill=darkred!15,line width=.46pt] (0.0000,2.0000)--(-0.4330,2.2500)--(-0.4330,1.7500)--cycle;
\draw[fill=black!3,line width=.46pt] (0.0000,0.0000)--(1.0000,0.0000)--(1.0000,0.5000)--(0.0000,0.5000)--cycle;
\draw[fill=darkblue!16,line width=.46pt] (0.0000,0.5000)--(1.0000,0.5000)--(0.5000,1.3660)--cycle;
\draw[fill=black!3,line width=.46pt] (0.0000,1.5000)--(1.0000,1.5000)--(1.0000,2.0000)--(0.0000,2.0000)--cycle;
\draw[fill=darkblue!16,line width=.46pt] (0.0000,2.0000)--(1.0000,2.0000)--(0.5000,2.8660)--cycle;
\node at (0.283,-.43) {\small$s=1/2$};
\end{tikzpicture}\qquad\qquad
\begin{tikzpicture}[scale=.84,baseline=0pt,line join=round]
\draw[fill=darkred!15,line width=.46pt] (0.0000,0.0000)--(0.0000,0.2000)--(-0.1732,0.1000)--cycle;
\draw[fill=darkred!15,line width=.46pt] (0.0000,0.2000)--(-0.1732,0.3000)--(-0.1732,0.1000)--cycle;
\draw[fill=darkred!15,line width=.46pt] (0.0000,0.2000)--(0.0000,0.4000)--(-0.1732,0.3000)--cycle;
\draw[fill=darkred!15,line width=.46pt] (0.0000,0.4000)--(-0.1732,0.5000)--(-0.1732,0.3000)--cycle;
\draw[fill=darkred!15,line width=.46pt] (0.0000,0.4000)--(0.0000,0.6000)--(-0.1732,0.5000)--cycle;
\draw[fill=darkred!15,line width=.46pt] (0.0000,0.6000)--(-0.1732,0.7000)--(-0.1732,0.5000)--cycle;
\draw[fill=darkred!15,line width=.46pt] (0.0000,0.6000)--(0.0000,0.8000)--(-0.1732,0.7000)--cycle;
\draw[fill=darkred!15,line width=.46pt] (0.0000,0.8000)--(-0.1732,0.9000)--(-0.1732,0.7000)--cycle;
\draw[fill=black!3,line width=.46pt] (0.0000,0.0000)--(1.0000,0.0000)--(1.0000,0.2000)--(0.0000,0.2000)--cycle;
\draw[fill=darkblue!16,line width=.46pt] (0.0000,0.2000)--(1.0000,0.2000)--(0.5000,1.0660)--cycle;
\draw[fill=black!3,line width=.46pt] (0.0000,0.6000)--(1.0000,0.6000)--(1.0000,0.8000)--(0.0000,0.8000)--cycle;
\draw[fill=darkblue!16,line width=.46pt] (0.0000,0.8000)--(1.0000,0.8000)--(0.5000,1.6660)--cycle;
\node at (0.413,-.43) {\small$s=1/5$};
\end{tikzpicture}\qquad\qquad
\begin{tikzpicture}[scale=.84,baseline=0pt,line join=round]
\draw[fill=darkblue!16,line width=.46pt] (0.0000,0.0000)--(1.0000,0.0000)--(0.5000,0.8660)--cycle;
\node at (.5,.32) {\small$2$};
\node at (0.500,-.43) {\small$s=0$};
\end{tikzpicture}
\caption{As \ts $s$ \ts decreases, two distinct triangles come to
occupy the same position.  At \ts $s=1/5$ \ts their interiors already overlap.
The number at right gives the multiplicity.}\label{fig:overlap}
\end{figure}
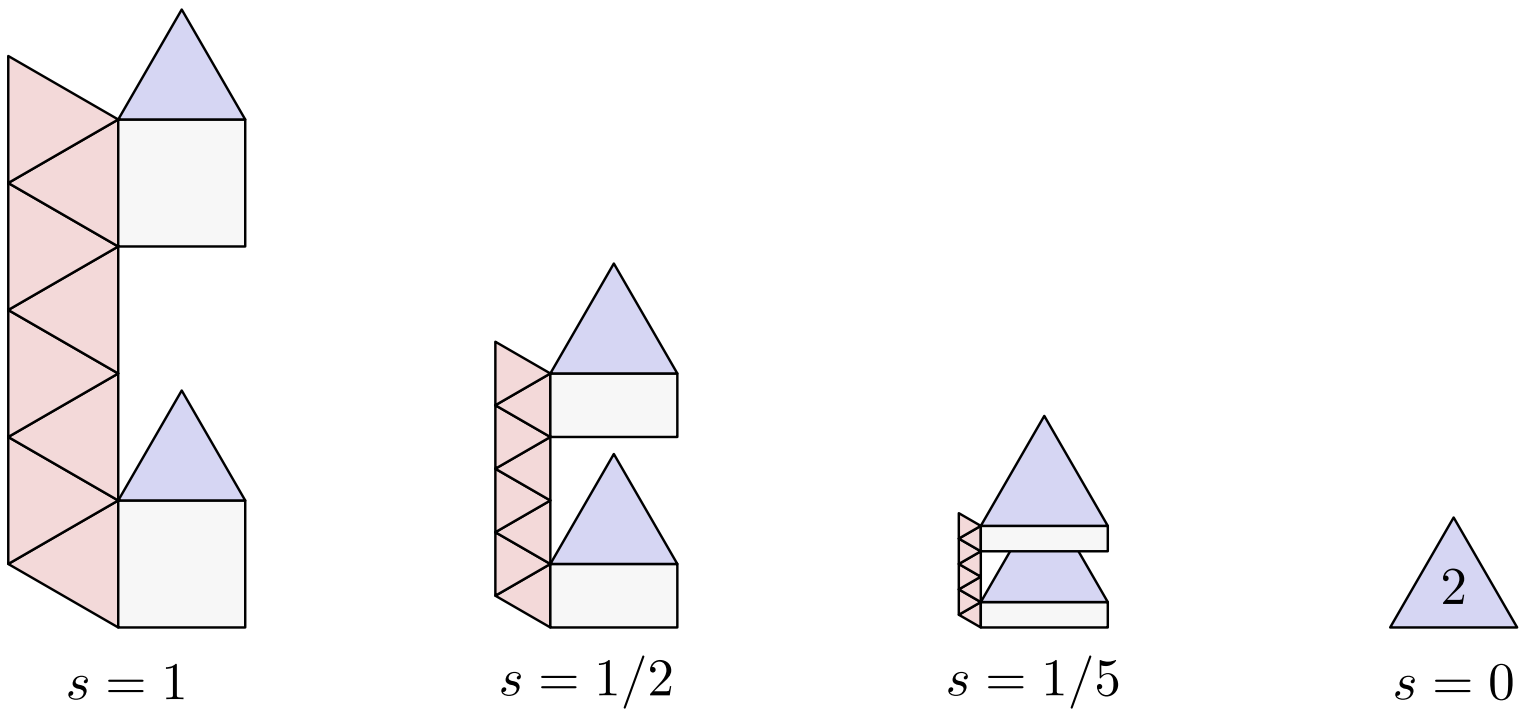

We need to know how the sides of the projected triangles are paired
by strips.  Even their locations and multiplicities would not specify
the pairing when the projection overlaps itself.  In Figure~\ref{fig:overlap}, we scale the second
coordinate by~$s$, replacing $p+S q$ by $p+s S q$.  Both blue triangles
have the same projection when~$s=0$.

\medskip
\section{Recovering the projection}\label{s:recover}

The projection defined in Section~\ref{s:model} may identify
distinct triangles.  We show how to recover the individual copies
and the pairing of their sides from the boundary data by linear
programming.

\smallskip

\subsection{Boundary data}
Let \ts $P$ \ts be the original polygon, with \ts $N$ \ts unit boundary edges.
At any stage, we reject the instance if a necessary condition for
a tiling fails.  In particular, we may reject it if it exceeds any
of the size bounds below.  In Section~\ref{s:algorithm}, we prove
that every accepted instance admits a tiling.

\smallskip
\begin{lemma}\label{lem:recover}
From the labeled boundary of~$P$ one can recover in polynomial time,
up to a permutation of identical copies, the following data common to
all tilings.
\begin{enumerate}
\item the copies of each projected $0$-triangle,
\item the pairing by strips of all their sides and all boundary $0$-edges.
\end{enumerate}
\end{lemma}
\smallskip

The lengths of the strips can vary with the tiling.  To recover the
pairing, we shrink all $1$-edges by the same factor~$s$.  For a given
tiling, the resulting map is
\begin{equation}\label{eq:scale}
 X_s(x)\ =\ p(x)+sS q(x)\ =\ sx+(1-s)p(x),\qquad 0<s\le1\..
\end{equation}
The $0$-triangles keep their size, the $1$-triangles have side~$s$,
and the mixed tiles become parallelograms with side lengths~$1,s$.
All edge directions are preserved.  For small~$s$ we can read the
pairing near the midpoints of the projected edges.

We know~$p$ only on the boundary.  We will extend it by linear
programming.  The extension need not come from a tiling.  We show
that after shrinking, the extension and any tiling give the same pairing.

\smallskip

\subsection{Extending the boundary map}\label{ss:extension}
On a $0$-triangle, the derivative of~$p$ is~$I$, and on a
$1$-triangle, it is zero.  On a mixed tile~\eqref{eq:mixed}, it is
the projection~$P_e$ onto~$e$ parallel to~$STe$ (see Figure~\ref{fig:lifts}).  Write
\[
 A=R_{\delta-90^\circ},\qquad
 P_e v\ =\ \frac{\langle Ae,v\rangle}{\sin\delta}\,e,
 \qquad
 \mathcal M=\{0,I\}\cup\{P_e:e\in L,\ |e|=1\}.
\]
Indeed, $Ae$ is perpendicular to~$STe$ and
$\langle Ae,e\rangle=\sin\delta$.  Since~$P_{-e}=P_e$, there
are just three projections.

First construct a triangulation of~$P$ refining every possible tiling.
Both~$p$ and~$q$ have norm at most~$N$ on the boundary and derivative
of norm at most~$1/\sin\delta$ on each tile.  For~$q$, this follows
from \ts $S q=x-p$, \ts since~$I-P_e$ is the complementary projection.
Any point can be joined to the boundary by a segment in~$P$ of
length at most~$\diam P\le N/2$.  Thus \ts $|p|,|q|\le 2N$ \ts everywhere.
Draw the lines in all tile directions through all points
\[
        p_0+S q_0,\qquad p_0,q_0\in L,\quad |p_0|,|q_0|\le 2N.
\]
These lines contain all tile edges.  Triangulate their arrangement
inside~$P$.  There are \ts $O(N^4)$ \ts pairs~$(p_0,q_0)$, and all
intersections have coordinates in~$\qqq(\sqrt3)$ of polynomial bit length.

Seek a continuous map~$Y$, affine on these triangles, with
\ts $Y=p$ \ts on~$\partial P$ and each derivative in the convex hull
of~$\mathcal M$.  On each triangle~$uvw$, require
\[
 Y(z)-Y(u)=\sum_{M\in\mathcal M}\lambda_M M(z-u)
 \quad (z=v,w),\qquad
 \lambda_M\ge0,\quad\sum_{M\in\mathcal M}\lambda_M=1,
\]
with a separate set of coefficients for each triangle.

We use a rational linear program.  Write each coordinate of a vertex image
as \ts $a+b\sqrt3$ \ts with two variables~$a,b$.  In the boundary
conditions and the equations above, equate coefficients of~$1$ and
\ts $\sqrt3$ \ts separately, using the same~$\lambda_M$ in both parts.
These stronger requirements hold for an actual tiling.  Indeed, its
map~$p$ takes the subdivision vertices to~$\qqq(\sqrt3)^2$, and we
can choose a single~$M$ on each triangle.  Conversely, recombining the two equations gives the required
map~$Y$ from any solution.  Reject if the program is infeasible.

\smallskip

\subsection{Independence of the extension}\label{ss:continuation}
Fix~$s>0$ as in~\eqref{eq:scale}.  Set
\ts $Y_s(x)=sx+(1-s)Y(x)$.  The key observation is that
\[
 \langle A P_e v,v\rangle
    =\frac{\langle Ae,v\rangle^2}{\sin\delta}\ \ge\ 0.
\]
The same inequality holds for~$0,I$ and hence for every matrix in the
convex hull of~$\mathcal M$.  On every triangle we obtain
\[
 \langle A\,D Y_s\,v,v\rangle\ \ge\ s\sin\delta\,|v|^2.
\]
Thus the derivative is nonsingular.  Varying~$s$ from~$1$ shows
that every triangle keeps its orientation.  At a vertex, the angles
of the incident triangles vary continuously, and their sum is fixed
modulo~$360^\circ$, since the boundary directions are unchanged.
The sum is therefore constant.  Hence~$Y_s$ is an \defn{immersion},
i.e., it is locally an orientation-preserving embedding, even at the boundary.

Suppose now that a tiling exists.  Interpolate linearly from~$Y$
to~$p$.  The derivatives stay in the same convex hull, so at scale~$s$
we have a continuous family of immersions from~$Y_s$ to~$X_s$ with
fixed boundary.  The following observation shows that we can use
either map to read the pairing.

\smallskip
\begin{claim}\label{cl:imm}
Two maps in a continuous family of piecewise linear immersions of
a compact disk on a fixed triangulation, with fixed boundary map,
differ by a homeomorphism of the disk fixing its boundary pointwise.
\end{claim}

\begin{proof}
Fix a member~$X$ of the family.  For any sufficiently close member~$Z$,
solve \ts $X(\phi(x))=Z(x)$ \ts using the local inverse of~$X$ near~$x$.
At boundary points, the fixed boundary rays and orientation give a
common image sector for all nearby parameters.  Thus on smaller
closed neighborhoods, the solutions exist uniformly and converge
uniformly to the identity.  Choose a finite cover by such neighborhoods.
The solutions agree on overlaps since~$X$ is
injective on sets of sufficiently small diameter, by the Lebesgue
number lemma.  Thus~$\phi$ is a local homeomorphism fixing the boundary.
By compactness, it is a covering map.  Since the disk is simply connected,
it is a homeomorphism.  The claim now follows from the connectedness of
the parameter interval.
\end{proof}

\smallskip

\subsection{Reading the pairing}\label{ss:pair}
Take \ts $s=1/(1000N)$.  For any tiling,
\begin{equation}\label{eq:close}
             |X_s(x)-p(x)|=s|q(x)|\le 1/500.
\end{equation}
For each elementary lattice triangle within distance~$2N$ of the
origin, find the preimages of its center under~$Y_s$.  By
Claim~\ref{cl:imm}, we can analyze them using~$X_s$.  Only translated
copies of this $0$-triangle can contain the center, and each copy
does, by~\eqref{eq:close}.

\begin{figure}[htb]
\centering
\begin{tikzpicture}[font=\small,line join=round,line cap=round,line width=.46pt]
\begin{scope}[shift={(-.9,.45)},scale=1.08]
  \coordinate (o) at (0,0);
  \coordinate (e) at (2.45,0);
  \coordinate (n) at (30:2.30);
  \coordinate (v) at (1.33,1.94);
  \coordinate (p) at (2.45,0);
  \draw[black!55,dashed] (v)--(p);
  \draw[->,semithick] (o)--(120:1.48) node[above] {$STe$};
  \draw[->,semithick] (o)--(v) node[above] {$v$};
  \draw[->,darkblue,thick] (o)--(n) node[right] {$Ae$};
  \draw[->,darkred,thick] (o)--(p) node[right] {$P_ev$};
  \draw[->,thick] (o)--(1,0) node[below] {$e$};
  \draw (120:.21)--(-.105+.1819,.1819+.105)--(30:.21);
  \fill (o) circle (1.25pt);
\end{scope}
\begin{scope}[shift={(4.53,.37)},scale=2.55]
  \draw[gray,dashed] (-.5,0)--(0,-.866025)--(.5,0);
  \draw[fill=darkblue!16] (-.5,0)--(0,.866025)--(.5,0)--cycle;
  \draw[darkred,line width=1pt] (0,.288675)--(0,-.288675);
  \fill[darkred] (0,.288675) circle (.58pt) node[left] {$b$};
  \fill[darkred] (0,-.288675) circle (.58pt) node[left] {$b'$};
\end{scope}
\foreach \figLoopoffset/\figLoopj/\figLooplift in {8.03/1/0,11.38/2/.135}{
\begin{scope}[shift={(\figLoopoffset,.37)},scale=2.55]
  \draw[gray,densely dashed] (0,-.288675)--(0,\figLooplift);
  \draw[fill=black!3] (-.5,\figLooplift) rectangle (.5,{\figLooplift+.045});
  \draw[fill=darkblue!16] (-.5,{\figLooplift+.045})--(0,{\figLooplift+.911025})
     --(.5,{\figLooplift+.045})--cycle;
  \draw[line width=.8pt] (-.5,\figLooplift)--(.5,\figLooplift);
  \draw[darkred,line width=1pt] (0,.288675)--(0,\figLooplift);
  \fill[darkred] (0,.288675) circle (.58pt) node[above left,inner sep=1.7pt] {$b_{\figLoopj}$};
  \fill[darkred] (0,\figLooplift) circle (.58pt);
  \node[below] at (.28,\figLooplift) {$E_{\figLoopj}$};
\end{scope}}
\end{tikzpicture}
\caption{At left, the projection $P_e$ for a puzzle, with $Ae$
perpendicular to $STe$.  For the example of Figure~\ref{fig:overlap},
the segment $bb'$ has two partial lifts.  Each runs from $b_j$ across a thin
rectangle to the marked boundary edge~$E_j$.  Strip widths are
exaggerated.}\label{fig:lifts}
\end{figure}
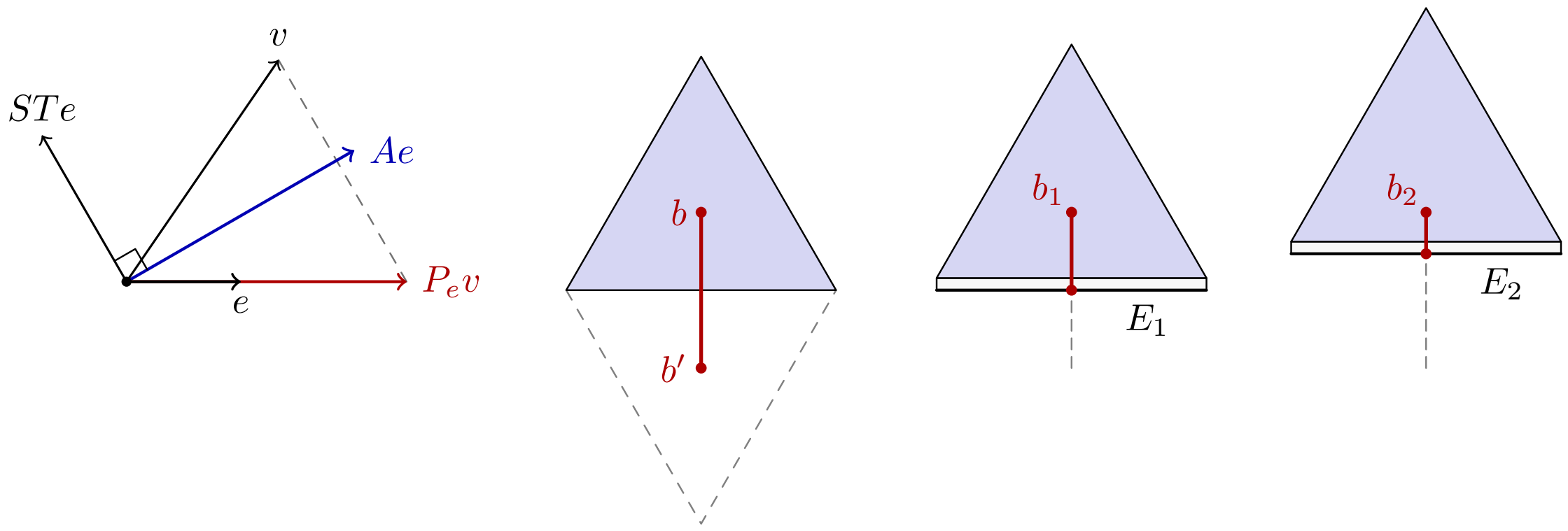

Join the centers of each pair of neighboring lattice triangles,
including neighbors just outside the search range.  This segment
bisects their common edge perpendicularly and stays at distance at
least~$\sqrt3/6$ from every other lattice edge.  By~\eqref{eq:close},
it can meet only copies of the two triangles and strips over
their common edge.  Each long side in such a strip is a translate of
the common edge by at most~$1/500$.  The bisector thus crosses
both long sides of each parallelogram in their interiors, even
in an oblique strip.  Each lifted arc
joins two centers, a center and a boundary edge, or two boundary
edges.  All boundary crossings are transverse in the interiors of
$0$-edges (see Figure~\ref{fig:lifts}).

Intersect the test segments with the images of the triangles under~$Y_s$
and follow the resulting pieces in the domain, using the incidences of
the triangulation even when a segment passes through a vertex or runs along an edge.  The linear program
has polynomial size and admits a solution of polynomial bit length
when feasible~\cite{Sch86}.  Thus all intersections and comparisons
in~$\qqq(\sqrt3)$ take polynomial time.  This proves Lemma~\ref{lem:recover}.

\medskip
\section{Triangulated disks and hives}\label{s:heights}

The pairings from Section~\ref{s:recover} determine triangulated
disks.  We describe the gluings at their vertices and construct
hives whose edge inequalities govern the lengths of the strips.

\smallskip

\subsection{The fiber over a vertex}\label{ss:fiber}
The pairing of the sides gives the projected triangles and their
neighbors.  To recover the missing $1$-triangles, we need to know
which sides of the strips surround them.  Fix \ts $v\in L$
\ts and consider the connected components of the \defn{fiber} \ts $p^{-1}(v)$.
We say that a component is \defn{anchored} if it meets \ts $\partial P$.

Suppose a tiling exists.  Replace~$v$ by the regular
hexagon with vertices \ts $v+\epsilon e$, \ts where \ts $e$ \ts ranges
over the six unit vectors of~$L$, and \ts $0<\epsilon<1/10$.  Its inverse
image consists of $1$-triangles, portions of mixed tiles extending
a distance~$\epsilon$ along their $0$-edges, and small corners of
$0$-triangles.  Contracting
the last two kinds of pieces onto the corresponding sides and vertices
gives a retraction onto the fiber.  The contractions agree along the
common edges.  Each component of the fiber gives one component
\ts $F_\epsilon$ \ts of this inverse image.

We can trace its boundary using the data from Lemma~\ref{lem:recover}.
At~$v$, join the two radial sides of each triangle corner.  Then join
the sides paired by strips.  This gives cycles and paths.  A path
starts at an outgoing boundary $0$-edge and ends at an incoming one,
both viewed from~$v$.  Such a path records a fan as in~\S\ref{ss:sat}.
We also allow the empty fan between two paired boundary edges.
Complete the
boundary walks by following the intervening runs of boundary $1$-edges
over~$v$, including empty runs.  These runs are known by~\eqref{eq:pq}.

\begin{figure}[htb]
\centering
\begin{tikzpicture}[font=\small,line join=round,line cap=round,line width=.46pt,>=stealth]
\begin{scope}[scale=2.57]
  \draw[fill=darkblue!16] (0:1)--(60:1)--(120:1)--(180:1)--cycle;
  \fill[darkblue!32] (0:.27)--(60:.27)--(120:.27)--(180:.27)--cycle;
  \foreach \figLoopk in {0,1,2,3}{
    \draw (0,0)--({60*\figLoopk}:1);
    \draw[->,line width=.68pt] (0,0)--({60*\figLoopk}:.74);
    \node at ({60*\figLoopk}:1.14) {$e_{\figLoopk}$};
  }
  \draw[darkblue,line width=.9pt] (0:.27)--(60:.27)--(120:.27)--(180:.27);
  \fill (0,0) circle (.6pt) node[below] {$v$};
\end{scope}
\begin{scope}[shift={(7.83,-.49)},scale=1.31]
  \coordinate (z0) at (1.732051,0);
  \coordinate (z1) at (1.732051,1);
  \coordinate (z2) at (0,2);
  \coordinate (z3) at (-1.732051,1);
  \coordinate (z4) at (-1.732051,0);
  \fill[darkred!15] (z0)--(z1)--(z2)--(z3)--(z4)--(-.866025,-.5)
     --(0,0)--(.866025,-.5)--cycle;
  \draw[black!62] (0,0)--(0,2)
     (-.866025,-.5)--(-.866025,1.5) (.866025,-.5)--(.866025,1.5)
     (0,0)--(z1) (0,0)--(z3) (z4)--(.866025,1.5) (z0)--(-.866025,1.5);
  \draw[line width=.85pt] (z4)--(-.866025,-.5)--(0,0)--(.866025,-.5)--(z0);
  \foreach \figLoopi/\figLoopj/\figLooplen in {0/1/1,1/2/2,2/3/2,3/4/1}{
    \draw[fill=black!3] (z\figLoopi)--++({60*\figLoopi}:.27)
       --++({60*\figLoopi+90}:\figLooplen)--(z\figLoopj)--cycle;
    \ifnum\figLooplen=2
      \draw (z\figLoopi) ++({60*\figLoopi+90}:1)--++({60*\figLoopi}:.27);
    \fi
    \ifnum\figLoopi<3
      \draw[fill=darkblue!32] (z\figLoopj)--++({60*\figLoopi}:.27)--++({60*\figLoopi+120}:.27)--cycle;
    \fi
  }
  \foreach \figLoopi/\figLoopj/\figLooplen in {0/1/1,1/2/2,2/3/2,3/4/1}{
    \draw[darkblue,line width=1pt] (z\figLoopi) ++({60*\figLoopi}:.27)--++({60*\figLoopi+90}:\figLooplen);
    \draw[darkblue,line width=1pt,->] (z\figLoopi) ++({60*\figLoopi}:.27)--++({60*\figLoopi+90}:{.65*\figLooplen});
    \ifnum\figLoopi<3
      \draw[darkblue,line width=1pt] (z\figLoopj) ++({60*\figLoopi}:.27)--++({60*\figLoopi+120}:.27);
    \fi
  }
  \node[darkblue,right] at (2.05,.56) {$m_0 STe_0$};
  \node[darkblue,rotate=-30] at (1.21,2.05) {$m_1 STe_1$};
  \node[darkblue,rotate=30] at (-1.21,2.05) {$m_2 STe_2$};
  \node[darkblue,left] at (-2.05,.56) {$m_3 STe_3$};
  \node[darkblue,above] at (0,2.29) {$C_\epsilon$};
  \node[fill=darkred!15,inner sep=2pt] at (0,.92) {$F_\epsilon$};
  \fill (z0) circle (1.05pt) node[below=2pt,xshift=1pt] {$A$};
  \fill (z4) circle (1.05pt) node[below=2pt,xshift=-1pt] {$B$};
  \fill[darkblue] (2.002051,0) circle (1.05pt) node[below right,inner sep=2pt] {$A_\epsilon$};
  \fill[darkblue] (-2.002051,0) circle (1.05pt) node[below left,inner sep=2pt] {$B_\epsilon$};
\end{scope}
\end{tikzpicture}
\caption{A fan of three corners at~$v$ and the corresponding
component~$F_\epsilon$ for $\delta=90^\circ$.  The strip lengths are
$1,2,2,1$.  The blue arc $C_\epsilon$ follows the strips from
$A_\epsilon$ to $B_\epsilon$, crossing a short chord at each corner.
The thickness $\epsilon$ is exaggerated.}\label{fig:fan}
\end{figure}
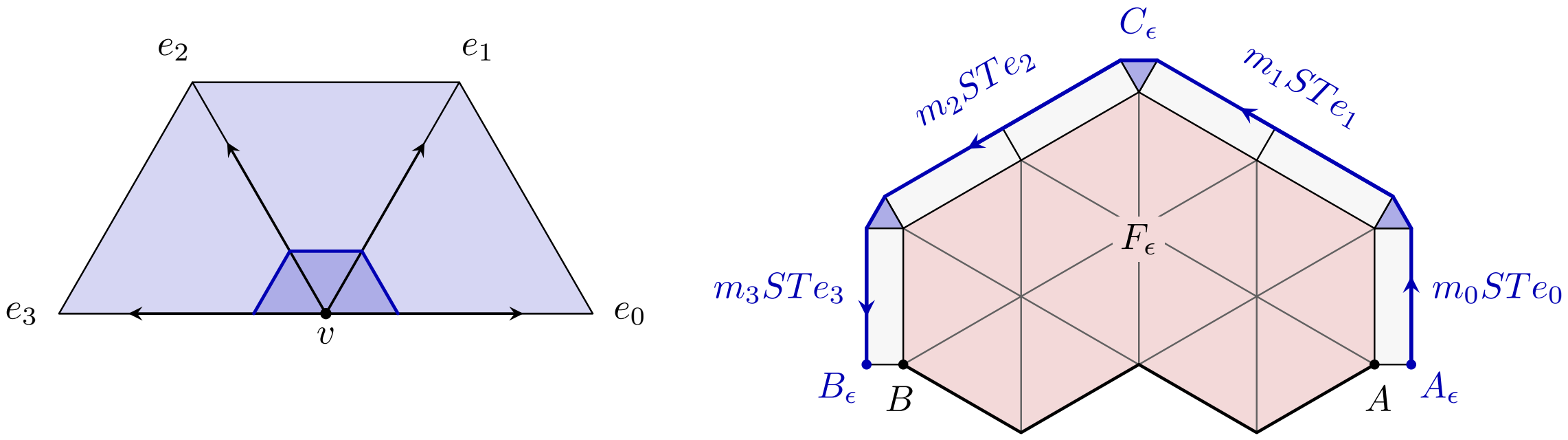

Consider a fan with \ts $r$ \ts triangle corners.  Write \ts $e_0,\ldots,e_r$
\ts for the successive radial unit vectors.  They turn counterclockwise
by~$60^\circ$ at each corner.  Denote by \ts $A,B$ \ts the corresponding
endpoints on \ts $\partial P$ \ts over~$v$.  With \ts $F_\epsilon$
\ts on its left, the arc \ts $C_\epsilon$ \ts of the fan goes from
\[
  A_\epsilon=A+\epsilon e_0 \quad\text{to}\quad
  B_\epsilon=B+\epsilon e_r\..
\]
It follows the sides of the strips for distances \ts $m_i$ \ts in directions
\ts $STe_i$, \ts crossing each corner along the chord
\[
 \epsilon(e_{i+1}-e_i)\ts=\ts\epsilon Te_i\..
\]
Let \ts $\theta_i$ \ts be the arguments of \ts $STe_i$, \ts chosen so
that \ts $\theta_i=\theta_0+60^\circ i$.  Each chord has direction
\ts $\theta_i+120^\circ-\delta$, \ts between the two adjacent directions.
Thus \ts $C_\epsilon$ \ts turns only to the left.  We keep the direction
of every step of length zero, in particular the initial and terminal
directions \ts $\theta_0,\theta_r$.  The interior angles of
\ts $F_\epsilon$ \ts at \ts $A_\epsilon,B_\epsilon$ \ts are at most
\ts $180^\circ-\delta$ \ts and \ts $\delta$, \ts respectively.
Indeed, the boundary rays back to~$A$ and forward to~$B$ are
\ts $-e_0$ \ts and \ts $-e_r$.  Omitting a first or last step of
length zero can only decrease these angles (see Figure~\ref{fig:fan}).

Each \ts $F_\epsilon$ \ts is a disk.  Indeed, it is locally a disk or
a sector, by the description of the pieces.  A hole would have its
entire boundary in the interior of~$P$, since~$P$ is a disk.  This
boundary would have total turn \ts $-360^\circ$, \ts which is impossible.
Consequently, each completed walk describes one component.  A cycle
without boundary contacts has exactly six corners, as its total turn shows.
A strip alone cannot form a cycle, by~\eqref{eq:mixed}.  A fan with
\ts $r=0$ \ts is possible and describes a strip with two boundary ends.

\smallskip

\subsection{Gluing the triangles}\label{ss:disk}
Glue the abstract copies of the projected $0$-triangles along the
paired sides, using the lattice coordinates to match their endpoints.
Keep only the identifications forced by these gluings.  In particular,
two fans of the same anchored component, each with at least one
corner, give distinct boundary vertices.  A strip between two boundary
edges contributes nothing to the gluing.  The \defn{link} of a vertex records its incident
edges, joining two whenever they bound a triangle corner there.
The links are intervals or six-cycles.  Thus we obtain oriented triangulated
surfaces with a map to the plane that is a translation on each face.
This is the development of~\S\ref{ss:sat}.  We still denote it by~$p$.

\smallskip
\begin{lemma}\label{lem:disk}
For a tiling of~$P$, every surface so obtained is a disk.
\end{lemma}

\begin{proof}
In~$P$, join the center of each $0$-triangle to its side midpoints.
Continue across each strip along its centerline.  Include the lines
in strips between two boundary edges.  The complementary cells of
this graph are the disks \ts $F_\epsilon$ \ts enlarged as follows.
In each mixed tile, enlarge the two pieces to half-tiles.  In each
$0$-triangle, enlarge the corners to the quadrilaterals bounded by
the new lines and the sides.  This preserves all incidences within
a cell, since the pieces meeting across the graph lie over distinct
lattice vertices.

The graph meets \ts $\partial P$ \ts only at leaves.  Its bounded
faces in the plane are precisely the unanchored cells.  Indeed,
a cell meeting a boundary arc can reach the exterior, whereas an
unanchored cell is enclosed by the graph.  Even a contact at a
single vertex gives a boundary arc after enlargement.

Remove the pendant edges ending on~$\partial P$ and discard the
isolated strips joining two boundary points.  This leaves the dual
graph of the glued triangles with the same bounded faces.  Write
\ts $t,e,i$ \ts for the numbers of triangles, paired interior edges
and interior vertices of the surfaces.  They count, respectively,
vertices, edges and bounded faces of the dual graph.  Thus, if there
are~$c$ components, Euler's formula gives
\[
                         t-e+i=c.
\]
The left-hand side is also the sum of the Euler characteristics of the
surfaces, since the boundary edges and vertices cancel.  No component
is closed, as its developed triangles have positive signed areas and
their boundaries would cancel.
Each connected orientable surface with boundary has Euler characteristic
at most one, with equality only for a disk.  All~$c$ components are
therefore disks.

The gluings also give a simplicial complex.  There are no loops,
since every edge develops to a unit segment.  Two distinct edges
with the same endpoints would bound a subdisk.  Its developed
boundary would traverse the same segment twice in opposite
directions, giving zero signed area, whereas every triangle of
the subdisk contributes positive area.
\end{proof}

\smallskip

\subsection{Heights}\label{ss:hive}
Write \ts $[z,w]=\det(z,w)/\sin60^\circ$, \ts so that consecutive
unit directions in~$L$ have bracket one.  Starting with height zero
at the origin, integrate the increments
\[
 \Delta h\ =\ [Te,q]\quad\text{along a $0$-edge of vector $e$},
 \qquad \Delta h\ =\ 0\quad\text{along a $1$-edge}.
\]
They sum to zero around every tile, by \ts $[Te,Te]=0$ \ts on the
mixed tiles.  Thus the heights are well defined in~$P$.  They are
constant on each component over~$v$, since its vertices are joined
by $1$-edges.  On the boundary, the increments are known.  Check that
they sum to zero and that all contacts of each anchored component
have the same height.

Give each vertex of the triangulated disks a height, prescribed as
above on the boundary.  For each triangle~$\tau$, define its translation
coordinate~$q_\tau$ by
\begin{equation}\label{eq:trans}
 h(w)-h(u)\ =\ [Te,q_\tau],\qquad e=p(w)-p(u),
\end{equation}
on its sides~$uw$.  Two equations determine~$q_\tau$, and the third
follows by addition.  Integral heights give \ts $q_\tau\in L$ \ts since
two sides form a lattice basis.  The actual translation is~$S q_\tau$.

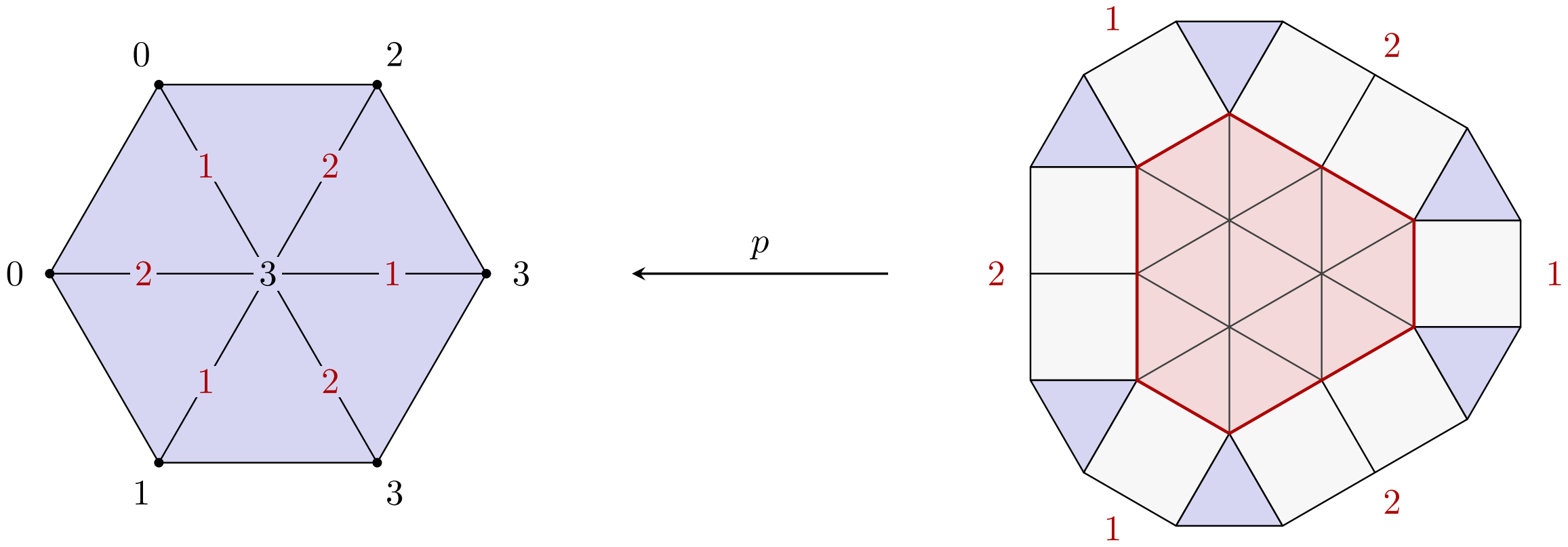
\begin{figure}[htb]
\centering
\begin{tikzpicture}[font=\small,line width=.46pt,line join=round]
\begin{scope}[scale=2.13]
  \draw[fill=darkblue!16] (0:1)--(60:1)--(120:1)--(180:1)--(240:1)--(300:1)--cycle;
  \foreach \figLoopangle/\figLoopheightval/\figLooplengthval in {0/3/1,60/2/2,120/0/1,180/0/2,240/1/1,300/3/2}{
    \draw (0,0)--(\figLoopangle:1);
    \node[text=darkred,fill=darkblue!16,inner sep=1.1pt] at (\figLoopangle:.57) {$\figLooplengthval$};
    \fill (\figLoopangle:1) circle (.62pt);
    \node at (\figLoopangle:1.16) {$\figLoopheightval$};
  }
  \node[fill=darkblue!16,inner sep=1.4pt] at (0,0) {$3$};
\end{scope}
\draw[->,line width=.65pt,>=stealth] (6.05,0)--(3.55,0) node[midway,above] {$p$};
\begin{scope}[shift={(9.38,0)},scale=1.04]
  \coordinate (v0) at (1.732051,-.5);
  \coordinate (v1) at (1.732051,.5);
  \coordinate (v2) at (0,1.5);
  \coordinate (v3) at (-.866025,1);
  \coordinate (v4) at (-.866025,-1);
  \coordinate (v5) at (0,-1.5);
  \coordinate (v6) at (v0);
  \fill[darkred!15] (v0)--(v1)--(v2)--(v3)--(v4)--(v5)--cycle;
  \draw[black!75] (0,1.5)--(0,-1.5) (.866025,1)--(.866025,-1)
     (-.866025,0)--(.866025,1) (-.866025,-1)--(v1)
     (0,-1.5)--(v0) (-.866025,0)--(.866025,-1)
     (-.866025,1)--(v0) (0,1.5)--(v1);
  \foreach \figLoopi/\figLoopj/\figLoopangle/\figLooplengthval in {0/1/0/1,1/2/60/2,2/3/120/1,3/4/180/2,4/5/240/1,5/6/300/2}{
    \draw[fill=black!3] (v\figLoopi)--++(\figLoopangle:1)--++({\figLoopangle+90}:\figLooplengthval)--(v\figLoopj)--cycle;
    \ifnum\figLooplengthval=2
      \draw (v\figLoopi) ++({\figLoopangle+90}:1)--++(\figLoopangle:1);
    \fi
    \draw[fill=darkblue!16] (v\figLoopj)--++(\figLoopangle:1)--++({\figLoopangle+120}:1)--cycle;
    \path (v\figLoopi) ++({\figLoopangle+90}:{.5*\figLooplengthval}) ++(\figLoopangle:1.32)
       node[darkred] {$\figLooplengthval$};
  }
  \draw[line width=.85pt,darkred] (v0)--(v1)--(v2)--(v3)--(v4)--(v5)--cycle;
\end{scope}
\end{tikzpicture}
\caption{A hive on the star of~$v$ and the corresponding tiling.
Black numbers give heights, with $h(v)=3$.  Red numbers give strip
lengths.  For instance, on the upper right ray, the length is
$3+2-3-0=2$.  The entire hexagon of $1$-triangles projects to~$v$.}\label{fig:widths}
\end{figure}

For each paired edge, parallelism in~\eqref{eq:strip} follows from
equality of the two height increments.  At a boundary end, use the
known~$q$ on that edge.  If both ends lie on the boundary, check
\eqref{eq:strip} directly with \ts $m_e>0$.  At an interior edge~$uw$ with
opposite vertices \ts $b,c$, \ts nonnegativity becomes the
rhombus inequality~\eqref{eq:rh}
\begin{equation}\label{eq:hive}
  m_e\ =\ h(u)+h(w)-h(b)-h(c)\ \ge\ 0\..
\end{equation}
Indeed, the affine continuation from the triangle on the right to the opposite
vertex on the left gives \ts $h(u)+h(w)-h(c)$, \ts for~$c$ on the
right.  Using the translation of the left triangle instead subtracts \ts $m_e$, \ts since
\ts $[Td,Te]=-1$ \ts for \ts $d=R_{60^\circ}e$.
Thus nonnegative interior strip lengths correspond precisely to hives.  Figure~\ref{fig:widths} shows all six strip lengths around
an interior vertex.

As \ts $\epsilon$ \ts goes to zero, the arc of a fan becomes the
chain~$C$ with steps \ts $m_i STe_i$ \ts from~$A$ to~$B$.  Its
intermediate vertices are \ts $v+S q_\tau$ \ts for the successive
triangles~$\tau$.  We must still account for the $1$-triangles bounded
by these chains.  This is where the shape of~$P$ enters the inequalities.

\medskip
\section{Boundary inequalities}\label{s:geodesic}

We now determine the boundary constraints needed for reconstruction.
Shortest paths in the original polygon give the bounds on the hive
heights.  A winding number test will ensure that the remaining
triangles can be inserted at the boundary.

\smallskip

\subsection{Replacing a boundary arc by a shortest path}\label{ss:why}
Fix a fan over~$v$, as in~\S\ref{ss:fiber}.  We know the endpoints
\ts $A,B$ \ts of~$C$ before solving for the hive.  Replace~$C$ by
the shortest path~$\pi$ between them in~$P$.  This gives a winding number
test on known curves.  To justify the replacement, we compare the two
paths in each tangent direction.  The comparison will give exactly
the bounds~\eqref{eq:given}, one for each radial edge.

Start with \ts $\epsilon>0$.  Recall that a shortest path in a
simple polygon is unique.  We call it a \defn{geodesic}.
A simple polygonal path is such a geodesic if it is locally shortest,
i.e., every sufficiently short subarc minimizes length.  Indeed,
suppose two such paths with the same endpoints differ.  Take a
component of the first path outside the second.  Its closure and
the intervening subarc of the second bound a simple polygon in~$P$.
When oriented counterclockwise,
this polygon has nonpositive turns except at the two endpoints, since both paths are locally shortest.
The two remaining turns sum to less than~$360^\circ$, a contradiction.

\smallskip
\begin{lemma}\label{lem:bands}
The shortest path \ts $\pi_\epsilon$ \ts in~$P$ from \ts $A_\epsilon$
\ts to \ts $B_\epsilon$ \ts lies in \ts $F_\epsilon$.  Either it equals
\ts $C_\epsilon$, \ts or \ts $C_\epsilon-\pi_\epsilon$ \ts bounds a
positively oriented disk in \ts $F_\epsilon$.  The disks corresponding to different
fans of the same component have disjoint interiors.
\end{lemma}

\begin{proof}
A shortest path in \ts $F_\epsilon$ \ts is locally shortest in~$P$.
Indeed, at a bend, the angle of~$F_\epsilon$ must exceed~$180^\circ$.
This is possible only on the inherited polygon boundary, where the
two regions agree locally.  Thus the path is~$\pi_\epsilon$.

An interior contact with~$C_\epsilon$ forces coincidence along a
straight part, since this arc lies in the interior of~$P$ except at
its ends.  The geodesic can neither leave that part nor continue
through a strictly convex corner there.  This proves the assertion
about the disk, which we call the \defn{band}.  Each bend of the
forward path~$\pi_\epsilon$ is a left turn, since a right turn could
be shortened inside the band.

The shortest path for another fan of this component cannot cross the outer arc
or pass through either endpoint, by the same argument and the two
strict angle bounds at the ends.  An excursion into the open band
would therefore start and finish on~$\pi_\epsilon$, contrary to
uniqueness of shortest subpaths.  The outer arcs lie on
\ts $\partial F_\epsilon$, \ts so no band can contain another.
This proves the last assertion, allowing common shortest subpaths.
\end{proof}

\smallskip

\subsection{Following the turns}\label{ss:turns}
A direction may recur in a long fan.  We therefore measure angles as
real numbers, adding each turn to the preceding angle.  Write \ts $\operatorname{turn}$ \ts for
the sum of the signed turns at interior vertices of a path.  Let
\ts $\alpha,\beta$ \ts be the first and last directions of
\ts $\pi_\epsilon$.  Choose the initial gap \ts $\alpha-\theta_0$
\ts in \ts $[0,180^\circ-\delta]$, \ts and the final gap
\ts $\theta_r-\beta$ \ts in \ts $[0,\delta]$, \ts using the two endpoint
sectors.  These choices give
\begin{equation}\label{eq:turn}
 \theta_r-\theta_0
 \ =\ (\alpha-\theta_0)+\operatorname{turn}(\pi_\epsilon)
       +(\theta_r-\beta).
\end{equation}
Indeed, if the first and last actual tangents of~$C_\epsilon$ are
\ts $c,d$, \ts the total turn of the band gives
\ts $d-c=(\alpha-c)+\operatorname{turn}(\pi_\epsilon)+(d-\beta)$.
Add the omitted angles at both ends.  The formula also holds when the
arcs coincide.  Thus we can give both chains the same initial and
terminal directions, counting the additional turns at the endpoints.

For either chain~$J$ and \ts $\theta_0\le\theta\le\theta_r$, \ts let
\[
 t_\theta=(\cos\theta,\sin\theta), \qquad
 \ell_\theta(z)=-[t_\theta,z-v],\qquad b_J(\theta)=\ell_\theta(x),
\]
where~$x$ is a point of~$J$ at the specified occurrence of the
tangent angle~$\theta$.  At a turn, use the
vertex for every intervening angle.  Along a segment, the value is
constant.  This is a local support value.  If~$y$ is a point at angle
\ts $\eta$ \ts on~$J$, then
\begin{equation}\label{eq:local}
   b_J(\theta)\ \ge\ \ell_\theta(y)
   \qquad\text{for}\quad |\eta-\theta|\le 180^\circ.
\end{equation}
Indeed, the determinants of~$t_\theta$ with the intervening steps
all have the same weak sign, according to the order of the angles.

\smallskip
\begin{lemma}\label{lem:support}
For all \ts $\theta_0\le\theta\le\theta_r$, \ts we have
\ts $b_{C_\epsilon}(\theta)\ge b_{\pi_\epsilon}(\theta)$.
\end{lemma}

\begin{figure}[htb]
\centering
\begin{tikzpicture}[font=\small,line join=round,line cap=round,>=stealth]
\begin{scope}[scale=1.18]
  \coordinate (a) at (0,0);
  \coordinate (b) at (5.077942,3.599102);
  \coordinate (x) at (3.5,.956025);
  \coordinate (y) at (4.360809,0);
  \fill[black!4] (a)--(5,0)--++(30:.09)--++(60:2)--++(90:.09)--(b)--(x)--cycle;
  \fill[darkblue!10] (a)--(y)--(x)--cycle;
  \draw[darkblue,line width=1.05pt] (a)--(5,0)--++(30:.09)--++(60:2)
       node[midway,right=2pt] {$C_{\epsilon}$}--++(90:.09)--(b);
  \draw[darkgreen,line width=1.05pt] (a)--(x) node[pos=.59,above=2pt] {$\pi_{\epsilon}$}--(b);
  \draw[darkred,densely dashed] (x) ++(222:.72) node[below left,inner sep=1pt] {$t_\theta$}--++(42:1.44);
  \draw[darkred,line width=.85pt] (x)--(y);
  \draw[darkred,->,line width=.9pt] (x)--++(-48:.97);
  \draw[darkred] (x) ++(42:.16)--++(-48:.16)--++(222:.16);
  \fill (x) circle (1.25pt) node[above left,inner sep=2pt] {$x$};
  \fill (y) circle (1.25pt) node[below] {$y$};
  \fill (a) circle (1.25pt) node[left] {$A_\epsilon$};
  \fill (b) circle (1.25pt) node[above] {$B_\epsilon$};
\end{scope}
\begin{scope}[shift={(10.78,3.45)},scale=1.05]
  \coordinate (xx) at (0,0);
  \coordinate (yy) at (-48:3.3);
  \draw[darkblue,line width=.95pt,->] (yy) ++(180:3.74)--++(0:2.52);
  \draw[darkblue,line width=.95pt] (yy) ++(180:1.22)--(yy);
  \draw[darkblue,densely dashed] (yy)--++(0:1.5) node[right] {$t_{\theta'}$};
  \draw[darkred,line width=.9pt] (yy)--(xx);
  \draw[darkred,line width=.9pt,->] (yy)--++(132:1.84);
  \draw[darkred,densely dashed] (xx)--++(132:1.24);
  \draw[darkgreen,line width=.95pt,->] (xx)--++(195.278:2.16) node[below] {$-t_\gamma$};
  \draw[darkred,densely dashed] (xx)--++(42:1.21) node[right] {$t_\theta$};
  \draw[darkred] (xx) ++(42:.22)--++(-48:.22)--++(222:.22);
  \draw[->,line width=.55pt] (yy) ++(0:.71) arc (0:132:.71);
  \path (yy) ++(66:1.01) node {$\kappa$};
  \draw[->,line width=.55pt] (xx) ++(132:.73) arc (132:195.278:.73);
  \path (xx) ++(164:1.06) node {$\tau$};
  \fill (xx) circle (1.55pt) node[above=1.2pt] {$x$};
  \fill (yy) circle (1.55pt) node[below] {$y$};
\end{scope}
\end{tikzpicture}
\caption{The right normal at $x$ meets the outer arc at~$y$.
Following the darker triangle counterclockwise, we traverse the
chord from $y$ to~$x$.  The turns at $y$ and $x$ are $\kappa$
and $\tau=\gamma+90^\circ-\theta$, respectively.}\label{fig:support}
\end{figure}
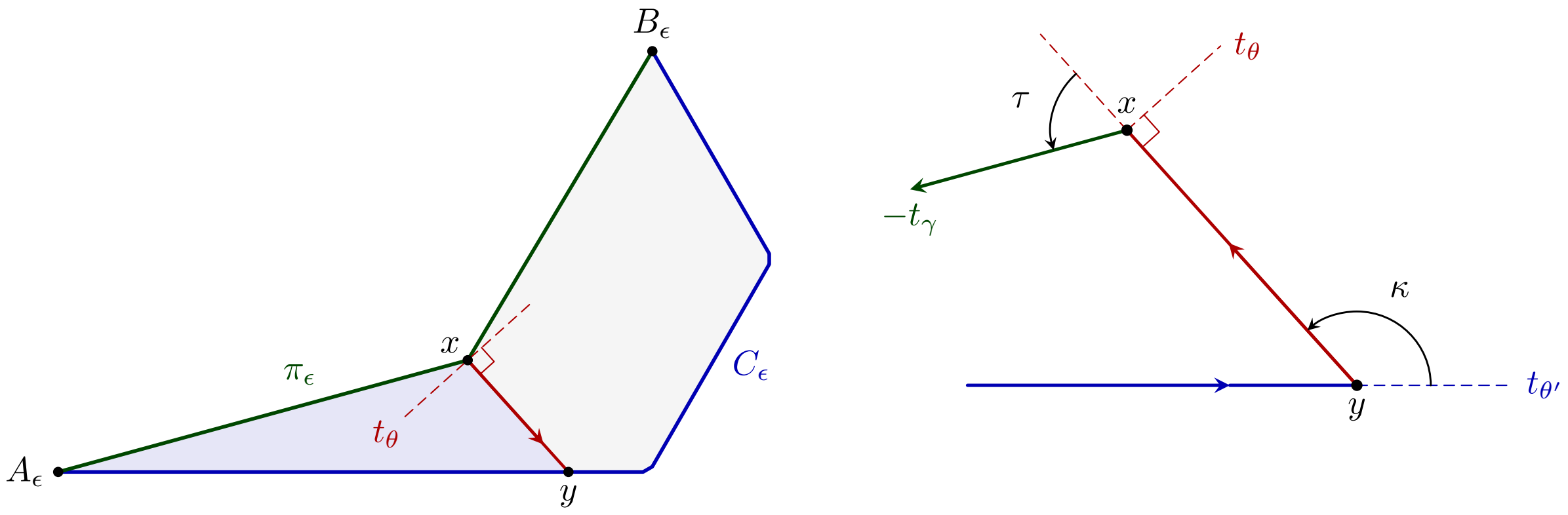

\begin{proof}
If the chains coincide, the result is immediate.
For the additional angles at the ends of~$\pi_\epsilon$, use
\eqref{eq:local} on~$C_\epsilon$ at the common endpoint.  For any remaining
angle~$\theta$ on~$\pi_\epsilon$, take
a point~$x$ at that angle, choosing an interior point of a segment if possible.  Draw the right normal
of angle \ts $\theta-90^\circ$ \ts from~$x$.  It starts inside the
band, even at a bend with incoming and outgoing directions
\ts $\gamma\le\lambda$.  Indeed, its direction lies strictly between
\ts $\gamma-180^\circ$ \ts and~$\lambda$.
It cannot next meet~$\pi_\epsilon$, by uniqueness of the shortest
path to that point.  Its first exit~$y$ is therefore on~$C_\epsilon$.

To locate the exit on~$C_\epsilon$, we must account for all full turns.
Assume first that~$y$ is inside a segment of direction~$\theta'$.
Follow~$C_\epsilon$ up to~$y$, the chord from~$y$ to~$x$, and the
geodesic back to~$A_\epsilon$ (see Figure~\ref{fig:support}).
This simple polygon has total turn
\[
 (\theta'-c)+\kappa+(\gamma+90^\circ-\theta)
   -(\gamma-\alpha)+180^\circ-(\alpha-c)\ =\ 360^\circ,
\]
where~$\kappa$ is the turn at~$y$.  Hence
\ts $\theta'-\theta=90^\circ-\kappa$ \ts lies in
\ts $[-90^\circ,90^\circ]$.  This holds for the actual angles,
including all full turns.  For an exit at a vertex, rotate the ray through a small
angle~$\xi$, replace~$\theta$ in the turn formula by~$\theta+\xi$,
and take a limit along a fixed exit segment.  In either case~\eqref{eq:local}
gives
\[
 b_{C_\epsilon}(\theta)\ \ge\ \ell_\theta(y)
     \ \ge\ \ell_\theta(x)\ =\ b_{\pi_\epsilon}(\theta),
\]
since motion to the right increases the functional.
\end{proof}

\smallskip

\subsection{The limiting inequalities}\label{ss:limits}
Compute the shortest path~$\pi$ from~$A$ to~$B$ in~$P$.  We explain
how to use it without introducing infinitesimals into the algorithm.
The bends of~$\pi_\epsilon$ are distinct polygon vertices.  On a
subsequence with a fixed list of bends, the limiting path is~$\pi$,
since moving the two endpoints changes the distance by at most
\ts $2\epsilon$.  Each bend~$z$ of~$\pi$ belongs to the fiber over~$v$
by continuity, so we check \ts $p(z)=v$ \ts on the given boundary.

When \ts $A\ne B$, \ts only the first and last segments can disappear.
At each end, at most one turn of less than~$180^\circ$ can be added
to the end gap.  Thus the two limiting gaps are strictly less than
a full turn.  Use their representatives in \ts $[0,360^\circ)$ \ts
and check that the turns are to the left and that~\eqref{eq:turn}
holds for~$\pi$ with these gaps.  This determines the same angles
on every subsequence, including the angles of any straight portions
left by vanishing turns.  When \ts $A=B$, \ts use the point~$A$
throughout the interval.  In particular, the support values at each
fixed angle converge.  On a limiting segment, all choices of the
point give the same value.

Write \ts $u$ \ts for the vertex of the abstract disk over~$v$
and \ts $u_i$ \ts for its neighbor on ray~$e_i$.  For \ts $r\ge 1$
\ts define
\begin{equation}\label{eq:x}
 x_i\ts=\ts h(u)-h(u_i), \qquad
 a_i\ts=\ts b_\pi(\theta_i),\qquad 0\le i\le r\..
\end{equation}
Use a bend or endpoint~$z$ at the specified angle.  Then
\[
  a_i\ =\ -[Te_i,S^{-1}(z-v)]\ \in\ \zz\..
\]
The neighboring support values dominate the respective functionals
at the same point~$z$, by~\eqref{eq:local}.  Since
\ts $t_{\theta_{i-1}}+t_{\theta_{i+1}}=t_{\theta_i}$, \ts we obtain
\[
 a_{i-1}+a_{i+1}\ \ge\ \ell_{\theta_{i-1}}(z)+\ell_{\theta_{i+1}}(z)
                 \ =\ a_i\qquad (0<i<r).
\]
This is the compatibility condition~\eqref{eq:admiss}.
By~\eqref{eq:trans}, the support value of~$C$ at~$\theta_i$ equals~$x_i$.
The corresponding segment on~$C_\epsilon$ is displaced by
\ts $\epsilon e_i$, \ts even for a strip of length zero.
Lemma~\ref{lem:support} therefore gives \ts $x_i\ge a_i$, \ts
as required in~\eqref{eq:given}.

Conversely, these bounds ensure that the boundary strips have
nonnegative lengths.  For \ts $r\ge1$ \ts evaluate the support
functionals at the first and last corners of~$C$.  Since successive
unit directions have bracket one,
\[
 m_0=x_1-\ell_{\theta_1}(A)\ge a_1-\ell_{\theta_1}(A)\ge0,\qquad
 m_r=x_{r-1}-\ell_{\theta_{r-1}}(B)\ge0,
\]
by~\eqref{eq:local} on~$\pi$.  For \ts $r=0$ \ts check directly
that the prescribed strip side agrees with~$\pi$.

\smallskip

\subsection{The winding test}\label{ss:winding}
The \defn{winding number} of an oriented closed walk about a point
off the walk is the total change of argument divided by~$360^\circ$.
In each anchored component, concatenate the paths~$\pi$ with the
prescribed $1$-edge runs in the order in which they occur on the boundary.  Require the resulting
closed walk to have nonnegative winding number at every point off
its edges.  This condition is necessary.  For \ts $\epsilon>0$, \ts
replacing all the arcs~$C_\epsilon$ by~$\pi_\epsilon$ subtracts the
disjoint open bands of Lemma~\ref{lem:bands} from the disk~$F_\epsilon$.
Take the limit at points off the limiting edges and collapsed endpoints.
The winding number is constant in each open face, so this suffices.

\smallskip
\begin{lemma}\label{lem:wind}
Suppose the winding test holds and the hive satisfies~\eqref{eq:given}.
Then the winding number remains nonnegative when we replace
the paths~$\pi$ by the chains~$C$.
\end{lemma}

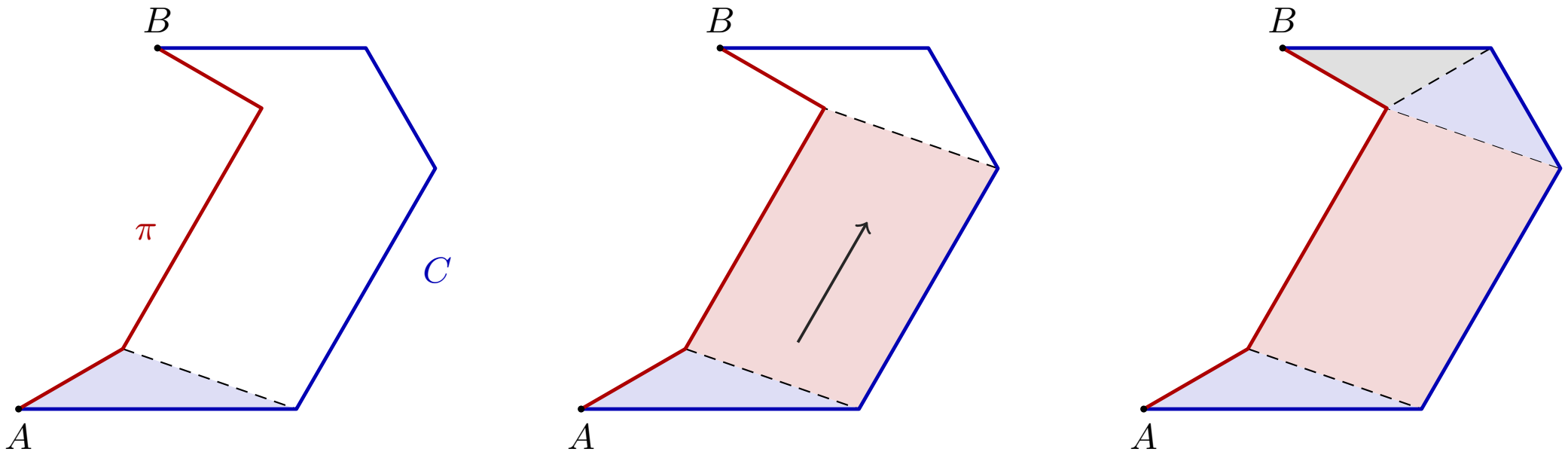
\begin{figure}[htb]
\centering
\begin{tikzpicture}[scale=.61,line join=round,font=\footnotesize]
 \foreach \figLoopdx/\figLoopstage in {0/0,8.1/1,16.2/2}{
 \begin{scope}[shift={(\figLoopdx,0)}]
 \coordinate (A) at (0,0);
 \coordinate (H) at (4,0);
 \coordinate (J) at (6,3.4641);
 \coordinate (K) at (5,5.19615);
 \coordinate (B) at (2,5.19615);
 \coordinate (L) at (1.5,.866025);
 \coordinate (M) at (3.5,4.330125);
 \fill[darkblue!13] (A)--(H)--(L)--cycle;
 \ifnum\figLoopstage>0
  \fill[darkred!15] (H)--(J)--(M)--(L)--cycle;
  \draw[densely dashed] (J)--(M);
 \fi
 \ifnum\figLoopstage>1
  \fill[darkblue!13] (J)--(K)--(M)--cycle;
  \fill[black!12] (K)--(B)--(M)--cycle;
  \draw[densely dashed] (K)--(M);
 \fi
 \draw[densely dashed] (L)--(H);
 \draw[darkblue,line width=.9pt] (A)--(H)--(J)--(K)--(B);
 \draw[darkred,line width=.9pt] (A)--(L)--(M)--(B);
 \fill (A) circle (1.4pt) node[below] {$A$};
 \fill (B) circle (1.4pt) node[above] {$B$};
 \ifnum\figLoopstage=0
  \node[darkblue,right] at (5.6,2) {$C$};
  \node[darkred,left] at (2.22,2.55) {$\pi$};
 \fi
 \ifnum\figLoopstage=1
  \draw[->,black!85,line width=.7pt] (3.12,.96)--(4.12,2.69205);
 \fi
 \end{scope}}
\end{tikzpicture}
\caption{Sweeping the two chains in tangent order.  At first, only
$C$ moves.  Next, $\pi$ reaches the first bend.  The parallel steps
at $60^\circ$ give the shaded trapezoid in the middle panel.
At right, all joining segments cancel in pairs.}\label{fig:sweep}
\end{figure}

\begin{proof}
Between two consecutive directions \ts $\theta_i,\theta_{i+1}$,
\ts express \ts $t_\theta$ \ts as a nonnegative linear combination
of the two unit vectors.  On~$C$, both functionals can be evaluated at
the common vertex.  Hence~$b_C(\theta)$ is the same combination
of \ts $x_i,x_{i+1}$.  By~\eqref{eq:local}, \ts $b_\pi(\theta)$ \ts
is at most the same combination of \ts $a_i,a_{i+1}$.  Thus
\ts $b_C(\theta)\ge b_\pi(\theta)$ \ts throughout.

Traverse both chains in order of increasing angle.  At each segment
direction, advance on the two parallel segments, keeping a point fixed
if its chain has no segment there.  Join the starting points and
the ending points.  The resulting trapezoid, possibly a triangle,
has nonnegative orientation when we traverse the segment of~$C$ forward and that
of~$\pi$ backward, by the support comparison.  A collinear
trapezoid contributes zero.  The joining segments cancel consecutively,
as in Figure~\ref{fig:sweep}.  Thus \ts $C-\pi$ \ts has nonnegative winding number.  This argument allows
self-intersections and arbitrarily many turns.
\end{proof}

\medskip
\section{Proof of the generalized saturation theorem}\label{s:saturation}

We follow the proof of Knutson and Tao \cite[Thms.~2 and~3]{KT99}
in the hive formulation of Buch~\cite[Props.~1 and~2]{Buc00}.
For regular boundary data, they first reduce the regions of linearity
of a maximizing hive to unit triangles and rhombi.  They then obtain
a forest from which one recovers the hive.

We allow regions of arbitrary size.  We decompose each into a
Minkowski sum of unit triangles and segments and construct a graph
on the summands.  A cycle gives two feasible changes of the hive.
Their sum is nonnegative, which suffices to prove
Lemma~\ref{lem:forest}.

\smallskip

\subsection{Choosing a hive}\label{ss:strict}
Write~$p$ for the development of~$D$.  Fix feasible real data~$(\bb,\ba)$.
We first assume that
\begin{equation}\label{eq:strict}
              a_{i-1}+a_{i+1}>a_i\qquad (0<i<r)
\end{equation}
at every boundary vertex.  Fix an order of the interior vertices
and let~$h$ be the lexicographically largest feasible hive.

Such a hive exists even without~\eqref{eq:strict}.  Through any interior vertex, follow a line of
grid edges in both directions.  It reaches the boundary at both ends,
since the image advances strictly along a straight line in the development.  The heights on this
line form a concave sequence.  The two end heights bound it below by
interpolation, and~\eqref{eq:given} bounds the first increment above.
Thus the feasible set is compact, with uniform bounds for bounded data.

Call the slack in~\eqref{eq:rh} the \defn{width} of the edge.
At a boundary vertex~$u$, write \ts $x_i=h(u)-h(u_i)$.
The width on an interior ray is
\[
              m_i=x_{i-1}+x_{i+1}-x_i.
\]
If \ts $x_i=a_i$, \ts then \ts $m_i>0$ \ts by~\eqref{eq:strict}.
Also, two consecutive interior rays cannot both have width zero.
Indeed, adding consecutive inequalities in~\eqref{eq:strict} gives
\begin{equation}\label{eq:two}
 m_i+m_{i+1}=x_{i-1}+x_{i+2}\ \ge\ a_{i-1}+a_{i+2}>0.
\end{equation}

\smallskip

\subsection{Flatspaces}\label{ss:flat}
Glue triangles only across edges of width zero.  As before, keep
corners separate unless the gluings identify them.  Following~\cite{Buc00},
call each connected piece a \defn{flatspace}.  The affine gradient
of~$h$ is constant on it.

\smallskip
\begin{lemma}\label{lem:flat}
Each flatspace develops bijectively onto a convex lattice polygon.
Every maximal side is a single boundary edge or is matched to a whole
maximal side of a neighboring flatspace.
\end{lemma}

\begin{proof}
At a boundary vertex of the disk, a flatspace contains at most two consecutive
triangles by~\eqref{eq:two}.  At an interior vertex, using the same
notation cyclically modulo six, we have
\[
 m_i+m_{i+1}=x_{i-1}+x_{i+2}=m_{i+3}+m_{i+4}.
\]
If three consecutive triangles belong to the same flat sector, then
\ts $m_i=m_{i+1}=0$ \ts for the two intervening rays.  The identity
gives \ts $m_{i+3}=m_{i+4}=0$ \ts as well, and shifting the indices
by one gives \ts $m_{i+2}=m_{i+5}$.  Hence either all six triangles
form a single flat sector or two straight angles meet along a common side.

The development is therefore locally an isometry onto a convex set,
also at the boundary of a flatspace.  Any two points of this compact
connected polygonal surface can be joined by an intrinsic shortest
path.  Its image is locally straight by convexity, hence a straight
segment of the same length.  This proves injectivity of the development and convexity
of the image.

An intermediate vertex of a side cannot be on the disk boundary.
At every such vertex, the opposite side continues straight, as proved
above.  Applying this to the other flatspace shows that neither side
is longer than its partner.
\end{proof}

\smallskip
\subsection{The graph of the summands}\label{ss:cycle}
Call a maximal side of a flatspace \defn{fixed} if it is on the disk
boundary or contains an edge where~\eqref{eq:given} is tight.
Every such tight edge lies on a side, since an interior ray with
a tight bound has positive width.  The \defn{slope} along an oriented
side is the increment of~$h$ per unit step.  On a fixed side, this
is a difference of two boundary heights or a signed bound~$a_i$.

Recall that the \defn{Minkowski sum} of two sets consists of all
sums of a point of one set and a point of the other.
Every flatspace~$F$ is, up to a lattice translation, a Minkowski sum
of unit segments and unit triangles.  To see this, pair off opposite
unit steps on its boundary in each of the three grid directions.
Each pair gives a segment.  The remaining steps sum to zero and
contain no opposite pair.  Hence they consist of equal numbers of
steps in three alternate directions, giving the unit triangles.
This proves the decomposition, since edge lengths in each direction
add under Minkowski addition.  Count a segment as having two sides,
one in each orientation.

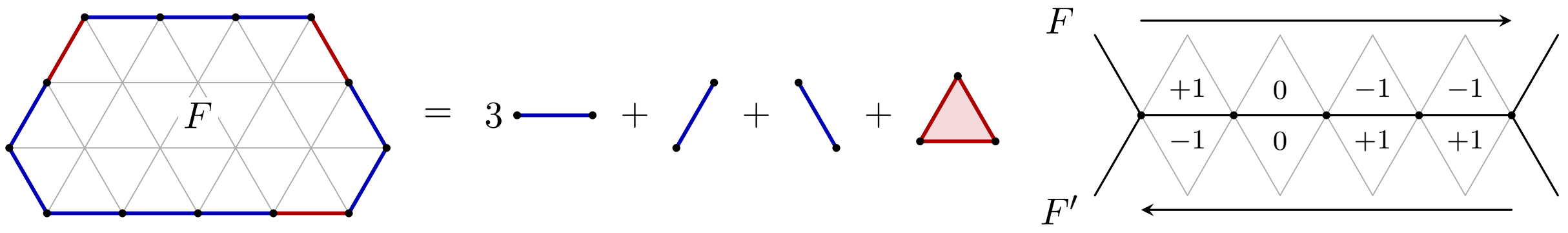
\begin{figure}[htb]
\centering
\begin{tikzpicture}[x=22pt,y=19.05256pt,line cap=round,line join=round,
  gridline/.style={draw=black!33,line width=.35pt},
  paired/.style={draw=darkblue,line width=1.1pt},
  single/.style={draw=darkred,line width=1.1pt}]
  \draw[gridline] (-.5,1)--(4.5,1) (0,2)--(4,2);
  \foreach \figLoopj in {0,1,2}
    \draw[gridline] (\figLoopj,0)--++(1.5,3) ({4-\figLoopj},0)--++(-1.5,3);
  \draw[gridline] (3,0)--(4,2) (1,0)--(0,2);
  \draw[paired] (0,0)--(3,0) (4,0)--(4.5,1)--(4,2)
                (3.5,3)--(.5,3) (0,2)--(-.5,1)--(0,0);
  \draw[single] (3,0)--(4,0) (4,2)--(3.5,3) (.5,3)--(0,2);
  \foreach \figLoopa in {0,...,4} \fill (\figLoopa,0) circle (1.15pt);
  \foreach \figLoopa in {.5,1.5,2.5,3.5} \fill (\figLoopa,3) circle (1.15pt);
  \foreach \figLoopa/\figLoopb in {-.5/1,4.5/1,0/2,4/2} \fill (\figLoopa,\figLoopb) circle (1.15pt);
  \node[fill=white,inner sep=1.5pt] at (2,1.5) {$F$};
  \node at (5.18,1.50) {$=$};
  \node at (5.92,1.50) {$3$};
  \draw[paired] (6.23,1.5)--(7.23,1.5);
  \node at (7.79,1.5) {$+$};
  \draw[paired] (8.34,1)--(8.84,2);
  \node at (9.40,1.5) {$+$};
  \draw[paired] (9.96,2)--(10.46,1);
  \node at (11.02,1.5) {$+$};
  \draw[single,fill=darkred!15] (11.57,1.10)--(12.57,1.10)--(12.07,2.10)--cycle;
  \foreach \figLoopa/\figLoopb in {6.23/1.5,7.23/1.5,8.34/1,8.84/2,9.96/2,10.46/1,
                      11.57/1.10,12.57/1.10,12.07/2.10}
    \fill (\figLoopa,\figLoopb) circle (1.15pt);
  \begin{scope}[shift={(14.50,1.5)},x=27pt,y=23.38268pt]
   \foreach \figLoopj in {0,...,4}
     \draw[gridline] ({\figLoopj-.5},1)--(\figLoopj,0)--({\figLoopj+.5},1)
                    ({\figLoopj-.5},-1)--(\figLoopj,0)--({\figLoopj+.5},-1);
   \draw[semithick] (-.5,1)--(0,0)--(-.5,-1)
              (4.5,1)--(4,0)--(4.5,-1) (0,0)--(4,0);
   \foreach \figLoopj in {0,...,4} \fill (\figLoopj,0) circle (1.15pt);
   \foreach \figLoopj/\figLoopu/\figLoopv in {.5/+1/-1,1.5/0/0,2.5/-1/+1,3.5/-1/+1} {
     \node[font=\scriptsize] at (\figLoopj,.32) {$\figLoopu$};
     \node[font=\scriptsize] at (\figLoopj,-.32) {$\figLoopv$};}
   \draw[->,>=stealth,semithick] (0,1.18)--(4,1.18);
   \draw[->,>=stealth,semithick] (4,-1.18)--(0,-1.18);
   \node at (-.88,1.18) {$F$};
   \node at (-.88,-1.18) {$F'$};
  \end{scope}
\end{tikzpicture}
\caption{A Minkowski decomposition of $F$.  Pairing opposite blue
edges leaves the red edges of a unit triangle.  At right, the sorted
increments on the common side of $F$ and $F'$ agree after reversal
and negation.}
\label{fig:flat}
\end{figure}
\begin{figure}[htb]
\centering
\begin{tikzpicture}[font=\small,line cap=round,line join=round,>=stealth]
\begin{scope}[scale=1.26]
 \coordinate (A) at (0,0);
 \coordinate (B) at (1,0);
 \coordinate (C) at (1.5,.866025);
 \coordinate (D) at (.5,.866025);
 \coordinate (E) at (.5,-.866025);
 \coordinate (F) at (1,1.73205);
 \draw[fill=darkblue!10] (E)--(B)--(A)--cycle;
 \draw[fill=darkblue!10] (D)--(C)--(F)--cycle;
 \draw[fill=darkred!9] (A)--(B)--(C)--(D)--cycle;
 \draw[gray,densely dashed] (D)--(B);
 \draw[darkblue,line width=1.1pt] (A)--(B) (D)--(C);
 \node at (.5,-.29) {$T_1$};
 \node at (1,1.155) {$T_2$};
 \node[left] at (A) {$0$};
 \node[right] at (B) {$2$};
 \node[right] at (C) {$3$};
 \node[left] at (D) {$1$};
 \node[below] at (E) {$-3$};
 \node[above] at (F) {$0$};
\end{scope}
\begin{scope}[shift={(3.8,.56)}]
 \draw[darkred,very thick] (-.5,.5)--(.5,.5) node[right,black] {$I$};
 \draw[darkred,very thick] (-.25,-.95)--(.25,-.084) node[right,black] {$J$};
 \node at (0,.02) {$+$};
\end{scope}
\begin{scope}[shift={(6.8,.56)},every node/.style={inner sep=1.6pt}]
 \draw[darkblue,thick] (0,0)--(4.5,0);
 \draw[black!75] (0,0)--(-.7,.7) node[above] {$-3$}
                  (0,0)--(-.7,-.7) node[below] {$5$}
                  (4.5,0)--(5.2,.7) node[above] {$1$}
                  (4.5,0)--(5.2,-.7) node[below] {$-3$}
                  (2.25,-1.2)--(1.15,-1.2) node[left] {$-1$}
                  (2.25,-1.2)--(3.35,-1.2) node[right] {$1$};
 \foreach \figLoopx/\figLoopy/\figLoopn in {0/0/T_1,4.5/0/T_2,2.25/0/I,2.25/-1.2/J}{
  \node[draw,circle,fill=white,minimum size=17pt] at (\figLoopx,\figLoopy) {$\figLoopn$};}
 \node[above] at (.55,0) {$-2$};
 \node[above] at (1.7,0) {$2$};
 \node[above] at (2.8,0) {$-2$};
 \node[above] at (3.95,0) {$2$};
 \draw[darkred,thick,dashed] (3.38,-.48)--(3.38,.72);
\end{scope}
\end{tikzpicture}
\caption{A hive with three flatspaces.  The rhombus is the sum of
the segments $I,J$.  In the forest at right, the blue edges join
matched sides.  The labels at left give heights, and those at right give oriented slopes.
On the left of
the dashed cut in the tree $T_1,I,T_2$, the two unmatched slopes
give $-2=-(-3+5)$ at the cut.}\label{fig:forest}
\end{figure}
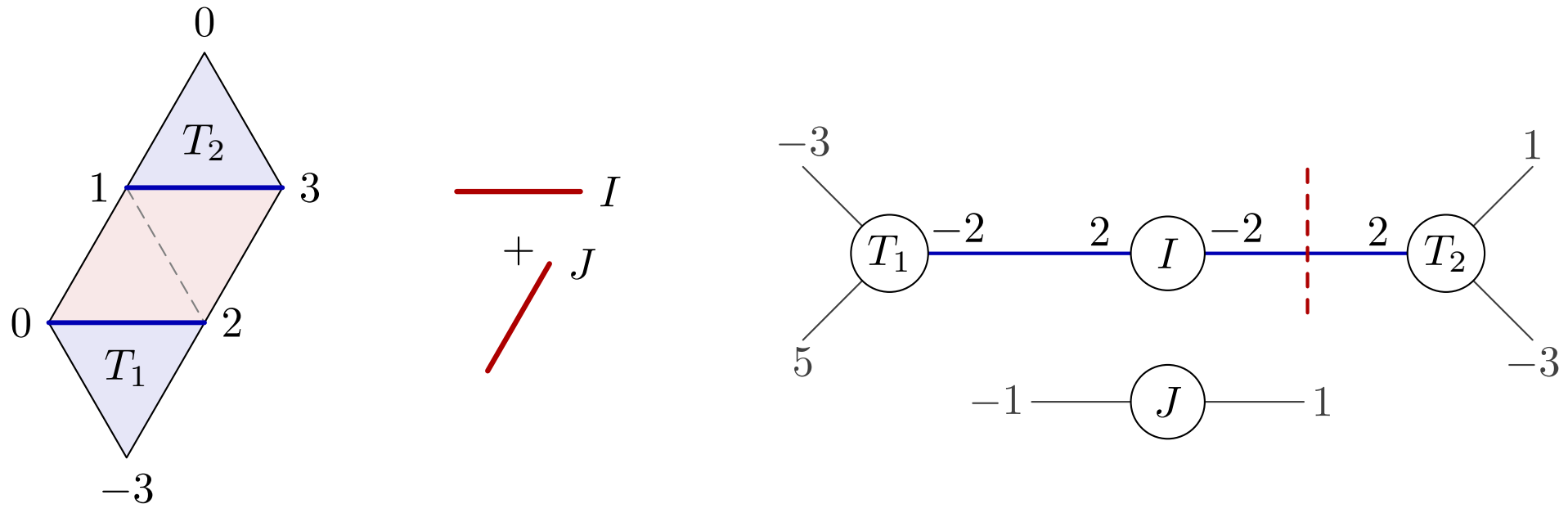

Orient the sides of each polygon counterclockwise.  A side of
length~$k$ receives one unit side from each of~$k$ summands.
On each common side that is not fixed, match these unit sides in
any order with the oppositely oriented ones from the other flatspace.
Let~$G$ be the multigraph with one vertex for each summand and one
edge for each matched pair (see Figure~\ref{fig:forest}).

\smallskip

\subsection{The forest lemma}\label{ss:deform}
We show that cycles in the graph of summands would allow a
deformation contradicting the choice of the maximizing hive.

\smallskip
\begin{lemma}\label{lem:forest}
For every choice of the matchings, the graph~$G$ is a forest.
\end{lemma}

\begin{proof}
Suppose~$G$ contains a simple cycle, possibly of length two.
Orient it.  On each visited summand, prescribe the increment~$1$ along
the side where the cycle enters and~$-1$ along the side where it
leaves.  Prescribe zero elsewhere.  The increments sum to zero on
each segment or triangle and hence determine an affine function~$f_j$
on each summand~$F_j$ up to a constant.

For \ts $F=F_1+\cdots+F_k$, \ts absorbing the translation into one
summand, define
\[
 f_F(x)=\max\Big\{\sum_{j=1}^k f_j(x_j)\ :\
                     x_j\in F_j,\ \sum_{j=1}^k x_j=x\Big\}.
\]
The graph of~$f_F$ is the upper surface of the Minkowski sum of
the graphs of the~$f_j$.  Thus~$f_F$ is concave.  Each upper face
projects to a sum of faces of the summands, hence to a lattice
polygon with grid directions.  It follows that~$f_F$ is affine on
each elementary triangle.

Along a side of~$F$, the unit increments occur in weakly decreasing order,
since the maximum uses the largest slope first.  On a common side,
the two lists before sorting are negatives of one another up to
permutation.  Sorting reverses the order under negation, so the
increments agree on every common unit edge when read in the same
direction (see Figure~\ref{fig:flat}).

The resulting increments sum to zero around every elementary
triangle.  Since~$D$ is
a disk, they integrate to a function~$f$.  All increments on fixed
sides vanish, so we can normalize~$f$ to vanish on the boundary.  Then
\ts $h+tf$ \ts is feasible for all sufficiently small~$t>0$.
Indeed, the tight boundary bounds are preserved, concavity within
each flatspace preserves the tight rhombus inequalities, and all
strict inequalities persist by continuity.

Reverse the cycle to obtain~$g$ in the same way.  On each maximal
side, the total increment of~$f+g$ is zero.  Since the sides form a
connected graph meeting the boundary, \ts $f+g=0$ \ts at every
corner.  By concavity on each flatspace, \ts $f+g\ge0$ \ts everywhere.
Yet both changes are nonzero, since sorting retains every nonzero
entry on a visited side.  By maximality, the first nonzero entry of
each change is negative.  At the first vertex where either change
is nonzero, this contradicts \ts $f+g\ge0$.
\end{proof}

When the flatspaces are unit triangles and rhombi, each point of a
flatspace has a unique decomposition into points of its summands.
Thus \ts $g=-f$, \ts recovering the two-sided deformation
of~\cite[Lemma~1]{Buc00}.  In general, reversing the cycle replaces
the maximum by the negative of the minimum over all decompositions.
This explains why we used only \ts $f+g\ge 0$.

\smallskip

\subsection{Recovering the heights}\label{ss:perturb}
We finish the proof by expressing the slopes in terms of the fixed
data on the trees of~$G$.

\smallskip
\begin{proof}[Proof of Theorem~\ref{thm:saturation}]
Give each unit side of a summand the slope of the corresponding
side of its flatspace.  These slopes sum to zero on each summand,
since~$h$ is affine on the flatspace.  Matched slopes have opposite
signs.  By Lemma~\ref{lem:forest}, cutting any edge of~$G$ separates
its tree into two components.  Add the slope equations over either
component.  The internal pairs cancel, so the slope at the cut is
minus the sum of the unmatched slopes on that side of the cut
(see Figure~\ref{fig:forest}).  Each unmatched slope is known from
the boundary data.

Two nonparallel unit grid vectors form a lattice basis.  Hence the
side slopes of each flatspace determine every unit increment in it
by addition or subtraction.  Following paths from the boundary gives
\[
                         h=M(\bb,\ba)
\]
for an integer matrix~$M$.  Fix the paths once and for all.
Only finitely many matrices occur, since there are finitely many
subdivisions into flatspaces, choices of tight bounds and matchings.

We now remove~\eqref{eq:strict}.  First observe that the maximizing
hive depends continuously on the feasible data.  Indeed, for a
convergent sequence of data, the maximizers are bounded by
\S\ref{ss:strict}.  Every subsequential limit~$h_0$ is feasible.
If a larger hive~$h_1$ were feasible for the limiting data, the
direction~$h_1-h_0$ would vanish on the boundary and
could only increase the slacks of inequalities tight at~$h_0$.  All other inequalities are strict
near~$h_0$.  Thus adding a small positive multiple of this direction
would give a lexicographically larger hive for the nearby data, a contradiction.

Choose a lattice origin.  The hive \ts $h^*(u)=-|p(u)|^2$ \ts has
width one on every interior edge.  For its boundary heights~$\bb^*$
and bounds~$\ba^*$ given by \ts $a_i^*=h^*(u)-h^*(u_i)$ \ts we have
\ts $a_{i-1}^*+a_{i+1}^*-a_i^*=1$.  Hence
\ts $(\bb,\ba)+\epsilon(\bb^*,\ba^*)$ \ts satisfies~\eqref{eq:strict}
and is feasible for every~$\epsilon>0$, by adding~$\epsilon h^*$.
Since only finitely many integer matrices occur, continuity implies
that one of them gives the maximizing hive at~$(\bb,\ba)$.

The feasible data form a polyhedral cone by projection.
Subdivide it by the hyperplanes on which two distinct candidate
formulas for a coordinate agree.  On the relative
interior of each cell, continuity forces a single formula for each
coordinate, which extends to the closure.  This proves both assertions.
\end{proof}

{\small
\begin{rem}\label{rem:classical}
For the classical hive triangle, one can omit the bounds~\eqref{eq:given}
throughout the proof.  Indeed, every horizontal increment lies between
two increments on the base.  To see this, translate the edge down to
the base in each of the two oblique grid directions.  By~\eqref{eq:rh},
the increment increases weakly in one direction and decreases weakly
in the other.  Rotation gives the remaining bounds, proving compactness.
If the increments decrease strictly along each side, then at every
boundary fan with two interior rays, we have \ts $r=3$ \ts and
\ts $m_1+m_2=x_0+x_3>0$.
Thus Lemma~\ref{lem:flat} applies, and only the boundary sides are fixed.
The same forest proof and quadratic perturbation give the classical
saturation theorem.
\end{rem}
}
\medskip
\section{The algorithms}\label{s:algorithm}

We now prove Theorems~\ref{thm:st} and~\ref{thm:kt} for unit
boundary steps.  We give the tests for tileability, show how to
construct a tiling or puzzle when they succeed, and bound the
running time.

\smallskip

\subsection{The tests}\label{ss:tests}
Start with the preliminary checks of Section~\ref{s:model}.
For puzzles, remove the forced triangles and process the remaining
components separately.  Apply the following tests to each region with both labels.

\smallskip
\begin{enumerate}
\item Recover the triangles and pairings by Lemma~\ref{lem:recover}.
Check that each triangle side and each boundary $0$-edge occurs exactly
once.  Paired edges must have the same projection and opposite
orientations, using the positive triangle boundaries and the
\emph{reverse} of the polygon boundary.
\item Form the walks and surfaces of Section~\ref{s:heights}.
Check the links, directions and disk conditions, using Euler
characteristic one for each connected orientable surface with
boundary.  Every $1$-edge run must occur once, in its given orientation.
Check the prescribed heights and all fixed strip conditions.
For a component with no boundary contacts, require its link to be
a six-cycle.  For each fan, check its two end edges and the
successive $60^\circ$ turns, keeping separate copies of coincident
vertices.
\item Find the shortest paths and perform the tests in
\S\ref{ss:limits} and~\S\ref{ss:winding}, including~\eqref{eq:admiss}.
\item On each disk, test whether there is a real solution to~\eqref{eq:hive}
and~\eqref{eq:given} with the prescribed boundary heights.
Accept if all tests succeed.
\end{enumerate}
\smallskip

\subsection{Reconstruction}\label{ss:rebuild}
We have proved the necessity of these tests for both problems.  Conversely, suppose
all tests succeed.  The third test verifies precisely the hypothesis
on the bounds needed in Theorem~\ref{thm:saturation}.  Thus, if the
last test succeeds, we can choose an integer hive on each disk.  We
can make these choices independently, since all copies of the same
anchored component have the same fixed height.
Translate the triangles by \ts $S q_\tau$ \ts and insert the mixed tiles
given by~\eqref{eq:strip}.  The lengths are nonnegative by
\eqref{eq:hive} and~\S\ref{ss:limits}, and integral since~$Te$ is
primitive.  Formula~\eqref{eq:strip} also places all strips with two
boundary ends, even when there are no $0$-triangles.

For every component over~$v$, the remaining walk lies in the grid
\ts $v+SL$.  For an anchored component, it has nonnegative winding number
by Lemma~\ref{lem:wind}.  Otherwise, the six steps are in cyclic
order, and the walk is convex or degenerate.  Take every elementary
$1$-triangle of this grid with multiplicity equal to the winding number in
its interior.  Its multiplicity is zero outside a bounded set.
The oriented boundary of this sum of triangles equals the walk, since the difference of winding numbers across any
edge equals the signed number of traversals of that edge.

Now sum the counterclockwise tile boundaries in the physical plane.
The $0$-edges cancel against the strips or in direct contacts,
leaving exactly the prescribed $0$-edges.  Each side of a strip
over~$v$ is oriented oppositely to the corresponding step of~$C$.
Thus the $1$-edges cancel separately, leaving the prescribed
$1$-edge runs.  This separate cancellation is needed for puzzles,
where the two grids coincide.

The sum of the tile indicators off their edges is therefore the
winding number of \ts $\partial P$, \ts equal to one inside and zero
outside.  This excludes all interior overlaps and exterior tiles.
Since the union of the tiles is closed, it covers~$P$.  The edge labels agree, and in
the puzzle case we restore the short diagonals and the forced
triangles.  This proves sufficiency.

\smallskip

\subsection{Running time}\label{ss:time}
After we remove the forced triangles, the total perimeter is at most three
times its initial value, since each deletion removes at least one original
boundary edge and exposes at most two.  For a component of perimeter~$N$,
the lists of triangles and strips have size \ts $O(N^2)$ \ts by
area.  The construction of Section~\ref{s:recover} has polynomial
bit complexity.  To find shortest paths without comparing sums of
square roots, we use the local criterion in~\S\ref{ss:why}.

Use as states all ordered pairs \ts $(a,b)$ \ts of distinct polygon
vertices with \ts $ab\subset P$, \ts retaining marked subdivision
points.  Allow a transition to \ts $(b,c)$ \ts if the angle between
\ts $ba$ \ts and \ts $bc$ \ts measured inside the polygon sector at~$b$
is at least~$180^\circ$.  Search from an edge starting at~$A$ to one
ending at~$B$ when these vertices differ.  The shortest path gives
such a walk.  Conversely, every such walk is locally shortest.  A
first self-intersection would bound a simple loop with at most one
positive turn, contradicting the total turn of a simple loop.  Backtracking is excluded
by the angle test.  Thus uniqueness gives the desired path.

Ordering directions and counting crossings of a fixed ray suffice
for~\eqref{eq:turn}.  For each winding test, use a point in every open
face of the arrangement of the supporting lines, retaining signed
multiplicities.  All these operations take polynomial time over
\ts $\qqq(\sqrt3)$ \ts with polynomial bit lengths.  The hive
inequalities have integer data of polynomial bit length, so linear
programming \cite{Sch86} decides feasibility in polynomial time.

To find a tiling, fix an order of the interior vertices on each disk.
Maximize their heights successively by linear programming, fixing
each height at its maximum before proceeding to the next vertex.
This takes one linear program per interior vertex and gives the
lexicographically largest hive.  Its heights are integral by
Theorem~\ref{thm:saturation} and have polynomial bit length
by~\S\ref{ss:strict}.

Equations~\eqref{eq:trans} and~\eqref{eq:strip} now give the
translations of the $0$-triangles and the lengths of the strips.
To recover the $1$-triangles, compute the winding number of each
walk in~\S\ref{ss:rebuild} at the centers of the elementary triangles
of its grid in a bounding box of~$P$.  There are \ts $O(N^2)$ \ts
such triangles per walk, since the diameter of~$P$ is at most~$N$.
There are polynomially many walks, and the total number of tiles
is \ts $O(N^2)$ \ts by area.  Thus the reconstruction takes polynomial
time.  For puzzles, we restore the diagonals and the forced triangles
as in~\S\ref{ss:rebuild}.  This completes the proofs of both claims. \qed

\smallskip

{\small
\begin{ex}
In Figure~\ref{fig:two}, take the lower left vertex of the
puzzle as the origin and keep the horizontal direction of the $0$-edges
on its base.  The common projection is a triangle of side three.
The boundary fixes nine heights.  Let~$z$ be the remaining height
(see Figure~\ref{fig:demo}).

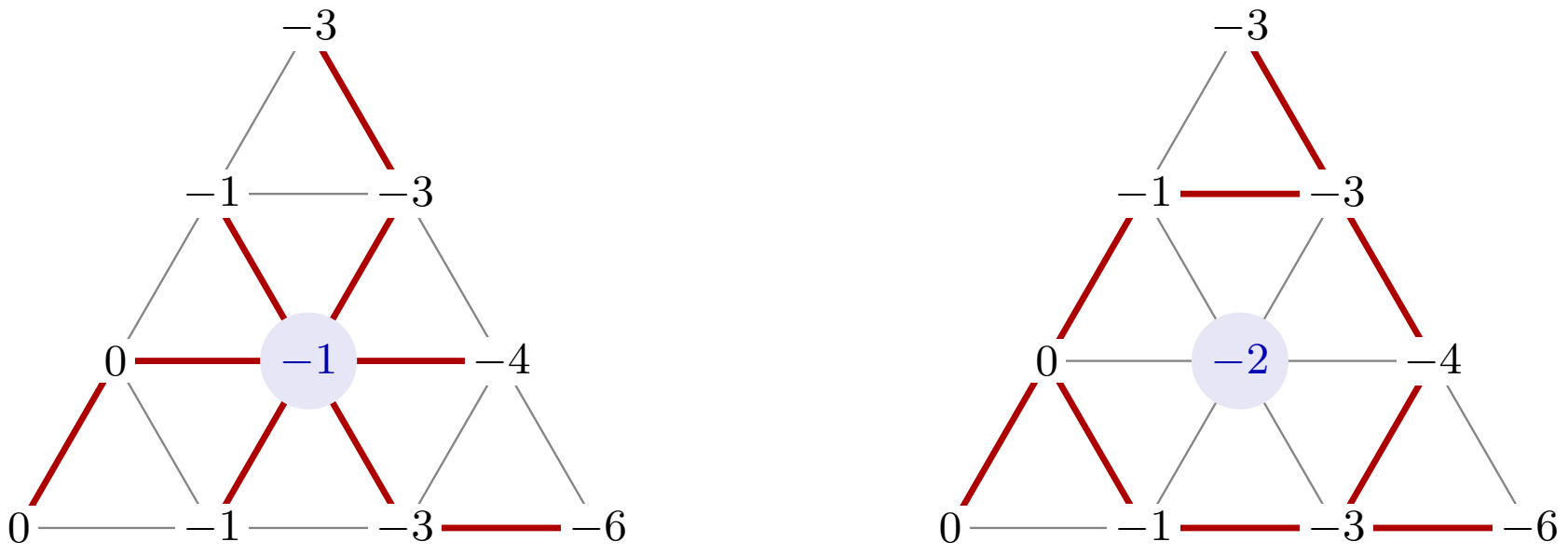
\begin{figure}[htb]
\centering
\begin{tikzpicture}[x=1.37cm,y=1.37cm,baseline=(current bounding box.center),font=\footnotesize]
\draw[darkred,line width=1.28pt] (0.0000,0.0000)--(0.5000,0.8660);
\draw[black!48,line width=.44pt] (0.0000,0.0000)--(1.0000,0.0000);
\draw[black!48,line width=.44pt] (0.5000,0.8660)--(1.0000,0.0000);
\draw[darkred,line width=1.28pt] (1.0000,0.0000)--(1.5000,0.8660);
\draw[darkred,line width=1.28pt] (0.5000,0.8660)--(1.5000,0.8660);
\draw[black!48,line width=.44pt] (1.0000,0.0000)--(2.0000,0.0000);
\draw[darkred,line width=1.28pt] (1.5000,0.8660)--(2.0000,0.0000);
\draw[darkred,line width=1.28pt] (2.0000,0.0000)--(3.0000,0.0000);
\draw[black!48,line width=.44pt] (2.0000,0.0000)--(2.5000,0.8660);
\draw[darkred,line width=1.28pt] (1.5000,0.8660)--(2.5000,0.8660);
\draw[black!48,line width=.44pt] (2.5000,0.8660)--(3.0000,0.0000);
\draw[darkred,line width=1.28pt] (1.0000,1.7321)--(1.5000,0.8660);
\draw[black!48,line width=.44pt] (0.5000,0.8660)--(1.0000,1.7321);
\draw[darkred,line width=1.28pt] (1.5000,0.8660)--(2.0000,1.7321);
\draw[black!48,line width=.44pt] (1.0000,1.7321)--(2.0000,1.7321);
\draw[black!48,line width=.44pt] (2.0000,1.7321)--(2.5000,0.8660);
\draw[darkred,line width=1.28pt] (1.5000,2.5981)--(2.0000,1.7321);
\draw[black!48,line width=.44pt] (1.0000,1.7321)--(1.5000,2.5981);
\node[inner sep=1.5pt,fill=white] at (0.0000,0.0000) {$0$};
\node[inner sep=1.5pt,fill=white] at (0.5000,0.8660) {$0$};
\node[inner sep=1.5pt,fill=white] at (1.0000,0.0000) {$-1$};
\node[inner sep=1.5pt,fill=white] at (1.0000,1.7321) {$-1$};
\node[inner sep=1.5pt,fill=white] at (2.0000,0.0000) {$-3$};
\node[inner sep=1.5pt,fill=white] at (1.5000,2.5981) {$-3$};
\node[inner sep=1.5pt,fill=white] at (3.0000,0.0000) {$-6$};
\node[inner sep=1.5pt,fill=white] at (2.0000,1.7321) {$-3$};
\node[fill=darkblue!10,text=darkblue,inner sep=2.2pt,circle] at (1.5000,0.8660) {$-1$};
\node[inner sep=1.5pt,fill=white] at (2.5000,0.8660) {$-4$};
\end{tikzpicture}\qquad\qquad\qquad
\begin{tikzpicture}[x=1.37cm,y=1.37cm,baseline=(current bounding box.center),font=\footnotesize]
\draw[darkred,line width=1.28pt] (0.0000,0.0000)--(0.5000,0.8660);
\draw[black!48,line width=.44pt] (0.0000,0.0000)--(1.0000,0.0000);
\draw[darkred,line width=1.28pt] (0.5000,0.8660)--(1.0000,0.0000);
\draw[darkred,line width=1.28pt] (1.0000,0.0000)--(2.0000,0.0000);
\draw[darkred,line width=1.28pt] (2.0000,0.0000)--(3.0000,0.0000);
\draw[black!48,line width=.44pt] (1.0000,0.0000)--(1.5000,0.8660);
\draw[black!48,line width=.44pt] (0.5000,0.8660)--(1.5000,0.8660);
\draw[black!48,line width=.44pt] (1.5000,0.8660)--(2.0000,0.0000);
\draw[darkred,line width=1.28pt] (2.0000,0.0000)--(2.5000,0.8660);
\draw[black!48,line width=.44pt] (1.5000,0.8660)--(2.5000,0.8660);
\draw[black!48,line width=.44pt] (2.5000,0.8660)--(3.0000,0.0000);
\draw[darkred,line width=1.28pt] (0.5000,0.8660)--(1.0000,1.7321);
\draw[black!48,line width=.44pt] (1.0000,1.7321)--(1.5000,0.8660);
\draw[black!48,line width=.44pt] (1.5000,0.8660)--(2.0000,1.7321);
\draw[darkred,line width=1.28pt] (1.0000,1.7321)--(2.0000,1.7321);
\draw[darkred,line width=1.28pt] (2.0000,1.7321)--(2.5000,0.8660);
\draw[darkred,line width=1.28pt] (1.5000,2.5981)--(2.0000,1.7321);
\draw[black!48,line width=.44pt] (1.0000,1.7321)--(1.5000,2.5981);
\node[inner sep=1.5pt,fill=white] at (0.0000,0.0000) {$0$};
\node[inner sep=1.5pt,fill=white] at (0.5000,0.8660) {$0$};
\node[inner sep=1.5pt,fill=white] at (1.0000,0.0000) {$-1$};
\node[inner sep=1.5pt,fill=white] at (1.0000,1.7321) {$-1$};
\node[inner sep=1.5pt,fill=white] at (2.0000,0.0000) {$-3$};
\node[inner sep=1.5pt,fill=white] at (1.5000,2.5981) {$-3$};
\node[inner sep=1.5pt,fill=white] at (3.0000,0.0000) {$-6$};
\node[inner sep=1.5pt,fill=white] at (2.0000,1.7321) {$-3$};
\node[inner sep=1.5pt,fill=white] at (2.5000,0.8660) {$-4$};
\node[fill=darkblue!10,text=darkblue,inner sep=2.2pt,circle] at (1.5000,0.8660) {$-2$};
\end{tikzpicture}
\caption{The two hives from Figure~\ref{fig:two}, in the same order.
The only free height is circled.  A heavy edge represents one square,
and a thin edge represents a direct contact.}\label{fig:demo}
\end{figure}

For the horizontal edge from the left side to the center, the
rhombus inequality reads \ts $0+z-(-1)-(-1)\ge 0$.
For the edge opposite the lower left corner, it reads
\ts $0+(-1)-0-z\ge 0$.  Thus
\[
                    -2\ \le\ z\ \le\ -1\..
\]
Both endpoints occur.  For \ts $z=-1$ \ts all six edges at the
center carry one square each.  For \ts $z=-2$ \ts all six widths
vanish, and the six squares have moved to the opposite edges of
the six incident triangles.  The three other squares stay in place.\end{ex}
}
\smallskip

{\small
\begin{rem}\label{rem:bit}
We justify the bound in Remark~\ref{rem:timing}.  Write~$\wt O$ to
suppress logarithmic factors.  Although there are \ts $O(N^4)$ \ts
pairs~$(p_0,q_0)$ in~\S\ref{ss:extension}, there are only \ts $O(N^2)$
\ts distinct lines in each direction.  Indeed, taking a unit normal,
the offsets have the form \ts $(a+b\sqrt3)/4$ \ts with integers
\ts $a,b=O(N)$.  Thus the arrangement has complexity \ts $O(N^4)$.

The linear program in~\S\ref{ss:extension} has \ts $d=O(N^4)$ \ts
variables and constraints in total.  Each row has a bounded number
of nonzero entries, so clearing denominators in each row gives
integer coefficients of \ts $O(\log N)$ \ts bits.  By Hadamard's
inequality every minor has \ts $O(d\log N)$ \ts bits.  Thus with
\ts $B=O(d\log N)$, \ts Vaidya's algorithm~\cite{Vai90} uses
\ts $O(d^3B)$ \ts arithmetic operations on \ts $O(B)$-bit numbers.
With fast arithmetic this takes \ts $\wt O(d^3B^2)=\wt O(N^{20})$
\ts bit operations.

In~\S\ref{ss:pair}, testing \ts $O(N^2)$ \ts segments against
\ts $O(N^4)$ \ts triangles with \ts $O(B)$-bit coordinates takes
\ts $\wt O(N^{10})$ \ts bit operations.  Each of the \ts $O(N^2)$
\ts successive hive programs has \ts $O(N^2)$ \ts variables and
constraints.  The previously fixed heights are integers of
\ts $O(\log N)$ \ts bits by Theorem~\ref{thm:saturation}
and~\S\ref{ss:strict}.  The same linear programming bound therefore
gives \ts $\wt O(N^{12})$ \ts bit operations for all hive programs.

Each shortest path search uses \ts $O(N^2)$ \ts states and
\ts $O(N^3)$ \ts possible transitions.  The \ts $O(N^2)$ \ts paths
have \ts $O(N^3)$ \ts segments in all.  Even testing every face of
the resulting line arrangement against every segment takes only
\ts $\wt O(N^9)$ \ts bit operations, since the coordinates have
\ts $O(\log N)$ \ts bits.  Summing over components of total perimeter
\ts $O(N)$ \ts gives the claimed \ts $O(N^{21})$ \ts bound.
\end{rem}
}

\medskip
\section{Partial edge contacts}\label{s:partial}

For square--triangle tilings, we can allow nonintegral side lengths
and arbitrary partial edge contacts.  Specify the vertices by their
coordinates in~$\qqq(\sqrt3)$, written in binary in the frame
of~\S\ref{ss:unit}, and give
a unary bound~$n$ on the perimeter.  The input size includes the bit length of the full
list of coordinates.

\smallskip
\begin{cor}\label{cor:partial}
Theorem~\ref{thm:st} holds under this convention.
\end{cor}
\smallskip

\begin{proof}
Combine collinear sides.  If all lengths are integers,
Lemma~\ref{lem:unit} applies.  Otherwise, orient the line of a
nonintegral side and let~$b$ be the signed boundary indicator there.
As in the proof of Lemma~\ref{lem:unit}, in any tiling we have
almost everywhere
\[
 b(t)=\sum_s c(s)\,{\bf1}_{[s,s+1]}(t),
\]
where~$c(s)$ is the net number of tile edges on this interval and
the sum is finite.  If~$J(t)$ is the jump of~$b$ at~$t$, then
\ts $c(t)=J(t)+c(t-1)$.  This determines all coefficients, starting
at the left.  Only forward integer shifts of boundary endpoints
within the span of the polygon need be considered.

Check the representation and require \ts $c(s)\in\{-1,0,1\}$.
Each interval with nonzero coefficient must lie in the polygon and
agree with its orientation wherever exposed.  Two intervals of the
same sign have disjoint interiors.  Some interval must meet the
interior of the polygon, since otherwise these intervals subdivide
the boundary on this line into unit steps.

\begin{figure}[htb]
\centering
\begin{tikzpicture}[x=1.32cm,y=1.32cm,font=\footnotesize,line width=.6pt]
 \draw[fill=darkblue!7] (.5,0) rectangle (2.5,1);
 \draw[fill=darkred!7] (0,-1) rectangle (2,0);
 \draw (1,-1)--(1,0) (1.5,0)--(1.5,1);
 \draw[line width=1.5pt,darkblue] (0,0)--(.5,0) (2,0)--(2.5,0);
 \draw[line width=1.5pt,darkred] (.5,0)--(2,0) node[midway,below] {$I$};
 \foreach \figLoopn in {0,0.5,1,1.5,2,2.5} \fill (\figLoopn,0) circle (1.35pt);
 \begin{scope}[shift={(4.1,.08)},x=1.72cm]
 \foreach \figLoopn/\figLooplbl in {0/0,.5/{\frac12},1/1,1.5/{\frac32},2/2,2.5/{\frac52}}{
  \draw[black!30,densely dotted] (\figLoopn,.77)--(\figLoopn,-.72) node[below,black] {$\figLooplbl$};}
 \draw[darkblue,line width=1.2pt] (.5,.72)--(1.5,.72) (1.5,.58)--(2.5,.58);
 \draw[darkred,line width=1.2pt] (0,.21)--(1,.21) (1,.07)--(2,.07);
 \foreach \figLoopa/\figLoopb/\figLoope/\figLoopcl in {.5/.72/1.5/darkblue,1.5/.58/2.5/darkblue,0/.21/1/darkred,1/.07/2/darkred}{
  \fill[\figLoopcl] (\figLoopa,\figLoopb) circle (1.45pt) (\figLoope,\figLoopb) circle (1.45pt);}
 \node[left] at (-.13,.65) {$+$};
 \node[left] at (-.13,.14) {$-$};
 \node[left] at (-.13,-.46) {$b$};
 \draw[darkred,line width=1.2pt] (0,-.46)--(.5,-.46) node[midway,above] {$-1$};
 \draw[black!45] (.5,-.46)--(2,-.46) node[midway,above] {$0$};
 \draw[darkblue,line width=1.2pt] (2,-.46)--(2.5,-.46) node[midway,above] {$1$};
 \end{scope}
\end{tikzpicture}
\caption{A forced cut along a line oriented to the right.
The two exposed half-edges determine four signed unit intervals.
Their common coverage is the chord of length~$3/2$.}\label{fig:chord}
\end{figure}
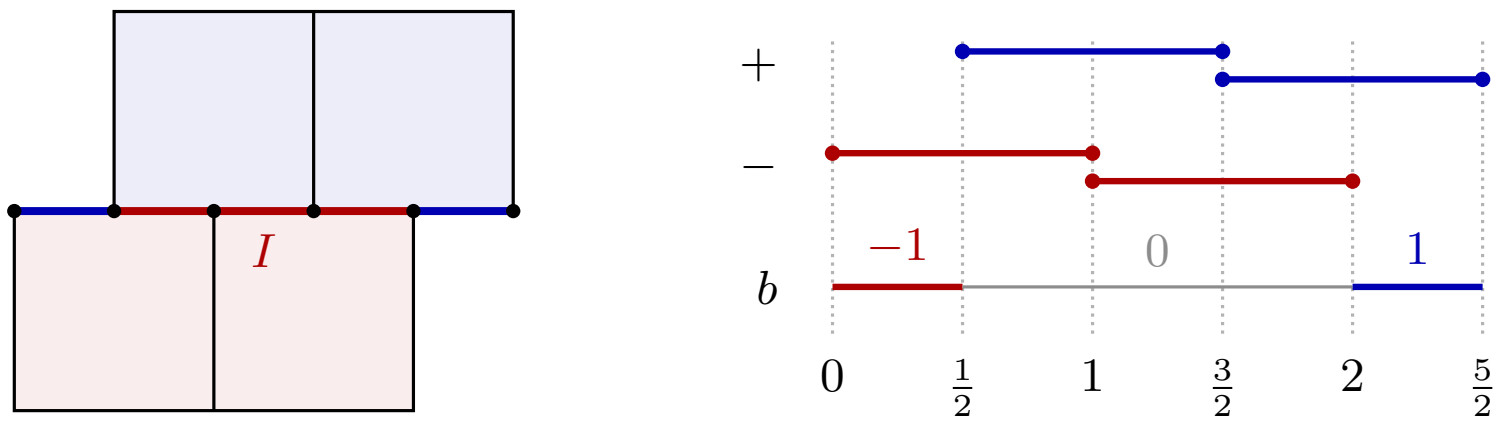

Choose a component~$I$ of the line inside the open polygon that
meets one of these intervals.  On~$I$, the positive and
negative intervals cover the same set up to endpoints.  This common
coverage cannot start strictly inside~$I$.  Otherwise, an interval of
each sign starts at exactly the same point, contrary to the definition
of the net coefficients.  Nor can it stop there, by the same argument
at right endpoints.  Thus the whole chord \ts $\overline I$ \ts is
forced to lie along tile contacts (see Figure~\ref{fig:chord}).

Cut along this chord.  No tile interior crosses it.  Conversely,
tilings on the two sides combine freely, so the numbers of tilings
multiply.  Repeat on the two polygons.  Reject if the number of pieces
exceeds \ts $3n^2$, \ts since each must contain a tile.  Every cut
lies on an original supporting line, and its endpoints are original
vertices or intersections of such lines.  Thus the number and bit
lengths of the new coordinates are polynomially bounded.  Each piece
has diameter at most~$n$, so the total length after cutting is also
polynomial.  Apply the algorithm of Section~\ref{s:algorithm}
to each of the resulting polygons with integral side lengths.
If all are tileable, the union of the tilings so obtained is a
tiling of the original polygon.  Since the pieces have polynomial
total perimeter, this also takes polynomial time.
\end{proof}

\medskip
\section{Counting tilings}\label{s:count}

We use the Littlewood--Richardson puzzle rule and the correspondence
of Purbhoo \cite{Pur} and Zinn-Justin \cite{ZJ} to obtain
the counting result.  We give the boundary conventions and verify
that the correspondence gives a bijection for the resulting polygon,
even when both counts are zero.

Recall that \ts $\P$ \ts consists of decision problems solvable in
deterministic polynomial time, and \ts $\NP$ \ts of those with
polynomially verifiable certificates of polynomial length.
The class \ts $\sharpP$ \ts consists of functions counting such
certificates.

\smallskip

\subsection{The puzzle rule}\label{ss:rule}
Recall the notation of~\S\ref{ss:histlr}.  Reflecting the diagram
of~$\lambda$ in the main diagonal gives the conjugate partition~$\lambda'$.
We describe how to read the three partitions from the boundary
of a triangular puzzle.

For a word~$w$ with \ts $r$ \ts zeros and
\ts $d$ \ts ones, let \ts $\pi(w)_i$ \ts be the number of ones after
the \ts $i$-th zero.  This gives a bijection from these words to partitions in the
\ts $r\times d$ \ts rectangle.  Write \ts $w(\lambda)$ \ts for its
inverse, with the same rectangle for all three partitions.

On an upright triangle of side \ts $r+d$ \ts read the three words
counterclockwise, starting at the lower left corner, in the order
\begin{equation}\label{eq:lr}
    w(\lambda),\qquad w(\mu),\qquad
                  \operatorname{rev}\big(w(\nu)\big),
\end{equation}
where \ts $\operatorname{rev}$ \ts reverses a word.
By the puzzle rule of Knutson, Tao and Woodward \cite[Thm.~1]{KTW04},
the number of fillings is \ts $c^\nu_{\lambda,\mu}$.
To compare conventions, start at the apex and read clockwise.
The first two words are now the reversals of \ts $w(\mu),w(\lambda)$,
\ts and the third is \ts $w(\nu)$.  In the convention of \cite{KTW04},
one reverses the third word and counts zeros after successive ones.
This gives \ts $\mu',\lambda',\nu'$, \ts respectively.  Conjugating all three partitions and interchanging
the two factors preserve the coefficient.  For instance, in
Figure~\ref{fig:two}, all three words in~\eqref{eq:lr} are \ts $101010$,
\ts giving the partitions of Figure~\ref{fig:lrmodels}.

\smallskip

\subsection{From a triangle to a polygon}\label{ss:bijection}
We use the deformation described by Purbhoo \cite[\S2.4]{Pur}
and Zinn-Justin~\cite[App.~A]{ZJ}.  For ordinary puzzles, the
deformed pieces are exactly squares and equilateral triangles.
For the reduction, we need a simple polygon specified by the
boundary words alone, even if there is no puzzle.

Keep the vectors of all $0$-edges on the boundary in~\eqref{eq:lr}
and rotate those of all $1$-edges through \ts $-30^\circ$.
The resulting boundary depends only on the three words.

\smallskip
\begin{prop}[{\cite{Pur,ZJ}}]\label{prop:lr}
The new boundary is a simple polygon.  Its square--triangle tilings
are in bijection with the puzzles of~\eqref{eq:lr}.
\end{prop}

\begin{proof}
The steps of each label sum to zero because the three
words have the same content.  On each side, the steps lie in a cone of aperture~$30^\circ$
and advance strictly along its bisector.  At any vertex, the cones
of the two chains directed away from the vertex are disjoint except
at the origin, since their corresponding directions differ by
\ts $60^\circ$.  Every pair of sides is adjacent.  This proves
simplicity, even when there is no puzzle.  The same argument works
at every intermediate rotation, so the orientation is positive.

Given a puzzle, erase the diagonals labeled~$2$ and make the change
of directions on all edges.  Each face still closes by~\eqref{eq:mixed}.
Thus the vectors integrate on the disk.  Both kinds of triangles
remain equilateral, and each rhombus becomes a positively oriented
square.  The sum of the oriented tile boundaries is the prescribed
simple boundary.  The winding number argument gives a tiling, just as in
\S\ref{ss:rebuild}.

Conversely, apply Lemma~\ref{lem:unit} to any tiling of the polygon.  The edge
directions recover the labels uniquely.  Rotate all $1$-edges back
through \ts $30^\circ$.  Integration and the same winding argument
give a tiling of the original triangle by the puzzle pieces, with the
correct orientation of every rhombus.  Restoring the short diagonals
gives the inverse map.
\end{proof}

\smallskip

\subsection{Counting complexity}\label{ss:promise}
We now combine the two counting interpretations with the hardness
of computing the coefficients for unary data.

\smallskip
\begin{proof}[Proof of Theorem~\ref{thm:count}]
Membership in \ts $\sharpP$ \ts for puzzles follows by guessing the
labels of the interior edges in a fixed order.  For square--triangle
tilings with unit boundary steps, there are \ts $O(N^2)$ \ts tiles.
Relative to the origin, each vertex coordinate is of the form
\ts $(a+b\sqrt3)/2$, \ts with \ts $a,b$ \ts integers of magnitude
\ts $O(N^2)$, \ts by following tile edges.  List the vertices of each
tile and the tiles themselves in lexicographic order, with a fixed
binary encoding.  Check shapes, containment, disjoint interiors and
area equality by exact arithmetic.  This gives one certificate per
tiling.  For the convention of Section~\ref{s:partial}, use a fixed
order of forced cuts and concatenate the certificates of the pieces.

For hardness, use the unary $\SP$-completeness result of \cite[Thm.~6.2]{Pan26}
or \cite[Cor.~C.3]{LM26}.
Apply~\eqref{eq:lr} and Proposition~\ref{prop:lr} with~$r,d$ the
maximum number of parts and the maximum first part, respectively,
each at least one.  The construction has polynomial size in the
unary data and preserves the count.  By Theorems~\ref{thm:st}
and~\ref{thm:kt}, instances with count zero can be recognized in
polynomial time.  Thus restricting the counting problems to
instances with positive count preserves hardness.
\end{proof}

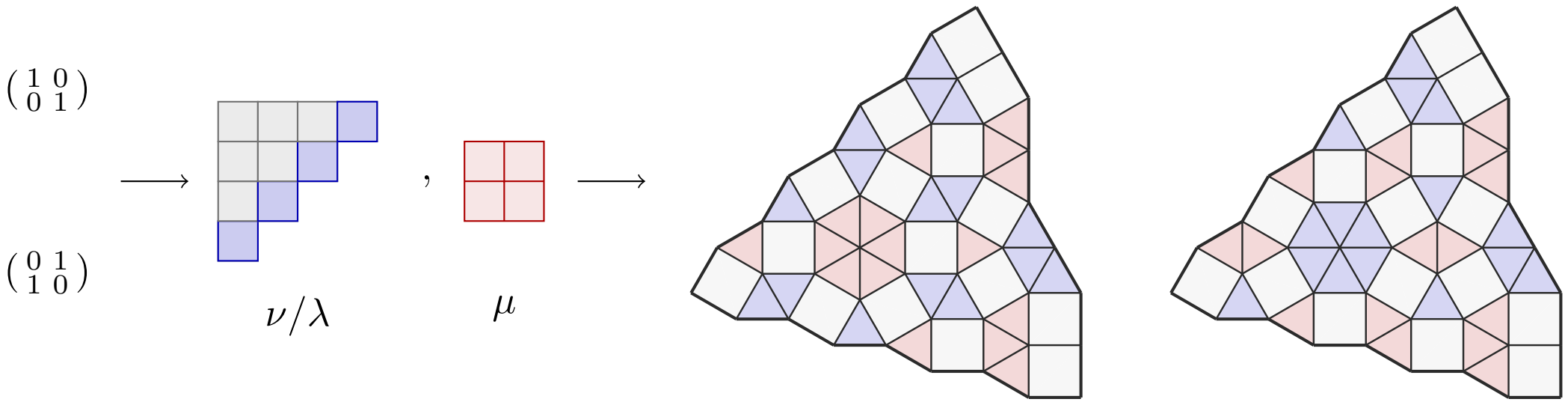
\begin{figure}[htb]
\centering
\begin{tikzpicture}[x=10pt,y=10pt,font=\small,baseline=(current bounding box.center)]
 \node at (0,2.3) {$\left(\begin{smallmatrix}1&0\\0&1\end{smallmatrix}\right)$};
 \node at (0,-2.3) {$\left(\begin{smallmatrix}0&1\\1&0\end{smallmatrix}\right)$};
 \draw[->] (1.85,0)--(3.55,0);
 \begin{scope}[shift={(4.3,-2)}]
 \foreach \figLoopj in {0,1,2,3}{
  \foreach \figLoopi in {0,...,\figLoopj} \draw[black!55,fill=black!8] (\figLoopi,\figLoopj) rectangle ++(1,1);
  \draw[darkblue,fill=darkblue!20] (\figLoopj,\figLoopj) rectangle ++(1,1);}
 \node[below] at (2,-.5) {$\nu/\lambda$};
 \end{scope}
 \node at (9.55,0) {$,$};
 \draw[darkred,fill=darkred!10] (10.5,-1) rectangle (12.5,1);
 \draw[darkred] (10.5,0)--(12.5,0) (11.5,-1)--(11.5,1);
 \node[below] at (11.5,-.5-2) {$\mu$};
 \draw[->] (13.35,0)--(15.05,0);
\end{tikzpicture}\quad
\begin{tikzpicture}[scale=.462,baseline=(current bounding box.center),line join=round]
\fill[black!3] (0.0000,0.0000)--(0.8660,-0.5000)--(0.5000,0.8660)--cycle;
\fill[black!3] (0.8660,-0.5000)--(1.3660,0.3660)--(0.5000,0.8660)--cycle;
\fill[darkblue!16] (0.8660,-0.5000)--(1.8660,-0.5000)--(1.3660,0.3660)--cycle;
\fill[darkblue!16] (1.8660,-0.5000)--(2.3660,0.3660)--(1.3660,0.3660)--cycle;
\fill[black!3] (1.8660,-0.5000)--(2.7321,-1.0000)--(2.3660,0.3660)--cycle;
\fill[black!3] (2.7321,-1.0000)--(3.2321,-0.1340)--(2.3660,0.3660)--cycle;
\fill[darkblue!16] (2.7321,-1.0000)--(3.7321,-1.0000)--(3.2321,-0.1340)--cycle;
\fill[black!3] (3.7321,-1.0000)--(4.5981,-0.5000)--(3.2321,-0.1340)--cycle;
\fill[darkred!15] (3.7321,-1.0000)--(4.5981,-1.5000)--(4.5981,-0.5000)--cycle;
\fill[black!3] (4.5981,-1.5000)--(5.5981,-0.5000)--(4.5981,-0.5000)--cycle;
\fill[black!3] (4.5981,-1.5000)--(5.5981,-1.5000)--(5.5981,-0.5000)--cycle;
\fill[darkred!15] (5.5981,-1.5000)--(6.4641,-1.0000)--(5.5981,-0.5000)--cycle;
\fill[darkred!15] (5.5981,-1.5000)--(6.4641,-2.0000)--(6.4641,-1.0000)--cycle;
\fill[black!3] (6.4641,-2.0000)--(7.4641,-1.0000)--(6.4641,-1.0000)--cycle;
\fill[black!3] (6.4641,-2.0000)--(7.4641,-2.0000)--(7.4641,-1.0000)--cycle;
\fill[darkred!15] (0.5000,0.8660)--(1.3660,0.3660)--(1.3660,1.3660)--cycle;
\fill[black!3] (1.3660,0.3660)--(2.3660,1.3660)--(1.3660,1.3660)--cycle;
\fill[black!3] (1.3660,0.3660)--(2.3660,0.3660)--(2.3660,1.3660)--cycle;
\fill[darkred!15] (2.3660,0.3660)--(3.2321,0.8660)--(2.3660,1.3660)--cycle;
\fill[darkred!15] (2.3660,0.3660)--(3.2321,-0.1340)--(3.2321,0.8660)--cycle;
\fill[darkred!15] (3.2321,-0.1340)--(4.0981,0.3660)--(3.2321,0.8660)--cycle;
\fill[black!3] (3.2321,-0.1340)--(4.5981,-0.5000)--(4.0981,0.3660)--cycle;
\fill[darkblue!16] (4.5981,-0.5000)--(5.0981,0.3660)--(4.0981,0.3660)--cycle;
\fill[darkblue!16] (4.5981,-0.5000)--(5.5981,-0.5000)--(5.0981,0.3660)--cycle;
\fill[black!3] (5.5981,-0.5000)--(6.4641,0.0000)--(5.0981,0.3660)--cycle;
\fill[darkred!15] (5.5981,-0.5000)--(6.4641,-1.0000)--(6.4641,0.0000)--cycle;
\fill[black!3] (6.4641,-1.0000)--(7.4641,0.0000)--(6.4641,0.0000)--cycle;
\fill[black!3] (6.4641,-1.0000)--(7.4641,-1.0000)--(7.4641,0.0000)--cycle;
\fill[darkblue!16] (1.3660,1.3660)--(2.3660,1.3660)--(1.8660,2.2321)--cycle;
\fill[black!3] (2.3660,1.3660)--(3.2321,1.8660)--(1.8660,2.2321)--cycle;
\fill[darkred!15] (2.3660,1.3660)--(3.2321,0.8660)--(3.2321,1.8660)--cycle;
\fill[darkred!15] (3.2321,0.8660)--(4.0981,1.3660)--(3.2321,1.8660)--cycle;
\fill[darkred!15] (3.2321,0.8660)--(4.0981,0.3660)--(4.0981,1.3660)--cycle;
\fill[black!3] (4.0981,0.3660)--(5.0981,1.3660)--(4.0981,1.3660)--cycle;
\fill[black!3] (4.0981,0.3660)--(5.0981,0.3660)--(5.0981,1.3660)--cycle;
\fill[darkred!15] (5.0981,0.3660)--(5.9641,0.8660)--(5.0981,1.3660)--cycle;
\fill[black!3] (5.0981,0.3660)--(6.4641,0.0000)--(5.9641,0.8660)--cycle;
\fill[darkblue!16] (6.4641,0.0000)--(6.9641,0.8660)--(5.9641,0.8660)--cycle;
\fill[darkblue!16] (6.4641,0.0000)--(7.4641,0.0000)--(6.9641,0.8660)--cycle;
\fill[black!3] (1.8660,2.2321)--(3.2321,1.8660)--(2.7321,2.7321)--cycle;
\fill[darkblue!16] (3.2321,1.8660)--(3.7321,2.7321)--(2.7321,2.7321)--cycle;
\fill[black!3] (3.2321,1.8660)--(4.0981,1.3660)--(3.7321,2.7321)--cycle;
\fill[black!3] (4.0981,1.3660)--(4.5981,2.2321)--(3.7321,2.7321)--cycle;
\fill[darkblue!16] (4.0981,1.3660)--(5.0981,1.3660)--(4.5981,2.2321)--cycle;
\fill[darkblue!16] (5.0981,1.3660)--(5.5981,2.2321)--(4.5981,2.2321)--cycle;
\fill[black!3] (5.0981,1.3660)--(5.9641,0.8660)--(5.5981,2.2321)--cycle;
\fill[black!3] (5.9641,0.8660)--(6.4641,1.7321)--(5.5981,2.2321)--cycle;
\fill[darkblue!16] (5.9641,0.8660)--(6.9641,0.8660)--(6.4641,1.7321)--cycle;
\fill[darkblue!16] (2.7321,2.7321)--(3.7321,2.7321)--(3.2321,3.5981)--cycle;
\fill[black!3] (3.7321,2.7321)--(4.5981,3.2321)--(3.2321,3.5981)--cycle;
\fill[darkred!15] (3.7321,2.7321)--(4.5981,2.2321)--(4.5981,3.2321)--cycle;
\fill[black!3] (4.5981,2.2321)--(5.5981,3.2321)--(4.5981,3.2321)--cycle;
\fill[black!3] (4.5981,2.2321)--(5.5981,2.2321)--(5.5981,3.2321)--cycle;
\fill[darkred!15] (5.5981,2.2321)--(6.4641,2.7321)--(5.5981,3.2321)--cycle;
\fill[darkred!15] (5.5981,2.2321)--(6.4641,1.7321)--(6.4641,2.7321)--cycle;
\fill[black!3] (3.2321,3.5981)--(4.5981,3.2321)--(4.0981,4.0981)--cycle;
\fill[darkblue!16] (4.5981,3.2321)--(5.0981,4.0981)--(4.0981,4.0981)--cycle;
\fill[darkblue!16] (4.5981,3.2321)--(5.5981,3.2321)--(5.0981,4.0981)--cycle;
\fill[black!3] (5.5981,3.2321)--(6.4641,3.7321)--(5.0981,4.0981)--cycle;
\fill[darkred!15] (5.5981,3.2321)--(6.4641,2.7321)--(6.4641,3.7321)--cycle;
\fill[darkblue!16] (4.0981,4.0981)--(5.0981,4.0981)--(4.5981,4.9641)--cycle;
\fill[black!3] (5.0981,4.0981)--(5.9641,4.5981)--(4.5981,4.9641)--cycle;
\fill[black!3] (5.0981,4.0981)--(6.4641,3.7321)--(5.9641,4.5981)--cycle;
\fill[black!3] (4.5981,4.9641)--(5.9641,4.5981)--(5.4641,5.4641)--cycle;
\draw[black!83,line width=0.77pt] (0.0000,0.0000)--(0.8660,-0.5000);
\draw[black!83,line width=0.77pt] (0.0000,0.0000)--(0.5000,0.8660);
\draw[black!83,line width=0.77pt] (7.4641,-1.0000)--(7.4641,-2.0000);
\draw[black!83,line width=0.77pt] (0.8660,-0.5000)--(1.8660,-0.5000);
\draw[black!83,line width=0.77pt] (0.5000,0.8660)--(1.3660,1.3660);
\draw[black!83,line width=0.77pt] (7.4641,0.0000)--(7.4641,-1.0000);
\draw[black!83,line width=0.77pt] (1.8660,-0.5000)--(2.7321,-1.0000);
\draw[black!83,line width=0.77pt] (1.3660,1.3660)--(1.8660,2.2321);
\draw[black!83,line width=0.77pt] (6.9641,0.8660)--(7.4641,0.0000);
\draw[black!83,line width=0.77pt] (2.7321,-1.0000)--(3.7321,-1.0000);
\draw[black!83,line width=0.77pt] (1.8660,2.2321)--(2.7321,2.7321);
\draw[black!83,line width=0.77pt] (6.4641,1.7321)--(6.9641,0.8660);
\draw[black!83,line width=0.77pt] (3.7321,-1.0000)--(4.5981,-1.5000);
\draw[black!83,line width=0.77pt] (2.7321,2.7321)--(3.2321,3.5981);
\draw[black!83,line width=0.77pt] (6.4641,2.7321)--(6.4641,1.7321);
\draw[black!83,line width=0.77pt] (4.5981,-1.5000)--(5.5981,-1.5000);
\draw[black!83,line width=0.77pt] (3.2321,3.5981)--(4.0981,4.0981);
\draw[black!83,line width=0.77pt] (6.4641,3.7321)--(6.4641,2.7321);
\draw[black!83,line width=0.77pt] (5.5981,-1.5000)--(6.4641,-2.0000);
\draw[black!83,line width=0.77pt] (4.0981,4.0981)--(4.5981,4.9641);
\draw[black!83,line width=0.77pt] (5.9641,4.5981)--(6.4641,3.7321);
\draw[black!83,line width=0.77pt] (6.4641,-2.0000)--(7.4641,-2.0000);
\draw[black!83,line width=0.77pt] (4.5981,4.9641)--(5.4641,5.4641);
\draw[black!83,line width=0.77pt] (5.4641,5.4641)--(5.9641,4.5981);
\draw[black!83,line width=0.46pt] (0.8660,-0.5000)--(1.3660,0.3660);
\draw[black!83,line width=0.46pt] (0.5000,0.8660)--(1.3660,0.3660);
\draw[black!83,line width=0.46pt] (1.3660,0.3660)--(1.8660,-0.5000);
\draw[black!83,line width=0.46pt] (1.3660,1.3660)--(1.3660,0.3660);
\draw[black!83,line width=0.46pt] (1.8660,-0.5000)--(2.3660,0.3660);
\draw[black!83,line width=0.46pt] (1.3660,0.3660)--(2.3660,0.3660);
\draw[black!83,line width=0.46pt] (2.7321,-1.0000)--(3.2321,-0.1340);
\draw[black!83,line width=0.46pt] (2.3660,0.3660)--(3.2321,-0.1340);
\draw[black!83,line width=0.46pt] (3.2321,-0.1340)--(3.7321,-1.0000);
\draw[black!83,line width=0.46pt] (3.7321,-1.0000)--(4.5981,-0.5000);
\draw[black!83,line width=0.46pt] (4.5981,-0.5000)--(4.5981,-1.5000);
\draw[black!83,line width=0.46pt] (4.5981,-0.5000)--(5.5981,-0.5000);
\draw[black!83,line width=0.46pt] (5.5981,-0.5000)--(5.5981,-1.5000);
\draw[black!83,line width=0.46pt] (5.5981,-1.5000)--(6.4641,-1.0000);
\draw[black!83,line width=0.46pt] (5.5981,-0.5000)--(6.4641,-1.0000);
\draw[black!83,line width=0.46pt] (6.4641,-1.0000)--(6.4641,-2.0000);
\draw[black!83,line width=0.46pt] (6.4641,-1.0000)--(7.4641,-1.0000);
\draw[black!83,line width=0.46pt] (1.3660,1.3660)--(2.3660,1.3660);
\draw[black!83,line width=0.46pt] (2.3660,1.3660)--(2.3660,0.3660);
\draw[black!83,line width=0.46pt] (1.8660,2.2321)--(2.3660,1.3660);
\draw[black!83,line width=0.46pt] (2.3660,0.3660)--(3.2321,0.8660);
\draw[black!83,line width=0.46pt] (2.3660,1.3660)--(3.2321,0.8660);
\draw[black!83,line width=0.46pt] (3.2321,0.8660)--(3.2321,-0.1340);
\draw[black!83,line width=0.46pt] (3.2321,-0.1340)--(4.0981,0.3660);
\draw[black!83,line width=0.46pt] (3.2321,0.8660)--(4.0981,0.3660);
\draw[black!83,line width=0.46pt] (4.0981,0.3660)--(4.5981,-0.5000);
\draw[black!83,line width=0.46pt] (4.5981,-0.5000)--(5.0981,0.3660);
\draw[black!83,line width=0.46pt] (4.0981,0.3660)--(5.0981,0.3660);
\draw[black!83,line width=0.46pt] (5.0981,0.3660)--(5.5981,-0.5000);
\draw[black!83,line width=0.46pt] (5.5981,-0.5000)--(6.4641,0.0000);
\draw[black!83,line width=0.46pt] (6.4641,0.0000)--(6.4641,-1.0000);
\draw[black!83,line width=0.46pt] (6.4641,0.0000)--(7.4641,0.0000);
\draw[black!83,line width=0.46pt] (6.4641,0.0000)--(6.9641,0.8660);
\draw[black!83,line width=0.46pt] (2.3660,1.3660)--(3.2321,1.8660);
\draw[black!83,line width=0.46pt] (3.2321,1.8660)--(3.2321,0.8660);
\draw[black!83,line width=0.46pt] (2.7321,2.7321)--(3.2321,1.8660);
\draw[black!83,line width=0.46pt] (3.2321,0.8660)--(4.0981,1.3660);
\draw[black!83,line width=0.46pt] (3.2321,1.8660)--(4.0981,1.3660);
\draw[black!83,line width=0.46pt] (4.0981,1.3660)--(4.0981,0.3660);
\draw[black!83,line width=0.46pt] (4.0981,1.3660)--(5.0981,1.3660);
\draw[black!83,line width=0.46pt] (5.0981,1.3660)--(5.0981,0.3660);
\draw[black!83,line width=0.46pt] (5.0981,0.3660)--(5.9641,0.8660);
\draw[black!83,line width=0.46pt] (5.0981,1.3660)--(5.9641,0.8660);
\draw[black!83,line width=0.46pt] (5.9641,0.8660)--(6.4641,0.0000);
\draw[black!83,line width=0.46pt] (5.9641,0.8660)--(6.9641,0.8660);
\draw[black!83,line width=0.46pt] (5.9641,0.8660)--(6.4641,1.7321);
\draw[black!83,line width=0.46pt] (3.2321,1.8660)--(3.7321,2.7321);
\draw[black!83,line width=0.46pt] (2.7321,2.7321)--(3.7321,2.7321);
\draw[black!83,line width=0.46pt] (3.2321,3.5981)--(3.7321,2.7321);
\draw[black!83,line width=0.46pt] (4.0981,1.3660)--(4.5981,2.2321);
\draw[black!83,line width=0.46pt] (3.7321,2.7321)--(4.5981,2.2321);
\draw[black!83,line width=0.46pt] (4.5981,2.2321)--(5.0981,1.3660);
\draw[black!83,line width=0.46pt] (5.0981,1.3660)--(5.5981,2.2321);
\draw[black!83,line width=0.46pt] (4.5981,2.2321)--(5.5981,2.2321);
\draw[black!83,line width=0.46pt] (5.5981,2.2321)--(6.4641,1.7321);
\draw[black!83,line width=0.46pt] (5.5981,2.2321)--(6.4641,2.7321);
\draw[black!83,line width=0.46pt] (3.7321,2.7321)--(4.5981,3.2321);
\draw[black!83,line width=0.46pt] (4.5981,3.2321)--(4.5981,2.2321);
\draw[black!83,line width=0.46pt] (4.0981,4.0981)--(4.5981,3.2321);
\draw[black!83,line width=0.46pt] (4.5981,3.2321)--(5.5981,3.2321);
\draw[black!83,line width=0.46pt] (5.5981,3.2321)--(5.5981,2.2321);
\draw[black!83,line width=0.46pt] (5.5981,3.2321)--(6.4641,2.7321);
\draw[black!83,line width=0.46pt] (5.5981,3.2321)--(6.4641,3.7321);
\draw[black!83,line width=0.46pt] (4.5981,3.2321)--(5.0981,4.0981);
\draw[black!83,line width=0.46pt] (4.0981,4.0981)--(5.0981,4.0981);
\draw[black!83,line width=0.46pt] (5.0981,4.0981)--(5.5981,3.2321);
\draw[black!83,line width=0.46pt] (4.5981,4.9641)--(5.0981,4.0981);
\draw[black!83,line width=0.46pt] (5.0981,4.0981)--(5.9641,4.5981);
\end{tikzpicture}\qquad
\begin{tikzpicture}[scale=.462,baseline=(current bounding box.center),line join=round]
\fill[black!3] (0.0000,0.0000)--(0.8660,-0.5000)--(0.5000,0.8660)--cycle;
\fill[black!3] (0.8660,-0.5000)--(1.3660,0.3660)--(0.5000,0.8660)--cycle;
\fill[darkblue!16] (0.8660,-0.5000)--(1.8660,-0.5000)--(1.3660,0.3660)--cycle;
\fill[black!3] (1.8660,-0.5000)--(2.7321,0.0000)--(1.3660,0.3660)--cycle;
\fill[darkred!15] (1.8660,-0.5000)--(2.7321,-1.0000)--(2.7321,0.0000)--cycle;
\fill[black!3] (2.7321,-1.0000)--(3.7321,0.0000)--(2.7321,0.0000)--cycle;
\fill[black!3] (2.7321,-1.0000)--(3.7321,-1.0000)--(3.7321,0.0000)--cycle;
\fill[darkred!15] (3.7321,-1.0000)--(4.5981,-0.5000)--(3.7321,0.0000)--cycle;
\fill[darkred!15] (3.7321,-1.0000)--(4.5981,-1.5000)--(4.5981,-0.5000)--cycle;
\fill[black!3] (4.5981,-1.5000)--(5.5981,-0.5000)--(4.5981,-0.5000)--cycle;
\fill[black!3] (4.5981,-1.5000)--(5.5981,-1.5000)--(5.5981,-0.5000)--cycle;
\fill[darkred!15] (5.5981,-1.5000)--(6.4641,-1.0000)--(5.5981,-0.5000)--cycle;
\fill[darkred!15] (5.5981,-1.5000)--(6.4641,-2.0000)--(6.4641,-1.0000)--cycle;
\fill[black!3] (6.4641,-2.0000)--(7.4641,-1.0000)--(6.4641,-1.0000)--cycle;
\fill[black!3] (6.4641,-2.0000)--(7.4641,-2.0000)--(7.4641,-1.0000)--cycle;
\fill[darkred!15] (0.5000,0.8660)--(1.3660,0.3660)--(1.3660,1.3660)--cycle;
\fill[darkred!15] (1.3660,0.3660)--(2.2321,0.8660)--(1.3660,1.3660)--cycle;
\fill[black!3] (1.3660,0.3660)--(2.7321,0.0000)--(2.2321,0.8660)--cycle;
\fill[darkblue!16] (2.7321,0.0000)--(3.2321,0.8660)--(2.2321,0.8660)--cycle;
\fill[darkblue!16] (2.7321,0.0000)--(3.7321,0.0000)--(3.2321,0.8660)--cycle;
\fill[darkblue!16] (3.7321,0.0000)--(4.2321,0.8660)--(3.2321,0.8660)--cycle;
\fill[black!3] (3.7321,0.0000)--(4.5981,-0.5000)--(4.2321,0.8660)--cycle;
\fill[black!3] (4.5981,-0.5000)--(5.0981,0.3660)--(4.2321,0.8660)--cycle;
\fill[darkblue!16] (4.5981,-0.5000)--(5.5981,-0.5000)--(5.0981,0.3660)--cycle;
\fill[black!3] (5.5981,-0.5000)--(6.4641,-0.0000)--(5.0981,0.3660)--cycle;
\fill[darkred!15] (5.5981,-0.5000)--(6.4641,-1.0000)--(6.4641,-0.0000)--cycle;
\fill[black!3] (6.4641,-1.0000)--(7.4641,0.0000)--(6.4641,-0.0000)--cycle;
\fill[black!3] (6.4641,-1.0000)--(7.4641,-1.0000)--(7.4641,0.0000)--cycle;
\fill[black!3] (1.3660,1.3660)--(2.2321,0.8660)--(1.8660,2.2321)--cycle;
\fill[black!3] (2.2321,0.8660)--(2.7321,1.7321)--(1.8660,2.2321)--cycle;
\fill[darkblue!16] (2.2321,0.8660)--(3.2321,0.8660)--(2.7321,1.7321)--cycle;
\fill[darkblue!16] (3.2321,0.8660)--(3.7321,1.7321)--(2.7321,1.7321)--cycle;
\fill[darkblue!16] (3.2321,0.8660)--(4.2321,0.8660)--(3.7321,1.7321)--cycle;
\fill[black!3] (4.2321,0.8660)--(5.0981,1.3660)--(3.7321,1.7321)--cycle;
\fill[darkred!15] (4.2321,0.8660)--(5.0981,0.3660)--(5.0981,1.3660)--cycle;
\fill[darkred!15] (5.0981,0.3660)--(5.9641,0.8660)--(5.0981,1.3660)--cycle;
\fill[black!3] (5.0981,0.3660)--(6.4641,-0.0000)--(5.9641,0.8660)--cycle;
\fill[darkblue!16] (6.4641,-0.0000)--(6.9641,0.8660)--(5.9641,0.8660)--cycle;
\fill[darkblue!16] (6.4641,-0.0000)--(7.4641,0.0000)--(6.9641,0.8660)--cycle;
\fill[darkred!15] (1.8660,2.2321)--(2.7321,1.7321)--(2.7321,2.7321)--cycle;
\fill[black!3] (2.7321,1.7321)--(3.7321,2.7321)--(2.7321,2.7321)--cycle;
\fill[black!3] (2.7321,1.7321)--(3.7321,1.7321)--(3.7321,2.7321)--cycle;
\fill[darkred!15] (3.7321,1.7321)--(4.5981,2.2321)--(3.7321,2.7321)--cycle;
\fill[black!3] (3.7321,1.7321)--(5.0981,1.3660)--(4.5981,2.2321)--cycle;
\fill[darkblue!16] (5.0981,1.3660)--(5.5981,2.2321)--(4.5981,2.2321)--cycle;
\fill[black!3] (5.0981,1.3660)--(5.9641,0.8660)--(5.5981,2.2321)--cycle;
\fill[black!3] (5.9641,0.8660)--(6.4641,1.7321)--(5.5981,2.2321)--cycle;
\fill[darkblue!16] (5.9641,0.8660)--(6.9641,0.8660)--(6.4641,1.7321)--cycle;
\fill[darkblue!16] (2.7321,2.7321)--(3.7321,2.7321)--(3.2321,3.5981)--cycle;
\fill[black!3] (3.7321,2.7321)--(4.5981,3.2321)--(3.2321,3.5981)--cycle;
\fill[darkred!15] (3.7321,2.7321)--(4.5981,2.2321)--(4.5981,3.2321)--cycle;
\fill[black!3] (4.5981,2.2321)--(5.5981,3.2321)--(4.5981,3.2321)--cycle;
\fill[black!3] (4.5981,2.2321)--(5.5981,2.2321)--(5.5981,3.2321)--cycle;
\fill[darkred!15] (5.5981,2.2321)--(6.4641,2.7321)--(5.5981,3.2321)--cycle;
\fill[darkred!15] (5.5981,2.2321)--(6.4641,1.7321)--(6.4641,2.7321)--cycle;
\fill[black!3] (3.2321,3.5981)--(4.5981,3.2321)--(4.0981,4.0981)--cycle;
\fill[darkblue!16] (4.5981,3.2321)--(5.0981,4.0981)--(4.0981,4.0981)--cycle;
\fill[darkblue!16] (4.5981,3.2321)--(5.5981,3.2321)--(5.0981,4.0981)--cycle;
\fill[black!3] (5.5981,3.2321)--(6.4641,3.7321)--(5.0981,4.0981)--cycle;
\fill[darkred!15] (5.5981,3.2321)--(6.4641,2.7321)--(6.4641,3.7321)--cycle;
\fill[darkblue!16] (4.0981,4.0981)--(5.0981,4.0981)--(4.5981,4.9641)--cycle;
\fill[black!3] (5.0981,4.0981)--(5.9641,4.5981)--(4.5981,4.9641)--cycle;
\fill[black!3] (5.0981,4.0981)--(6.4641,3.7321)--(5.9641,4.5981)--cycle;
\fill[black!3] (4.5981,4.9641)--(5.9641,4.5981)--(5.4641,5.4641)--cycle;
\draw[black!83,line width=0.77pt] (0.0000,0.0000)--(0.8660,-0.5000);
\draw[black!83,line width=0.77pt] (0.0000,0.0000)--(0.5000,0.8660);
\draw[black!83,line width=0.77pt] (7.4641,-1.0000)--(7.4641,-2.0000);
\draw[black!83,line width=0.77pt] (0.8660,-0.5000)--(1.8660,-0.5000);
\draw[black!83,line width=0.77pt] (0.5000,0.8660)--(1.3660,1.3660);
\draw[black!83,line width=0.77pt] (7.4641,0.0000)--(7.4641,-1.0000);
\draw[black!83,line width=0.77pt] (1.8660,-0.5000)--(2.7321,-1.0000);
\draw[black!83,line width=0.77pt] (1.3660,1.3660)--(1.8660,2.2321);
\draw[black!83,line width=0.77pt] (6.9641,0.8660)--(7.4641,0.0000);
\draw[black!83,line width=0.77pt] (2.7321,-1.0000)--(3.7321,-1.0000);
\draw[black!83,line width=0.77pt] (1.8660,2.2321)--(2.7321,2.7321);
\draw[black!83,line width=0.77pt] (6.4641,1.7321)--(6.9641,0.8660);
\draw[black!83,line width=0.77pt] (3.7321,-1.0000)--(4.5981,-1.5000);
\draw[black!83,line width=0.77pt] (2.7321,2.7321)--(3.2321,3.5981);
\draw[black!83,line width=0.77pt] (6.4641,2.7321)--(6.4641,1.7321);
\draw[black!83,line width=0.77pt] (4.5981,-1.5000)--(5.5981,-1.5000);
\draw[black!83,line width=0.77pt] (3.2321,3.5981)--(4.0981,4.0981);
\draw[black!83,line width=0.77pt] (6.4641,3.7321)--(6.4641,2.7321);
\draw[black!83,line width=0.77pt] (5.5981,-1.5000)--(6.4641,-2.0000);
\draw[black!83,line width=0.77pt] (4.0981,4.0981)--(4.5981,4.9641);
\draw[black!83,line width=0.77pt] (5.9641,4.5981)--(6.4641,3.7321);
\draw[black!83,line width=0.77pt] (6.4641,-2.0000)--(7.4641,-2.0000);
\draw[black!83,line width=0.77pt] (4.5981,4.9641)--(5.4641,5.4641);
\draw[black!83,line width=0.77pt] (5.4641,5.4641)--(5.9641,4.5981);
\draw[black!83,line width=0.46pt] (0.8660,-0.5000)--(1.3660,0.3660);
\draw[black!83,line width=0.46pt] (0.5000,0.8660)--(1.3660,0.3660);
\draw[black!83,line width=0.46pt] (1.3660,0.3660)--(1.8660,-0.5000);
\draw[black!83,line width=0.46pt] (1.3660,1.3660)--(1.3660,0.3660);
\draw[black!83,line width=0.46pt] (1.8660,-0.5000)--(2.7321,0.0000);
\draw[black!83,line width=0.46pt] (2.7321,0.0000)--(2.7321,-1.0000);
\draw[black!83,line width=0.46pt] (2.7321,0.0000)--(3.7321,0.0000);
\draw[black!83,line width=0.46pt] (3.7321,0.0000)--(3.7321,-1.0000);
\draw[black!83,line width=0.46pt] (3.7321,-1.0000)--(4.5981,-0.5000);
\draw[black!83,line width=0.46pt] (3.7321,0.0000)--(4.5981,-0.5000);
\draw[black!83,line width=0.46pt] (4.5981,-0.5000)--(4.5981,-1.5000);
\draw[black!83,line width=0.46pt] (4.5981,-0.5000)--(5.5981,-0.5000);
\draw[black!83,line width=0.46pt] (5.5981,-0.5000)--(5.5981,-1.5000);
\draw[black!83,line width=0.46pt] (5.5981,-1.5000)--(6.4641,-1.0000);
\draw[black!83,line width=0.46pt] (5.5981,-0.5000)--(6.4641,-1.0000);
\draw[black!83,line width=0.46pt] (6.4641,-1.0000)--(6.4641,-2.0000);
\draw[black!83,line width=0.46pt] (6.4641,-1.0000)--(7.4641,-1.0000);
\draw[black!83,line width=0.46pt] (1.3660,0.3660)--(2.2321,0.8660);
\draw[black!83,line width=0.46pt] (1.3660,1.3660)--(2.2321,0.8660);
\draw[black!83,line width=0.46pt] (2.2321,0.8660)--(2.7321,0.0000);
\draw[black!83,line width=0.46pt] (2.7321,0.0000)--(3.2321,0.8660);
\draw[black!83,line width=0.46pt] (2.2321,0.8660)--(3.2321,0.8660);
\draw[black!83,line width=0.46pt] (3.2321,0.8660)--(3.7321,0.0000);
\draw[black!83,line width=0.46pt] (3.7321,0.0000)--(4.2321,0.8660);
\draw[black!83,line width=0.46pt] (3.2321,0.8660)--(4.2321,0.8660);
\draw[black!83,line width=0.46pt] (4.5981,-0.5000)--(5.0981,0.3660);
\draw[black!83,line width=0.46pt] (4.2321,0.8660)--(5.0981,0.3660);
\draw[black!83,line width=0.46pt] (5.0981,0.3660)--(5.5981,-0.5000);
\draw[black!83,line width=0.46pt] (5.5981,-0.5000)--(6.4641,-0.0000);
\draw[black!83,line width=0.46pt] (6.4641,-0.0000)--(6.4641,-1.0000);
\draw[black!83,line width=0.46pt] (6.4641,-0.0000)--(7.4641,0.0000);
\draw[black!83,line width=0.46pt] (6.4641,-0.0000)--(6.9641,0.8660);
\draw[black!83,line width=0.46pt] (2.2321,0.8660)--(2.7321,1.7321);
\draw[black!83,line width=0.46pt] (1.8660,2.2321)--(2.7321,1.7321);
\draw[black!83,line width=0.46pt] (2.7321,1.7321)--(3.2321,0.8660);
\draw[black!83,line width=0.46pt] (2.7321,2.7321)--(2.7321,1.7321);
\draw[black!83,line width=0.46pt] (3.2321,0.8660)--(3.7321,1.7321);
\draw[black!83,line width=0.46pt] (2.7321,1.7321)--(3.7321,1.7321);
\draw[black!83,line width=0.46pt] (3.7321,1.7321)--(4.2321,0.8660);
\draw[black!83,line width=0.46pt] (4.2321,0.8660)--(5.0981,1.3660);
\draw[black!83,line width=0.46pt] (5.0981,1.3660)--(5.0981,0.3660);
\draw[black!83,line width=0.46pt] (5.0981,0.3660)--(5.9641,0.8660);
\draw[black!83,line width=0.46pt] (5.0981,1.3660)--(5.9641,0.8660);
\draw[black!83,line width=0.46pt] (5.9641,0.8660)--(6.4641,-0.0000);
\draw[black!83,line width=0.46pt] (5.9641,0.8660)--(6.9641,0.8660);
\draw[black!83,line width=0.46pt] (5.9641,0.8660)--(6.4641,1.7321);
\draw[black!83,line width=0.46pt] (2.7321,2.7321)--(3.7321,2.7321);
\draw[black!83,line width=0.46pt] (3.7321,2.7321)--(3.7321,1.7321);
\draw[black!83,line width=0.46pt] (3.2321,3.5981)--(3.7321,2.7321);
\draw[black!83,line width=0.46pt] (3.7321,1.7321)--(4.5981,2.2321);
\draw[black!83,line width=0.46pt] (3.7321,2.7321)--(4.5981,2.2321);
\draw[black!83,line width=0.46pt] (4.5981,2.2321)--(5.0981,1.3660);
\draw[black!83,line width=0.46pt] (5.0981,1.3660)--(5.5981,2.2321);
\draw[black!83,line width=0.46pt] (4.5981,2.2321)--(5.5981,2.2321);
\draw[black!83,line width=0.46pt] (5.5981,2.2321)--(6.4641,1.7321);
\draw[black!83,line width=0.46pt] (5.5981,2.2321)--(6.4641,2.7321);
\draw[black!83,line width=0.46pt] (3.7321,2.7321)--(4.5981,3.2321);
\draw[black!83,line width=0.46pt] (4.5981,3.2321)--(4.5981,2.2321);
\draw[black!83,line width=0.46pt] (4.0981,4.0981)--(4.5981,3.2321);
\draw[black!83,line width=0.46pt] (4.5981,3.2321)--(5.5981,3.2321);
\draw[black!83,line width=0.46pt] (5.5981,3.2321)--(5.5981,2.2321);
\draw[black!83,line width=0.46pt] (5.5981,3.2321)--(6.4641,2.7321);
\draw[black!83,line width=0.46pt] (5.5981,3.2321)--(6.4641,3.7321);
\draw[black!83,line width=0.46pt] (4.5981,3.2321)--(5.0981,4.0981);
\draw[black!83,line width=0.46pt] (4.0981,4.0981)--(5.0981,4.0981);
\draw[black!83,line width=0.46pt] (5.0981,4.0981)--(5.5981,3.2321);
\draw[black!83,line width=0.46pt] (4.5981,4.9641)--(5.0981,4.0981);
\draw[black!83,line width=0.46pt] (5.0981,4.0981)--(5.9641,4.5981);
\end{tikzpicture}
\caption{From contingency tables to puzzles counting the LR coefficient corresponding
to $\lambda=(3,2,1,0)$, $\mu=(2,2)$ and $\nu=(4,3,2,1)$.}\label{fig:matrices}
\end{figure}

{\small

\begin{ex}
To illustrate the reduction in \cite[Prop.~C.2]{LM26}, consider
two $2\times 2$ matrices with all margins~$1$.  This corresponds to the case
\ts $c^{4321}_{321,22}=2$.  Here the skew diagram
\ts $\nu/\lambda$, \ts consisting of the cells of~$\nu$ outside~$\lambda$,
has four cells in distinct rows and columns.  The words in~\eqref{eq:lr}
are \ts $10101010$, \ts $11001100$ \ts and \ts $10101010$, \ts
respectively (see Figure~\ref{fig:matrices}).
\end{ex}
}

\medskip
\section{Final remarks and open problems}\label{s:final}

Tileability by translates of a single fixed polyomino can be
decided in time linear in the area of the region
(see e.g.~\cite[\S8.3]{PY13b}).  Indeed, scan the cells in lexicographic
order.  Each uncovered cell must be the first cell of the translate
covering it.  For simply connected regions, tileability by translates
of two fixed rectangles is in \ts $\P$~\cite{Rem05}, while for a
suitable triple it is \ts $\NP$-complete~\cite{YS26}.

\smallskip
\begin{op}\label{op:two}
It is unknown whether there exist two fixed simply connected polyominoes
\ts $P$ \ts and \ts $Q$ \ts for which tileability of finite simply
connected regions of the square lattice by translates of \ts $P$ \ts
and \ts $Q$ \ts is \ts $\NP$-complete.
\end{op}
\smallskip

If rotations and reflections are allowed, the first uncovered cell
need no longer determine the placement of a single tile.

\smallskip
\begin{op}\label{op:one}
It is unknown whether there exists a fixed simply connected
polyomino \ts $P$ \ts for which tileability of finite simply connected
regions of the square lattice by translations, rotations and
reflections of \ts $P$ \ts is \ts $\NP$-complete.
\end{op}
\smallskip

One notable example is the \ts $L$-tromino, obtained from
a \ts $2\times 2$ \ts square by removing one cell.
Its four rotations include all its reflected copies.
Moore and Robson \cite{MR01} proved \ts $\NP$-completeness for
this tile on general regions and asked whether the simply connected
case is in \ts $\P$.  A simpler proof and a proof of $\SP$-completeness
appear in \cite{H+17}.  We resolve the question for simply connected
regions in a companion paper \cite{Pak26}.
See also \cite{AG04} for tilings of
rectangles and \cite{Pak00} for the description of
coloring arguments in this case.

In Open Problems~\ref{op:two} and~\ref{op:one}, the tiles are fixed
and the region varies.  For comparison, consider tilings of the
whole plane with the tiles given as part of the input.
Stade \cite{Sta25} proved that it is undecidable whether two given
simple polygons tile the plane.  More recently, Demaine and
Langerman \cite{DL26} proved undecidability for a single
\emph{disconnected} polyomino.  Both results allow translations
and rotations and hold with or without reflections.

\vskip.5cm

{\small
\nin
{\bf AI disclaimer}
We thought about the LR problem for general regions on and off
for two decades, hoping to prove both $\NP$-completeness and
$\SP$-completeness by one very clever parsimonious reduction.
In an unpublished manuscript with Jed Yang, we proved
$\NP$-completeness for regions with holes.  We also had
unpublished notes on the saturation theorem, including a correct
though previously known reduction to the triangle-square problem
and several other lemmas.
Once we fed these manuscripts to ChatGPT~6.3 Astra Pro, it took
only minutes to obtain the result and overturn my expectations,
all the while adopting several of my private ideas and ignoring
a few others.  Even after my extensive edits to streamline the
presentation and a few relatively minor technical improvements,
the paper still feels a bit posthuman, but I am happy to vouch
for all the mathematical details.  

\vskip.6cm
\nin
{\bf Acknowledgements.}
We are grateful to Cris Moore for introducing us to square-triangle
tilings over 20 year ago, to Vladimir Danilov and Gleb Koshevoy
for their explanation of discrete convexity (also over 20 years ago),  
and to Swee Hong Chan, Alexey Garber, 
Jes\'us De Loera, Robert Miranda, Colleen Robichaux, Zach Slonim, 
Daniel Soskin and Sylvester Zhang for helpful discussions on the
saturation and other LR matters.  
}

\vskip1.1cm
{\footnotesize
\raggedbottom

}
\end{document}